\documentclass[11pt]{article}

\usepackage[utf8]{inputenc}
\usepackage[T1]{fontenc}
\usepackage[margin=1in]{geometry}

\usepackage{amsmath}
\usepackage{amsthm}
\usepackage{amssymb}
\usepackage{amsfonts}
\usepackage{graphicx}
\usepackage{float}
\usepackage{booktabs}
\usepackage{multirow}
\usepackage{enumitem}
\usepackage{threeparttable}

\usepackage{url,hyperref}
\usepackage[dvipsnames]{xcolor}
\hypersetup{colorlinks=true, citecolor=blue, linkcolor=blue, urlcolor=orange}

\usepackage[section]{placeins}

\usepackage[round,authoryear]{natbib}
\usepackage[sc]{mathpazo}

\usepackage{mystyle}

\newtheorem{thm}{Theorem}[section]

\newtheorem{dfn}{Definition}[section]
\newtheorem{lem}{Lemma}[section]
\newtheorem{asm}{Assumption}[section]
\newtheorem{pro}{Proposition}[section]

\newenvironment{prf}{\par\addvspace{6pt}\noindent\textbf{Proof.}\hspace{0.5em}\ignorespaces}{\par\addvspace{6pt}}

\crefname{pro}{Proposition}{Propositions}
\crefname{lem}{Lemma}{Lemmas}
\crefname{thm}{Theorem}{Theorems}
\crefname{dfn}{Definition}{Definitions}
\crefname{asm}{Assumption}{Assumptions}
\crefname{cor}{Corollary}{Corollaries}
\crefname{rmk}{Remark}{Remarks}
\crefname{section}{Section}{Sections}
\crefname{subsection}{Section}{Sections}
\crefname{figure}{Fig.}{Figs.}
\Crefname{figure}{Fig.}{Figs.}
\crefname{equation}{Eq.}{Eqs.}
\Crefname{equation}{Eq.}{Eqs.}
\crefname{table}{Table}{Tables}
\Crefname{table}{Table}{Tables}
\crefname{appendix}{Appendix}{Appendices}
\Crefname{appendix}{Appendix}{Appendices}

\title{Toll and No-Toll Equilibrium in Corridor Problems \\ with Heterogeneous Preferred Arrival Times \\ and Endogenous Residential Location}
\author{Takara Sakai\thanks{Corresponding author. Department of Civil and Environmental Engineering, Institute of Science Tokyo, 2-12-1 Ookayama, Meguro-ku, Tokyo 152-8550, Japan, \texttt{sakai.t.dcad@m.isct.ac.jp}}
  \and Takashi Akamatsu\thanks{Graduate School of Information Sciences, Tohoku University, 6-3-09 Aramaki-Aoba, Aoba-ku, Sendai, Miyagi 980-8579, Japan, \texttt{takashi.akamatsu.c4@tohoku.ac.jp}}
  \and Koki Satsukawa\thanks{Graduate School of Information Sciences, Tohoku University, 6-3-09 Aramaki-Aoba, Aoba-ku, Sendai, Miyagi 980-8579, Japan, \texttt{satsukawa@tohoku.ac.jp}}}
\date{}

\begin{document}

\maketitle

\begin{abstract}
  
  This study develops a framework that derives and compares the toll equilibrium (TE) state and the no-toll equilibrium (NE) state of a corridor network with multiple bottlenecks under heterogeneous preferred arrival times and endogenous residential location.
  The proposed approach derives both states semi-analytically, with the NE state expressed through the TE state.
  We first characterize the TE state by formulating the TE problem as a linear program that nests a one-dimensional optimal transport problem.
  We then construct the NE state from the TE state through the queue replacement principle (QRP), an equivalence between the queuing delay pattern in the NE state and the optimal toll pattern in the TE state.
  We prove the QRP when the capacities decrease toward the upstream end sufficiently fast relative to the slope of the schedule delay cost.
  Under this condition, the queuing delays, the arrival flows, the equilibrium costs, and the land rents of the NE state are recovered from the solution of the TE problem.
  As an application, we compare the staggering of preferred arrival times that minimizes the sum of the total commuting cost and the rescheduling cost between the TE and NE scenarios.
  We find that the optimal distribution of preferred arrival times differs between the two scenarios, because the presence of queues changes the effect of dispersing the demand on the total cost.
  By relating the TE state and the NE state, the proposed method provides a theoretical basis for comparing management policies between corridors with and without congestion pricing.
  
\end{abstract}


%====================================================
\section{Introduction}
\label{sec:Introduction}
\subsection{Purpose}
The bottleneck model of \citet{Vickrey1969-ic} describes how commuters who share a road of fixed capacity choose their departure times against the queuing delay and the schedule delay cost, and how a time-varying toll removes the queue.
In its standard form, every commuter wants to arrive at the same instant, so the demand occupies no time period of its own, and the length of the morning peak period is set by the capacity.
To describe demand that is spread over the morning peak and to assess policies such as staggered work hours, a substantial literature has relaxed this assumption by allowing preferred arrival times to differ across commuters \citep{Hendrickson1981-cu,Newell1987-nonidentical,Lindsey2004-multiclass,Mun2006-flextime,Leurent2009-multipeak,Amirgholy2017-bicriterion,Akamatsu2021-di}; \citet{Li2020-fifty} survey this line of work.
Once preferred arrival times are distributed, the demand spans a period of its own, and the equilibrium becomes a matching between the times at which commuters want to arrive and the times at which the capacity can serve them.
At a single bottleneck, this matching is well understood: the existence and uniqueness of the equilibrium, the order in which the commuter types are served, and the resulting flow pattern have been established for a wide class of distributions.
\par
On a corridor network with multiple bottlenecks, by contrast, the equilibrium under a distribution of preferred arrival times has hardly been analyzed.
The commuters of an origin pass every bottleneck downstream of it.
The queue at a bottleneck is therefore fed by all the origins upstream of it, and the matching is constrained by the whole capacity profile rather than by one number \citep{Akamatsu2015-ip}.
Which bottlenecks queue at which times, and which origins arrive through them, must be determined jointly along the corridor, and the number of cases to distinguish grows with the number of bottlenecks, so the analysis has remained limited.
A sequence of studies has made the corridor problem tractable through the queue replacement principle (QRP), an equivalence between the optimal toll pattern of the toll equilibrium and the queuing delay pattern of the no-toll equilibrium \citep{Fu2022-st,Sakai2024-dt,Sakai2024-wy}.
The QRP recovers the no-toll state from a toll state that solves an optimization problem instead.
In these studies, the commuters are homogeneous in the preferred arrival time, or choose it from a finite set of preferred arrival times \citep{Sakai2024-dt}.
The corridor problem is therefore solved for a demand whose time span comes from the capacities rather than from a distribution of preferred arrival times.
This gap also limits the comparison of demand management policies between scenarios with and without congestion tolls.
\par
This study asks how heterogeneous preferred arrival times and endogenous residential location shape the toll equilibrium and the no-toll equilibrium of a corridor network with multiple bottlenecks, and how the relation between the two states affects the design of staggered work hours.
To answer this question, we develop a framework for the equilibrium of a many-to-one corridor network with multiple bottlenecks in which preferred arrival times are continuously distributed across commuters.
Commuters choose their departure time and their residential location, and a land market with a fixed land supply at each origin determines who lives where.
The framework derives the toll equilibrium (TE) under the optimal time-varying toll and the no-toll equilibrium (NE), and it characterizes the relation between the two states.
The NE state and its total cost are then evaluated from the TE solution.
Policies such as demand management can therefore be compared between the tolled and the untolled corridor.
\par
The framework proceeds in two steps.
The first step derives the TE by combining a decomposition of the corridor into its bottlenecks with optimal transport.
The optimal toll removes every queue, so the TE minimizes the total schedule delay cost of the corridor subject to the capacity of each bottleneck and the land supply of each origin.
We show that the capacity constraints of this linear program sort the origins bottleneck by bottleneck.
The remaining assignment of commuter types to arrival times is a one-dimensional optimal transport problem between the distribution of preferred arrival times and the distribution of arrival times \citep{Rachev1998-bb,Galichon2016-dh}.
When every arriving commuter passes a priced bottleneck, the transport map gives the TE flow pattern in closed form once the arrival time windows are fixed.
The dual variables of the linear program then give the toll pattern.
The second step derives the NE from the TE through the QRP, which is known for the single bottleneck~\citep{Vickrey1969-ic,Hendrickson1981-cu,Laih1994-hi,Iryo2007-ne,Akamatsu2021-di} and for the corridor under a common preferred arrival time~\citep{Fu2022-st,Sakai2024-wy} or a finite set of preferred arrival times~\citep{Sakai2024-dt}.
We show that the QRP extends to heterogeneous preferred arrival times, with the residential location endogenous as in \citet{Sakai2024-dt}, under two conditions.
Every bottleneck is priced at some time, and the slope of the schedule delay cost stays below the relative capacity drops wherever the TE flow arrives.
Both conditions are sufficient and are checked on the TE solution.
Within the domain that they define, we construct the NE flow pattern from the TE solution, so the NE problem never has to be solved directly.
\par
The two steps together link the NE to the TE through closed-form expressions, from which we read off where the two states coincide and where they differ.
The aggregate arrival pattern at the destination, the schedule delay cost, and the land rents take the same values in the two states.
They differ in that the NE replaces the TE tolls with queuing delays, so the queuing cost that the NE bears at each bottleneck equals the toll revenue that the TE collects.
The utility and cost levels of the NE are thus written in terms of the TE variables.
As a result, a planning problem whose objective is the equilibrium total cost can be solved on the TE alone.
When every arriving commuter passes a priced bottleneck, the queuing cost depends on the demand through the matching of types to arrival times.
\par
As an application of these results, we optimize the distribution of preferred arrival times, a demand management policy implemented through staggered work hours, which imposes a rescheduling cost on commuters and firms.
Posed on the no-toll equilibrium, the problem is a mathematical program with equilibrium constraints whose lower level is the NE itself.
Under the QRP, it becomes a two-stage problem whose lower stage is the linear program of the TE.
The optimality conditions of the planners in the TE and NE scenarios then differ only by the response of the TE toll revenue to staggering.
This single term gives a condition under which the planner in the NE scenario disperses the peak at least as much, and we illustrate its effect in numerical examples.

\subsection{Literature review}
Heterogeneity in the preferred arrival time has been studied at a single bottleneck since \citet{Hendrickson1981-cu} and \citet{Newell1987-nonidentical}.
\citet{Hendrickson1981-cu} solved the departure time equilibrium for a continuous distribution of preferred arrival times, and \citet{Newell1987-nonidentical} characterized the order in which nonidentical travelers depart.
Later work settled the properties of the equilibrium when the commuters are divided into several classes.
\citet{Lindsey2004-multiclass} proves existence and uniqueness with multiple user classes, and \citet{Ramadurai2010-lcp} cast the same problem as a linear complementarity problem.
\citet{Doan2011-existence} study the existence of pricing strategies in its discrete time version.
A second group treats the distribution of preferred arrival times as an object of policy: \citet{Mun2006-flextime} analyze flextime, and \citet{Takayama2015-xx} makes the distribution of preferred arrival times endogenous and revisits the economics of staggered work hours.
A third takes the distribution as given but general in shape: \citet{Leurent2009-multipeak} solve the equilibrium under a multipeak distribution of preferred arrival times, and \citet{Amirgholy2017-bicriterion} derive the equilibrium analytically under continuous preference distributions.
\citet{Akamatsu2021-di} recast the problem as an optimal transport problem between preferred and realized arrival times.
\citet{Li2020-fifty} survey this literature.
In all of it, the commuters pass a single bottleneck, so the capacity that serves the distribution is one number.
\par
Corridor networks with multiple bottlenecks have been analyzed since \citet{Kuwahara1990-tandem}, who derived the equilibrium queuing pattern at two tandem bottlenecks, and \citet{Arnott1993-paradox}, who showed on a Y-shaped corridor that expanding an upstream bottleneck can raise the total cost.
\citet{Akamatsu2015-ip} formulated the many-to-one corridor and established the existence and uniqueness of its departure time equilibrium.
\citet{Osawa2018-ht} solved the first-best assignment on that corridor when the commuters also choose their residential location.
The QRP studies that follow use the same corridor model.
\citet{Fu2022-st} compared the optimum with the equilibrium on the corridor for homogeneous commuters.
\citet{Sakai2024-wy} established the QRP for the corridor and analyzed it under heterogeneity in the value of schedule delay, and \citet{Sakai2024-dt} applied the same correspondence to telecommuting and staggered work hours.
\citet{Sakai2026-rdtc} extended the QRP beyond the corridor, to simultaneous route and departure time choice on general networks.
Among these studies, \citet{Sakai2024-dt} integrate the long-term choices of residential location and telecommuting with the short-term choices of preferred and actual arrival times.
Their commuters choose a preferred arrival time from a finite set, and a land market with a fixed land supply at each location determines where they live.
Because these commuters are identical, the problem reduces to a corridor of homogeneous commuters.
Their study compares the policies in the NE and uses the TE only to obtain it, whereas the present study treats the TE and the NE as two scenarios to compare.
In the other studies, all commuters have the same preferred arrival time and the population of each origin is exogenous.
In none of them is the preferred arrival time continuously distributed across commuters as a primitive of the demand, so the matching between a distribution of preferred arrival times and the capacity profile does not arise.
Under such a distribution, the optimal toll pattern and the equilibrium queuing delay pattern depend on the distribution of preferred arrival times as well as on the shape of the schedule delay cost function, and the structure of the solution changes accordingly.
\par

A separate line of work integrates the bottleneck model with a residential location problem, pairing the dynamics of the commute with a model of urban land use.
\citet{Arnott1998-of} places a single bottleneck in a monocentric city and shows that optimal congestion tolling without toll revenue redistribution leaves trip prices, and hence the urban form, unchanged.
\citet{Fosgerau2018-alonso} combine the bottleneck model with the monocentric city of Alonso, and \citet{Osawa2018-ht} combine a location model of the Herbert--Stevens type \citep{Herbert1960-tr,Wheaton1974-sk} with a corridor of serial bottlenecks.
\citet{Takayama2017-residential} analyze the residential sorting of heterogeneous commuters at a single bottleneck, and \citet{Li2024-spatial} study a bottleneck in a monocentric city with heterogeneous households.
\citet{Fosgerau2019-bottlenecks} combine a discrete monocentric city with multiple Vickrey bottlenecks, derive the timing of commutes by residential location, and characterize the optimal toll and its effect on the spatial structure.
Among these studies, only \citet{Osawa2018-ht} and \citet{Fosgerau2019-bottlenecks} place the land market on a corridor, and the commuters of the former differ in the value of time, which multiplies both the schedule delay and the free-flow travel time, rather than in the preferred arrival time.
The present model follows the same route with a land supply that is fixed at each origin.
The land market determines which commuter types live where and at what rent, in the tradition of urban economic theory \citep{Fujita1989-sy}, and it enters the TE program as the assignment of types to origins.
\par
The review above shows that the corridor equilibrium under a continuous distribution of preferred arrival times, let alone with endogenous residential location, has, to our knowledge, not been analyzed.
This study derives this equilibrium with the QRP as its central tool: the TE is solved as an optimal transport problem between the distribution of preferred arrival times and the realized arrival times, and the NE is then constructed from the TE solution through the QRP.

\par

\subsection{Organization of the paper}
The remainder of this paper is organized as follows.
\Cref{sec:ModelSettings} presents the model.
\Cref{sec:TollEquilibrium} derives the TE solution by linear programming and optimal transport, and \cref{sec:NoTollEquilibrium} derives the NE solution via the QRP.
\Cref{sec:StructuralResults} characterizes the relation between the two states.
The NE queuing cost equals the TE toll revenue, the NE total cost equals the TE total cost plus that revenue, and the queuing cost is written through the matching of types to arrival times.
\Cref{sec:application} illustrates the framework on the optimal staggering of preferred arrival times with and without the toll.
\Cref{sec:Conclusion} concludes.

\section{Model settings}
\label{sec:ModelSettings}

This section sets up the corridor model.
\Cref{subsec:Network} describes the network and the commuters with heterogeneous preferred arrival times.
\Cref{subsec:CostStructure} introduces the cost structure.
\Cref{subsec:DynamicNetworkFlow} states the dynamic network flow and bottleneck queuing conditions.
\Cref{subsec:LandMarket} gives the land market clearing condition and the demand conservation condition for the heterogeneous commuters.

\subsection{Network and commuters}
\label{subsec:Network}
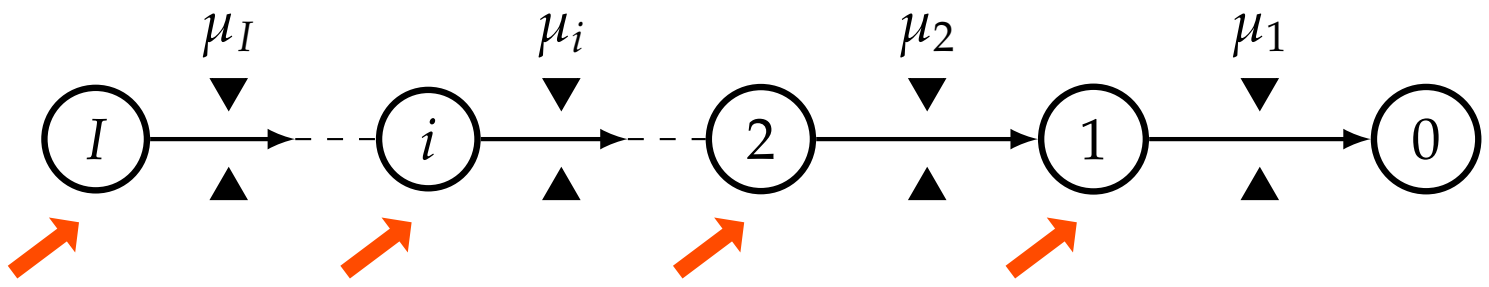
\begin{figure}[t]
	\center
  \tikzstyle{BNbelow}=[isosceles triangle, isosceles triangle apex angle=60, draw, inner sep=0pt, fill=black, minimum size =2mm, rotate=90] 
  \tikzstyle{BNabove}=[isosceles triangle, isosceles triangle apex angle=60, draw, inner sep=0pt, fill=black, minimum size =2mm, rotate=-90] 

  \begin{tikzpicture}[scale=1.1]
    %Node
    \node[draw, circle, minimum size=2mm, black, very thick] (N) at (0, 0) {$I$};
    \node[draw, circle, minimum size=2mm, black, very thick] (i) at (2, 0) {$i$};
    \node[draw, circle, minimum size=2mm, black, very thick] (2) at (4, 0) {$2$};
    \node[draw, circle, minimum size=2mm, black, very thick] (1) at (6, 0) {$1$};
    \node[draw, circle, minimum size=2mm, black, very thick] (0) at (8, 0) {$0$};

    %Link
    \draw[-latex, thick, black] (N) to (1.2, 0);
    \draw[-, dashed, black] (1.2, 0) to (i);
    \draw[-latex, thick, black] (i) to (3.2, 0);
    \draw[-, dashed, black] (3.2, 0) to (2);
    \draw[-latex, thick, black] (2) to (1);
    \draw[-latex, thick, black] (1) to (0);

    %Bottleneck
    \node[BNbelow] at (0.8, -0.3){};
    \node[BNabove, black, label=left:{$\mu_{I}$}] at (0.8, 0.3){};
    \node[BNbelow] at (2.8, -0.3){};
    \node[BNabove, black, label=left:{$\mu_{i}$}] at (2.8, 0.3){};
    \node[BNbelow] at (5, -0.3){};
    \node[BNabove, black, label=left:{$\mu_{2}$}] at (5, 0.3){};
    \node[BNbelow] at (7, -0.3){};
    \node[BNabove, black, label=left:{$\mu_{1}$}] at (7, 0.3){};
    
    %Demand
    \draw [ured, -{Triangle[width=8pt,length=4pt]}, line width=3pt](-0.5, -0.8)-- (-0.1, -0.5);
    \draw [ured, -{Triangle[width=8pt,length=4pt]}, line width=3pt](1.5,  -0.8) node[below]{} -- (1.9, -0.5);
    \draw [ured, -{Triangle[width=8pt,length=4pt]}, line width=3pt](3.5,  -0.8) -- (3.9, -0.5);
    \draw [ured, -{Triangle[width=8pt,length=4pt]}, line width=3pt](5.5,  -0.8) -- (5.9, -0.5);
  \end{tikzpicture}
  \caption{Corridor network with $I$ serial bottlenecks feeding a single CBD (node $0$).}
  \label{fig:5_CorridorNetwork}
\end{figure}
This study considers a corridor network comprising $I$ residential locations and a single central business district (CBD), as illustrated in \Cref{fig:5_CorridorNetwork}.
We denote the CBD by node $0$ and the set of residential nodes by $\ClI \equiv \{ 1, 2, \ldots, I \}$.
Each residential location $i$ has a fixed area denoted by $a_{i}$.
Hereafter, we refer to residential locations as origins and the CBD as the destination.
Each origin is connected to the CBD by a highway segment, as depicted in \Cref{fig:5_CorridorNetwork}.
The link connecting node $i$ to node $(i-1)$ is referred to as link $i$.
Each link contains a single bottleneck, denoted as bottleneck $i$, with capacity $\mu_{i}$.
We adopt the convention $\mu_{I+1} \equiv 0$ to simplify boundary cases in the flow-conservation and bottleneck-queuing conditions.
When the vehicle flow exceeds a bottleneck's capacity, a queue forms.
The queuing dynamics are governed by a standard point queue model, under the first-in-first-out (FIFO) principle.
The free-flow travel time on link $i$ is denoted by $f_{i}$.
\par

A total of $Q$ commuters reside in this city and travel to the CBD.
Commuters are heterogeneous in their preferred arrival times at the CBD.
We index each commuter type by the preferred arrival time $k \in \ClK \subset \ClT$, where $\ClK$ denotes the set of preferred arrival times and $\ClT$ represents the set of all times during the commuting period.
Both are compact intervals, and we write $\ClK = [k^{-}, k^{+}]$ and $\ClT = [t^{-}, t^{+}]$ for their endpoints.
The commuting period is taken long enough that no commuter arrives near either end of $\ClT$ in equilibrium.
The demand distribution, the population density of type-$k$ commuters, is given by the function $s: \ClK \rightarrow \mathbb{R}_{+}$, which is nonnegative and integrable with $\int_{\ClK} s(k)\,\mathrm{d}k = Q$.\footnote{The formulation covers the case in which all commuters have the same preferred arrival time, $s(k) = Q \delta(k - k^{\star})$ with $\delta$ the Dirac measure, as a special case by interpreting the commuter flows as measures. The transport map $T(k)$ is then not a function, so the results that use it, \cref{eq:TE_pi} and \cref{pro:qc_map}, assume that $s$ is atomless.}

\subsection{Cost structure}
\label{subsec:CostStructure}
Each commuter chooses a residential location and a departure time, trading off commuting costs against land rents.
Throughout the paper, we normalize the value of time to one, so queuing delays, free-flow travel times, tolls, and land rents are all measured in units of travel time.
The commuting cost of a type-$k$ commuter residing at location $i \in \ClI$ and arriving at the CBD at time $t \in \ClT$ is
\begin{align}
&C^{\mathrm{Short}}_{i}(k,t)
\equiv
\sum_{j; j \leq i}
\left(
w_{j}(t)
+
f_{j}
\right)
+
\sum_{j; j \leq i} p_{j}(t)
+
c(k,t)
&&\forall i \in \ClI, \quad \forall t \in \ClT, \quad \forall k \in \ClK.
\label{eq:CommutingCost}
\end{align}

In \cref{eq:CommutingCost}, the first term is the travel time from origin $i$ to the CBD, where $w_{j}(t)$ denotes the queuing delay at bottleneck $j$ experienced by a commuter arriving at the CBD at time $t$.
The second term is the congestion toll, where $p_{j}(t)$ denotes the toll charged at bottleneck $j$ to a commuter arriving at the CBD at time $t$.
The third term $c(k,t)$ is the schedule delay cost incurred by a type-$k$ commuter when arriving at the CBD at time $t$.
The schedule delay cost function $c(k,t)$ satisfies the following conditions.\footnote{Here $\diffp{c(k,t)}{t}$ denotes either one-sided derivative in $t$. Both exist everywhere under (C3), and each condition is imposed on both.}
\begin{align}
&\text{(C1)} \quad c(k, k) = 0
&&\forall k \in \ClK,
\label{eq:C1}
\\
&\text{(C2)} \quad c(k, t) \geq c(k, k)
&&\forall k \in \ClK, \quad \forall t \in \ClT,
\label{eq:C2}
\\
&\text{(C3)} \quad c(k, \cdot) \text{ is convex on } \ClT
&&\forall k \in \ClK,
\label{eq:C3}
\\
&\text{(C4)} \quad \diffp{c(k,t)}{t} \text{ is nonincreasing in } k
&&\forall t \in \ClT,
\label{eq:C4}
\\
&\text{(C5)} \quad \diffp{c(k,t)}{t} > -1
&&\forall k \in \ClK, \quad \forall t \in \ClT.
\label{eq:C5}
\end{align}
Conditions (C1)--(C3) are standard properties of schedule delay cost functions.
(C1) states that arriving at the preferred time incurs no schedule delay cost, (C2) that the preferred arrival time minimizes the cost, and (C3) requires convexity in the arrival time.
Condition (C5) bounds the rate at which the schedule delay cost decreases as the arrival time is delayed.
A commuter who arrives early gains less than one unit of cost per unit of time by being served later, so waiting in a queue in order to postpone the arrival never repays its own cost.
(C5) is the standard restriction of the bottleneck model.
For the piecewise linear schedule delay cost function of the standard bottleneck model \citep{Vickrey1969-ic}, it requires the early arrival penalty to be smaller than the value of time, and it keeps each commuter's departure time increasing in the arrival time.
\par
We assume that $c(k,t)$ is continuous on $\ClK \times \ClT$ and that $\partial c(k,t)/\partial k$ exists for almost every $k$ at every $t$; the piecewise linear schedule delay cost function satisfies both.
Derivatives of $c(k,t)$ and of the tolls are taken where they exist.
\par
Each commuter consumes a unit of floor space at one residential location.
The generalized cost for a type-$k$ commuter residing at location $i$ and arriving at the CBD at time $t$ is
\begin{align}
  &C_{i}(k, t)
  = r_{i} + C^{\mathrm{Short}}_{i}(k,t),
  &&
  \forall i \in \ClI, \quad \forall t \in \ClT, \quad \forall k \in \ClK,
  \label{eq:GeneralizedCost}
\end{align}
where $r_{i}$ denotes the land rent at residential location $i$, which is paid to the absentee landowner.
The land rent $r_{i}$ is determined in the land market of \cref{subsec:LandMarket}.
\par
Let $q_{i}(k,t)$ represent the arrival flow rate of type-$k$ commuters residing at location $i$ and arriving at the CBD at time $t$.
The conservation condition for commuters is expressed as follows:
\begin{align}
&\sum_{i \in \ClI}  \int_{t \in \ClT} \int_{k \in \ClK} q_{i}(k,t) \mathrm{d} k \mathrm{d}t = Q
\label{eq:Conservation}
\end{align}

\subsection{Dynamic network flow and bottleneck queuing conditions}
\label{subsec:DynamicNetworkFlow}
We describe dynamic network flow and bottleneck queuing in the \emph{Lagrangian-like coordinate system}~\citep{Akamatsu2015-ip}, which expresses state variables as functions of the destination arrival time rather than the origin or bottleneck time.
This ex-post formulation traces each commuter's time--space path and expresses trip cost in a compact form.
\par
\begin{figure}[tbp]
	\tikzstyle{BNbelow}=[isosceles triangle, isosceles triangle apex angle=60, draw, inner sep=0pt, fill=black, minimum size =2mm, rotate=90] 
	\tikzstyle{BNabove}=[isosceles triangle, isosceles triangle apex angle=60, draw, inner sep=0pt, fill=black, minimum size =2mm, rotate=-90] 
	\center
	\begin{tikzpicture}[scale=0.9]
    \color{black}
		\draw[-stealth, thick] (-1.0, 0)--(14.0, 0);
		\draw[latex-latex, thick](-0.5, 0.5)--node[above]{$f_{i+1}$}(1.0, 0.5);
		\draw[dashed] (1.0, 0.0)node[below]{$\tau_{i+1}(t)$}--(1.0, 1.0);
		\draw[thin](1.0, 1.0)--(0.5, 4.0)--(0.7, 4.0)node[anchor=west]{bottleneck $i+1$ arrival time};
		\draw[latex-latex, thick](1.0, 0.5)--node[above]{$w_{i+1}(t)$}(3.0, 0.5);
		\draw[dashed] (3.0, 0.0)node[below]{$\sigma_{i+1}(t)$}--(3.0, 1.0);
		\draw[thin](3.0, 1.0)--(2.6, 3.2)--(2.8, 3.2)node[anchor=west]{bottleneck $i+1$ departure time};
		\draw[latex-latex, thick](3.0, 0.5)--node[above]{$f_{i}$}(5.0, 0.5);
		\draw[dashed] (5.0, 0.0)node[below]{$\tau_{i}(t)$}--(5.0, 1.0);
		\draw[thin](5.0, 1.0)--(4.7, 2.4)--(4.9, 2.4)node[anchor=west]{bottleneck $i$ arrival time};
		\draw[latex-latex, thick](5.0, 0.5)--node[above]{$w_{i}(t)$}(7.0, 0.5);
		\draw[dashed] (7.0, 0.0)node[below]{$\sigma_{i}(t)$}--(7.0, 1.0);
		\draw[thin](7.0, 1.0)--(6.8, 1.6)--(7.0, 1.6)node[anchor=west]{bottleneck $i$ departure time};
		\draw[dashed](7.0, 0.5)--(9.0, 0.5);
		\draw[latex-latex, thick](9.0, 0.5)--node[above]{$f_{1}$}(11.0, 0.5);
		\draw[dashed] (11.0, 0.0)node[below]{$\tau_{1}(t)$}--(11.0, 1.0);
		\draw[latex-latex, thick](11.0, 0.5)--node[above]{$w_{1}(t)$}(13.0, 0.5);
		\draw[thin](13.0, 1.0)--(11.5, 3.9)node[anchor=south]{arrival time at the destination};
		\draw[dashed] (13.0, 0.0)node[below]{$t=\sigma_{1}(t)$}--(13.0, 1.0);
	\end{tikzpicture}
  \caption{Time-space path of a commuter in the Lagrangian-like coordinate system.}
  \label{fig:TS-path}
\end{figure}
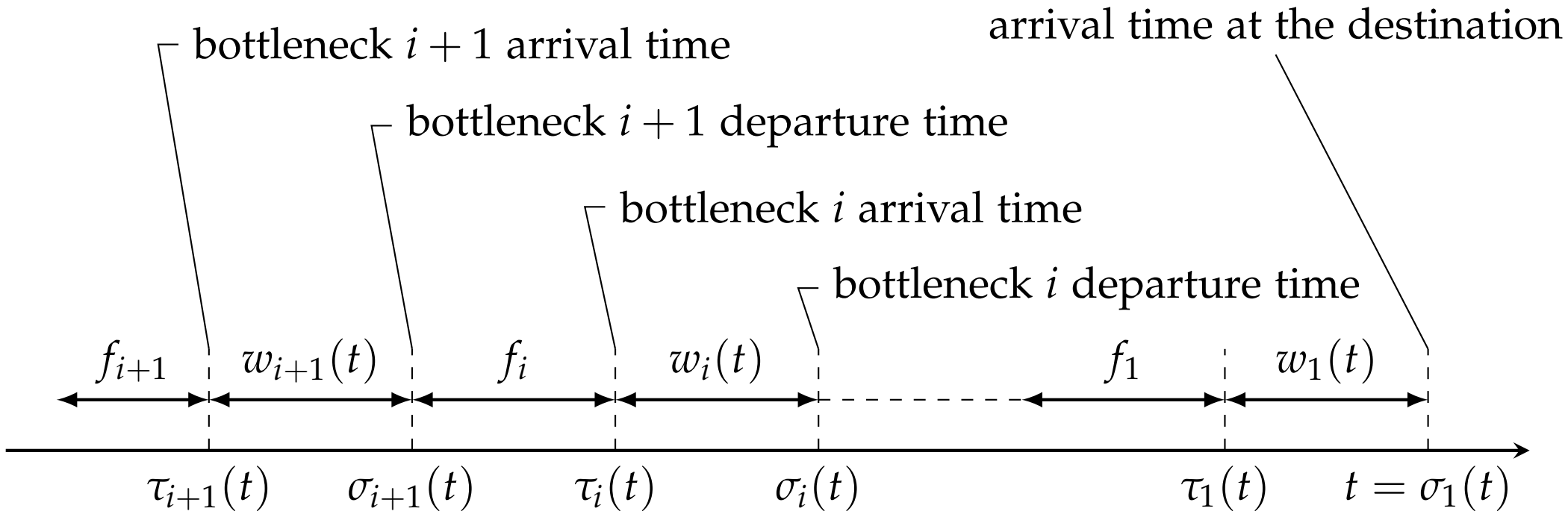

Based on the concept of the Lagrangian-like coordinate system, we define the arrival times $\tau_{i}(t)$ and departure times $\sigma_{i}(t)$ at bottleneck $i\in\ClI$ for commuters whose destination arrival time is $t$.
We write these variables as follows (see also \cref{fig:TS-path}):
\begin{align}
	&\tau_{i}(t) = t 
	- \sum_{j;j \leq i} w_{j}(t) 
	- \sum_{j;j<i} f_{j}
	&&\forall i \in \ClI, \quad \forall t \in \ClT,
	\label{Eq_tau=s-sumw}
	\\
	&\sigma_{i}(t) = t 
	- \sum_{j;j<i} w_{j}(t)
	- \sum_{j;j<i} f_{j} 
	&&\forall i \in \ClI, \quad \forall t \in \ClT,
	\label{Eq_sigma=s-sumw}
\end{align}
where $w_{i}(t)$ is the queuing delay at bottleneck $i$ for the commuters whose destination arrival time is $t$.
Let $\mathrm{AC}_{i}(u)$ denote the cumulative arrival curve at bottleneck $i$, the number of commuters that have arrived at bottleneck $i$ by time $u$.
Let $\mathrm{DC}_{i}(u)$ denote the cumulative departure curve, the number of commuters that have departed from bottleneck $i$ by time $u$.
The departure flow rate at link $i$ is $x_{i}(u) = \mathrm{d} \mathrm{DC}_{i}(u)/\mathrm{d} u$.

The derivative of the arrival time satisfies
\begin{align}
    &\cfrac{\mathrm{d}\tau_{i}(t)}{\mathrm{d}t}\equiv \dot{\tau}_{i}(t) > 0,
    &&\forall i \in \ClI, \quad \forall t \in \ClT,
    \label{Eq:TauConsistency}
\end{align}
where an overdot of a variable means the derivative of the variable.\footnote{Strict monotonicity is the regularity condition under which the destination arrival time parametrizes each commuter trajectory. Where the arrival flow is positive it follows from the Lipschitz continuity of $\mathrm{AC}_{i}$, since $\dot{\tau}_{i}(t) = 0$ would make the arrival density unbounded; where the flow vanishes it is a normalization.}
\par
Next, we describe the queuing congestion at each bottleneck by the point queue model of \cref{subsec:Network}.
The queuing condition is described as the following complementarity condition on the departure flow rate $x_{i}$:
\begin{align}
    &\begin{dcases}
    x_{i}(\sigma_{i}(t))
    =
    \mu_{i}
    \quad &\mathrm{if}\quad
    w_{i}(t) > 0
    \\
    x_{i}(\sigma_{i}(t))
    \leq
    \mu_{i}
    \quad &\mathrm{if}\quad
    w_{i}(t) = 0
  \end{dcases}
	&&\forall i \in \ClI,
  \quad \forall t \in \ClT.
	\label{Eq_queuing_x}
\end{align}
Finally, we formulate the flow conservation condition at each node.
This condition requires the inflow rate to a node to equal the outflow rate from it at every time:
\begin{align}
    &\cfrac{\mathrm{d}\mathrm{DC}_{i+1}(\sigma_{i+1}(t))}{\mathrm{d}t} + q_{i}(t) = \cfrac{\mathrm{d}\mathrm{AC}_{i}(\tau_{i}(t))}{\mathrm{d}t}
    &&
    \quad \forall i\in\ClI,
    \quad \forall t\in\mathcal{T},
    \\
    &\text{where} \quad
    q_{i}(t) = \int_{k \in \ClK} q_{i}(k,t) \mathrm{d}k,
    &&\forall i\in\ClI,
    \quad \forall t\in\mathcal{T}.
\end{align}
Here, the FIFO principle is written as follows:
\begin{align}
    &\mathrm{AC}_{i}(\tau_{i}(t)) = \mathrm{DC}_{i}(\sigma_{i}(t)),
    &&
    \quad \forall i\in\ClI,
    \quad \forall t\in\mathcal{T}.
\end{align}
Substituting this condition into the flow conservation condition, we obtain the following flow conservation condition:
\begin{align}
    &x_{i+1}(\sigma_{i+1}(t))\dot{\sigma}_{i+1}(t) + q_{i}(t) =
    x_{i}(\sigma_{i}(t))\dot{\sigma}_{i}(t),
    &&
    \quad \forall i\in\ClI,
    \quad \forall t\in\mathcal{T}.
\end{align}
Recursively applying this condition from the most upstream node $I$ to the downstream nodes yields an equivalent form of the flow conservation condition:
\begin{align}
    \sum_{j;j\geq i} \int_{k \in \ClK} q_{j}(k,t) \mathrm{d}k = x_{i}(\sigma_{i}(t))\dot{\sigma}_{i}(t),
    &&
    \quad \forall i\in\ClI,
    \quad \forall t\in\mathcal{T}.\label{Eq:OutflowRelation}
\end{align}
The definitions give $\sigma_{i}(t) = \tau_{i-1}(t) - f_{i-1}$ with $\tau_{0}(t) \equiv t$ and $f_{0} \equiv 0$, so $\dot{\sigma}_{i}(t) = \dot{\tau}_{i-1}(t) > 0$ by \cref{Eq:TauConsistency}, and we rewrite the queuing condition \cref{Eq_queuing_x} by using \cref{Eq:OutflowRelation} as follows:
\begin{align}
    &\begin{dcases}
    \sum_{j;j\geq i} \int_{k \in \ClK} q_{j}(k,t) \mathrm{d}k
    = \mu_{i} \dot{\sigma}_{i}(t)
    \quad &\mathrm{if}\quad
    w_{i}(t) > 0
    \\
		\sum_{j;j\geq i} \int_{k \in \ClK} q_{j}(k,t) \mathrm{d}k
    \leq \mu_{i} \dot{\sigma}_{i}(t)
    \quad &\mathrm{if}\quad
    w_{i}(t) = 0
   \end{dcases}
	 &&\forall i \in \ClI,
   \quad \forall t \in \ClT.
   \label{Eq:QueueCondRevised}
\end{align}
\Cref{Eq:QueueCondRevised} is the queuing condition rewritten in terms of the arrival flow rates at the destination.

\subsection{Land market and demand conservation conditions}
\label{subsec:LandMarket}
The land rent $r_{i}$ is determined endogenously in a perfectly competitive land market.
The rent $r_{i}$ at each location becomes positive only when the demand for land by residents equals the available land supply.
This market-clearing condition can be expressed by the following complementarity relations:
\begin{align}
&\begin{dcases}
\int_{t \in \ClT} \int_{k \in \ClK}
q_{i}(k,t) \mathrm{d}k \mathrm{d}t = a_{i}
&\mathrm{if} \quad r_{i} > 0
\\
\int_{t \in \ClT} \int_{k \in \ClK}
q_{i}(k,t) \mathrm{d}k \mathrm{d}t \leq a_{i}
&\mathrm{if} \quad r_{i} = 0
\end{dcases}
&&\forall i \in \ClI.
\label{eq:LandMarketClearingCondition}
\end{align}
\par
The total number of commuters of each type $k$ must equal the given population $s(k)$.
This demand conservation condition is expressed as:
\begin{align}
&\sum_{i \in \ClI} \int_{t \in \ClT}
q_{i}(k,t) \mathrm{d}t = s(k)
&&\forall k \in \ClK.
\label{eq:TypeConservationCondition}
\end{align}
\par
We assume $Q = \int_{k \in \ClK} s(k) \mathrm{d}k = \sum_{i \in \ClI} a_{i}$, ensuring that the total population equals the total land supply in the city.
This assumption means that all commuters can find housing within the city.\footnote{Since each commuter consumes a unit of land, every origin is full in equilibrium and its population equals the land supply $a_{i}$. The land market determines the type composition of each origin and the rents.}

\section{Toll Equilibrium}
\label{sec:TollEquilibrium}
This section formulates and analyzes the toll equilibrium problem.
\Cref{subsec:Formulation_Toll_Equilibrium} formulates the toll equilibrium as a linear program.
\Cref{subsec:TE_flow_pattern} derives the TE flow pattern from the spatial and temporal sorting properties of the optimal transport structure.
\Cref{subsec:TE_cost_pattern} derives the TE cost pattern.

\subsection{Formulation}
\label{subsec:Formulation_Toll_Equilibrium}
The congestion toll is a time-of-day price at each bottleneck designed to eliminate queues and achieve the system-optimal (SO) state, which minimizes the total system cost (aggregate travel time plus total schedule delay cost).
Given these tolls, cost-minimizing commuters choose residential location and departure time to minimize their generalized cost, and the resulting equilibrium flow pattern coincides with the SO pattern, with no incentive to deviate unilaterally.
\begin{dfn}[Toll Equilibrium State]
\label{def:TollEquilibrium}
The Toll Equilibrium (TE) is defined as a state in which no commuter can reduce their generalized cost by unilaterally changing their residential location or departure time, given the optimal dynamic tolls.
These are the time-varying tolls that eliminate queuing and support the system-optimal flow pattern.
\end{dfn}
We derive these tolls below as the multipliers of a linear program.
Let $p_i(t)$ denote the congestion toll charged at bottleneck $i \in \ClI$ for commuters arriving at the destination at time $t \in \ClT$.
The endogenous variables in the toll equilibrium problem are the cost and price variables and the flows.
The cost and price variables are the land rent $r_{i}$, the equilibrium cost $\pi(k)$ for type-$k$ commuters, and the congestion tolls $p_{i}(t)$.
The flows are the location--type distribution $Q_i(k) \equiv \int_{t \in \ClT} q_{i}(k,t)\,\mathrm{d}t$, and the arrival flow rate at the destination $q_{i}(k,t)$.
\par
The optimal tolls eliminate every queue, so $w_{i}(t) = 0$ for all $i$ and $t$ in the TE state, and the generalized cost \cref{eq:GeneralizedCost} reduces to $r_{i} + \sum_{j;j\leq i} f_{j} + \sum_{j;j\leq i} p_{j}(t) + c(k,t)$.
In the TE state, the following commuters' choice condition holds:
\begin{align}
  &\begin{dcases}
    r_{i} + \sum_{j;j\leq i} f_{j} + \sum_{j;j\leq i} p_{j}(t) + c(k,t) = \pi(k)
   \quad &\mathrm{if}\quad q_{i}(k,t) > 0
     \\
     r_{i} + \sum_{j;j\leq i} f_{j} + \sum_{j;j\leq i} p_{j}(t) + c(k,t) \geq \pi(k)
     \quad &\mathrm{if}\quad q_{i}(k,t) = 0
   \end{dcases}
   &&\forall i \in \ClI, \quad \forall k \in \ClK, \quad \forall t \in \ClT,
   \label{eq:TE_CommuterChoiceCondition}
\end{align}
where $\pi(k)$ denotes the equilibrium cost for type-$k$ commuters.
Every location--arrival time pair that type-$k$ commuters use costs $\pi(k)$, and no other pair costs less.
The optimal tolls are positive only where the capacity binds:
\begin{align}
  &\begin{dcases}
    \sum_{j;j\geq i} \int_{k \in \ClK} q_{j}(k,t) \mathrm{d} k = \mu_{i}
    \quad &\mathrm{if}\quad p_{i}(t) > 0
    \\
    \sum_{j;j\geq i} \int_{k \in \ClK} q_{j}(k,t) \mathrm{d} k \leq \mu_{i}
    \quad &\mathrm{if}\quad p_{i}(t) = 0
  \end{dcases}
  &&\forall i \in \ClI, \quad \forall t \in \ClT.
  \label{eq:TE_TollComplementarity}
\end{align}
With no queuing delay, the bottleneck queuing condition \eqref{Eq:QueueCondRevised} reduces to the capacity inequality in \eqref{eq:TE_TollComplementarity}, and \eqref{eq:TE_TollComplementarity} adds the complementarity between the toll and the capacity that determines the optimal toll.
The flows, the tolls, and the rents are nonnegative, $q_{i}(k,t) \geq 0$, $p_{i}(t) \geq 0$, and $r_{i} \geq 0$, and the equilibrium cost $\pi(k) \geq 0$ is determined up to the normalization of the rents, $\TE{r}_{I} = 0$.
We formulate the toll equilibrium as the following linear complementarity problem, referred to as \texttt{[TE-LCP]}, with $w_{i}(t) = 0$ substituted into \eqref{Eq:TauConsistency} and \eqref{Eq:OutflowRelation}:
\begin{align}
  \texttt{[TE-LCP]} \quad \textnormal{Find} \quad 
  &\left[
    \Vtq, \Vtr, \Vtpi,  \Vtp
  \right]
  \\
  \textnormal{s.t.} \quad
  &\begin{dcases}
   \textnormal{Consistency condition of arrival time~\eqref{Eq:TauConsistency},}
   \\
   \textnormal{Flow conservation conditions~\eqref{Eq:OutflowRelation},}
   \\
   \textnormal{Land market-clearing condition~\eqref{eq:LandMarketClearingCondition},}
   \\
   \textnormal{Demand conservation condition~\eqref{eq:TypeConservationCondition},}
   \\
   \textnormal{Commuters' choice condition~\eqref{eq:TE_CommuterChoiceCondition},}
   \\
   \textnormal{Capacity and toll complementarity condition~\eqref{eq:TE_TollComplementarity}.}
  \end{dcases}
\end{align}
\par
We can transform \texttt{[TE-LCP]} into an equivalent linear program whose optimality conditions are the complementarity conditions of \texttt{[TE-LCP]}.
With no queuing delay, the consistency condition of arrival time \eqref{Eq:TauConsistency} holds trivially, the departure time maps reduce to $\dot{\sigma}_{i}(t) = 1$, and the capacity inequality of \eqref{eq:TE_TollComplementarity} is the capacity constraint on the arrival flows, \cref{eq:TE-LP-Bottleneck} below, whose multiplier is the toll $p_{i}(t)$.
We thus obtain the toll equilibrium state by solving the following linear program, referred to as \texttt{[TE-LP]}:
  \begin{align}
      \texttt{[TE-LP]} \notag
      \\
      \min_{\Vtq}.
      \quad &
      Z^{\mathrm{TE}}(\Vtq) \equiv
      \sum_{i \in \ClI} \int_{t \in \ClT} \int_{k \in \ClK} 
      \left( c(k,t) + \sum_{j;j\leq i} f_{j} \right) q_{i}(k,t)
      \mathrm{d} k \mathrm{d} t 
      \\
      \mbox{s.t.} \quad 
      &\sum_{j;j\geq i} \int_{k \in \ClK} q_{j}(k,t) \mathrm{d} k
      \leq \mu_{i}
      &&\forall i \in \ClI, \quad \forall t \in \ClT,
      \quad [p_{i}(t)]
      \label{eq:TE-LP-Bottleneck}
      \\
      &\int_{t \in \ClT} \int_{k \in \ClK} q_{i}(k,t) \mathrm{d}k \mathrm{d}t 
      \leq a_{i}
      &&\forall i \in \ClI
      \quad [r_{i}]
      \label{eq:TE-LP-Land}
      \\
      &\sum_{i \in \ClI} \int_{t \in \ClT}  q_{i}(k,t) \mathrm{d}t
       \geq s(k)
      &&\forall k \in \ClK
      \quad [\pi(k) ]
      \label{eq:TE-LP-Type}
 \end{align}
Variables in brackets represent the Lagrange multipliers associated with their respective constraints.
The solution to this problem is denoted by the superscript $\mathrm{TE}$.
\par
The problem \texttt{[TE-LP]} is a convex program, and under the standard strong-duality conditions for programs of this class its Karush--Kuhn--Tucker (KKT) conditions are necessary and sufficient for optimality \citep{Luenberger1997-la}.
These KKT conditions are identical to the equilibrium conditions of the problem \texttt{[TE-LCP]}: the Lagrange multiplier $\pi(k)$ corresponds to the equilibrium cost, $r_{i}$ to the land rent, and $p_{i}(t)$ to the congestion toll.
Thus, solving the LP is equivalent to finding the toll equilibrium, and the solution of the LP gives the equilibrium flow, cost, and toll patterns simultaneously.
The KKT conditions are given as follows:
 \begin{align}
    &\begin{dcases}
      \sum_{j;j\geq i} \int_{k \in \ClK} \TE{q}_{j}(k,t) \mathrm{d} k
      =  \mu_{i}
      \quad &\mathrm{if}\quad \TE{p}_{i}(t) > 0
      \\
      \sum_{j;j\geq i} \int_{k \in \ClK} \TE{q}_{j}(k,t) \mathrm{d} k
      \leq  \mu_{i}
      \quad &\mathrm{if}\quad \TE{p}_{i}(t) = 0
    \end{dcases}
    &&
    \forall i \in \ClI, \quad \forall t \in \ClT,
    \label{eq:TE-KKT_BottleneckCapacityCondition}
    \\
    &\begin{dcases}
    \int_{t \in \ClT} \int_{k \in \ClK} 
    \TE{q}_{i}(k,t) \mathrm{d}k \mathrm{d}t = a_{i},
    &\mathrm{if} \quad \TE{r}_{i} > 0 
    \\
    \int_{t \in \ClT} \int_{k \in \ClK} 
    \TE{q}_{i}(k,t) \mathrm{d}k \mathrm{d}t 
    \leq a_{i},
    &\mathrm{if} \quad \TE{r}_{i} = 0
    \end{dcases}
    &&\forall i \in \ClI,
    \label{eq:TE-KKT_LandMarketClearingCondition}
   \\   
   &\begin{dcases}
    \sum_{i \in \ClI} \int_{t \in \ClT} 
    \TE{q}_{i}(k,t) \mathrm{d}t= s(k) 
    &\mathrm{if} \quad \TE{\pi}(k) > 0
    \\
    \sum_{i \in \ClI} \int_{t \in \ClT} 
    \TE{q}_{i}(k,t) \mathrm{d}t \geq s(k)
    &\mathrm{if} \quad \TE{\pi}(k) = 0
  \end{dcases}
  &&\forall k \in \ClK,
  \label{eq:TE-KKT_TypeConservationCondition}
  \\
  &\begin{dcases}
    \TE{r}_{i} + \sum_{j;j\leq i} f_{j} + \sum_{j;j\leq i} \TE{p}_{j}(t) + c(k,t) = \TE{\pi}(k)
   \quad &\mathrm{if}\quad \TE{q}_{i}(k,t) > 0
     \\
     \TE{r}_{i} + \sum_{j;j\leq i} f_{j} + \sum_{j;j\leq i} \TE{p}_{j}(t) + c(k,t) \geq \TE{\pi}(k)
     \quad &\mathrm{if}\quad \TE{q}_{i}(k,t) = 0
   \end{dcases}
   \notag
   \\
   &{} &&\forall i \in \ClI, \quad \forall k \in \ClK, \quad \forall t \in \ClT,
   \label{eq:TE-KKT_CommuterChoiceCondition}
  \end{align}
Condition~\eqref{eq:TE-KKT_BottleneckCapacityCondition} states that the toll of a bottleneck is positive only when its capacity binds.
Conditions~\eqref{eq:TE-KKT_LandMarketClearingCondition} and \eqref{eq:TE-KKT_TypeConservationCondition} are the land market clearing and demand conservation conditions, and \eqref{eq:TE-KKT_CommuterChoiceCondition} is the commuters' choice condition \eqref{eq:TE_CommuterChoiceCondition}, under which all type-$k$ commuters attain the same equilibrium cost $\TE{\pi}(k)$.

\subsection{TE flow pattern}
\label{subsec:TE_flow_pattern}
We derive the TE flow pattern from two properties of the KKT system of \texttt{[TE-LP]}.
First, the constraint set \cref{eq:TE-LP-Bottleneck} separates by bottleneck, forcing a \emph{spatial} sorting of origin flows at each time.
Second, with origin flows aggregated, the type--time subproblem has the form of a Monge--Kantorovich optimal transport problem, which yields a \emph{temporal} sorting under submodularity.
Combining the two gives the flow pattern of \cref{thm:TE_FlowPattern}.
To characterize the TE solution, we first introduce the following assumption on the capacity pattern.
\begin{asm}[Capacity ordering]
  \label{asm:caps}
  The bottleneck capacities strictly decrease toward the upstream,
  $\mu_{1} > \mu_{2} > \cdots > \mu_{I} > 0$.
\end{asm}
The assumption is motivated by the cumulative through traffic $\sum_{j \geq i} a_{j}$, which increases toward the CBD: downstream bottlenecks carry more cumulative traffic and require more capacity, as urban highway corridors show with lane count increasing toward the CBD.
\par
We call bottleneck $i$ \emph{active} at $t$ when its toll is positive, $\TE{p}_{i}(t) > 0$, and \emph{slack} otherwise; by the complementarity condition \cref{eq:TE-KKT_BottleneckCapacityCondition}, the capacity constraint of an active bottleneck binds.
The two labels refer to the toll: the flow through a slack bottleneck does not exceed its capacity and may equal it.
The \emph{frontier bottleneck} $\ell(t)$ is the most downstream active bottleneck at $t$, with $\ell(t) \DEF I+1$ when no bottleneck is active.
We define the differential capacity $\overline{\mu}_{i} \equiv \mu_{i} - \mu_{i+1}$ for all $i \in \ClI \setminus \{ I \}$, and $\overline{\mu}_{I} \equiv \mu_{I}$.
Let $\TE{\ClT}_{i} \subseteq \ClT$ be the set of arrival times at the destination for commuters originating from origin $i$ in the TE flow pattern, that is, the support of $\int_{k \in \ClK} \TE{q}_{i}(k,t) \mathrm{d}k$.
We call $\TE{\ClT}_{i}$ the arrival time window of origin $i$.\footnote{The time windows are determined by a low-dimensional nonlinear system solved sequentially from the most upstream bottleneck, as described at the end of \cref{subsec:TE_cost_pattern}. Until then we take them as given.}
\par
Let $m(t) \equiv \sum_{i \in \ClI} \int_{k \in \ClK} \TE{q}_{i}(k,t) \mathrm{d} k$ denote the aggregate arrival rate at the destination.
The capacity constraints of the active bottlenecks determine the arrival flow rate of the origins between them.
Define the active set and, through the extended boundaries $\overline{B}(t) = B(t) \cup \{0, I+1\}$ with $\mu_{0} = +\infty$ and $\mu_{I+1} = 0$, the parent and upstream active bottlenecks of each origin,
\begin{align}
  B(t) = \{ i \in \ClI : \TE{p}_{i}(t) > 0 \},
  \quad
  b^{-}_{i}(t) = \max \{ j \in \overline{B}(t) : j \leq i \},
  \quad
  b^{+}_{i}(t) = \min \{ j \in \overline{B}(t) : j > i \}.
  \label{eq:parent}
\end{align}
$b^{-}_{i}(t)$ is the nearest active bottleneck at or downstream of $i$, its parent, and $b^{+}_{i}(t)$ the nearest one upstream; every bottleneck $j$ with $b^{-}_{i}(t) < j < b^{+}_{i}(t)$ is slack.
\begin{lem}
  \label{lem:SpatialSorting_TE}
  Under \cref{asm:caps}, for every $t$ and $i$ the arrival flow of the origins $j \in [b^{-}_{i}(t), b^{+}_{i}(t))$ in the TE state satisfies
  \begin{align}
    \sum_{\max\{1, b^{-}_{i}(t)\} \leq j < b^{+}_{i}(t)} \int_{k \in \ClK} \TE{q}_{j}(k,t) \mathrm{d} k
    =
    \begin{dcases}
      \mu_{b^{-}_{i}(t)} - \mu_{b^{+}_{i}(t)} & b^{-}_{i}(t) \geq 1,
      \\
      m(t) - \mu_{b^{+}_{i}(t)} & b^{-}_{i}(t) = 0,
    \end{dcases}
    \label{eq:runsum}
  \end{align}
  with $\mu_{b^{+}_{i}(t)} = 0$ when $b^{+}_{i}(t) = I+1$.
\end{lem}
\begin{prf}
  See Appendix~\ref{appendix:Proof_of_Lemma_SpatialSorting_TE}.
\end{prf}
When bottlenecks $i$ and $i+1$ are both active, the sum reduces to the single origin $i$, whose arrival flow rate equals its differential capacity:
\begin{align}
  &\int_{k \in \ClK} \TE{q}_{i}(k,t) \mathrm{d} k  = \overline{\mu}_{i}
  &&\forall i \in \ClI, \quad \forall t \text{ at which bottlenecks } i \text{ and } i{+}1 \text{ are active},
  \label{eq:qi=mu_i}
\end{align}
with the convention that the virtual bottleneck $I+1$, of capacity $\mu_{I+1} \equiv 0$, is always active.
\par
\begin{figure}[tbp]
    \center
    \includegraphics[width=0.4\linewidth]{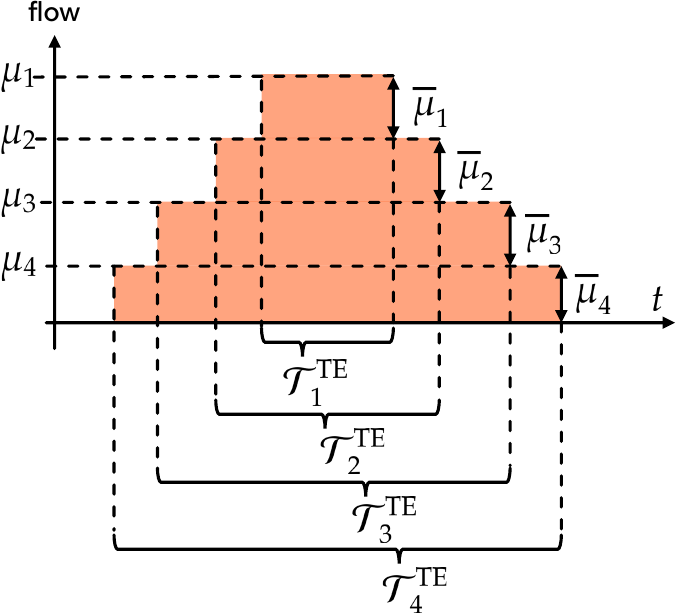}
    \caption{Aggregate arrival flow in the TE state.}
    \label{fig:agg_flow}
 \end{figure}

\Cref{eq:runsum} does not determine how the flow is divided among the origins that slack bottlenecks separate.
To remove this arbitrariness and keep the analysis transparent, the rest of this section considers the case in which the flow of each origin is determined.
A bottleneck is \emph{false} when it is slack at every arrival time \citep{Osawa2018-ht}, and a commuter arrives \emph{toll free} when every bottleneck that the commuter passes is slack at the arrival time.
The following two assumptions specify this case.\footnote{The two assumptions correspond to the assumption of \citet{Sakai2024-wy} that the toll of a bottleneck is positive exactly when its origin arrives.}
\begin{asm}[No false bottleneck]
  \label{asm:nofalse}
  Every bottleneck is active at some arrival time.
\end{asm}
\begin{asm}[No toll-free arrivals]
  \label{asm:notollfree}
  At every arrival time $t$, only the origins at or upstream of the frontier bottleneck, $i \geq \ell(t)$, arrive at the destination.
\end{asm}
We first show that the following property holds under \cref{asm:caps,asm:nofalse}.
\begin{lem}
  \label{lem:block}
  Suppose that \cref{asm:caps,asm:nofalse} hold.
  If bottleneck $i$ is active at $t$, then every bottleneck upstream of $i$ is active at $t$:
  \begin{align}
    &\TE{p}_{i}(t) > 0 \;\Longrightarrow\; \TE{p}_{j}(t) > 0
    &&\forall i \in \ClI, \quad \forall j > i, \quad \forall t \in \ClT.
    \label{eq:block}
  \end{align}
\end{lem}
\begin{prf}
  See Appendix~\ref{subsec:prf_block}.
\end{prf}
We refer to \cref{eq:block} as the upstream toll property.
Moreover, if \cref{asm:notollfree} also holds, bottlenecks $i$ and $i+1$ are active whenever origin $i$ arrives, so \cref{eq:qi=mu_i} gives its arrival rate.
\begin{lem}
  \label{lem:WindowNesting_TE}
  Under \cref{asm:caps,asm:nofalse,asm:notollfree}, the time windows of upstream origins encompass those of downstream origins, i.e.:
  \begin{align}
    &\TE{\ClT}_{i+1} \supseteq \TE{\ClT}_{i}
    &&\forall i \in \ClI \setminus \{ I \}.
    \label{eq:Ti_Ti-1}
  \end{align}
\end{lem}
\begin{prf}
  See Appendix~\ref{subsec:prf_WindowNesting}.
\end{prf}
\Cref{eq:Ti_Ti-1} is the spatial sorting property: the time window of each origin contains that of the origin directly downstream.
\Cref{fig:agg_flow} illustrates the resulting layered aggregate arrival flow pattern for four bottlenecks.
The horizontal axis is the destination arrival time and the vertical axis the aggregate arrival rate.
Each origin $i$ contributes a layer of height $\overline{\mu}_{i}$ on its arrival time window $\TE{\ClT}_{i}$, and the time windows are nested with the downstream origins innermost, $\TE{\ClT}_{1} \subseteq \cdots \subseteq \TE{\ClT}_{I}$.
The aggregate rate therefore steps up from $\mu_{I}$ on the outermost time window to $\mu_{1}$ at the center of the peak.
Since origin $i$ arrives at the rate $\overline{\mu}_{i}$ over its whole time window, land market clearing gives the time window $\TE{\ClT}_{i}$ the total length $a_{i}/\overline{\mu}_{i}$, and the nesting \cref{eq:Ti_Ti-1} requires
\begin{align}
  &\frac{a_{i}}{\overline{\mu}_{i}} \leq \frac{a_{i+1}}{\overline{\mu}_{i+1}}
  &&\forall i \in \ClI \setminus \{ I \}.
  \label{eq:fa_necessary}
\end{align}
This condition on the land supply and the capacities is necessary for \cref{asm:caps,asm:nofalse,asm:notollfree} to hold together.

\par
We next establish the temporal sorting property of the aggregate flow by type, $\sum_{i \in \ClI} \TE{q}_{i}(k,t)$ for each $k \in \ClK$.
Aggregating the layered pattern over origins into the aggregate arrival plan $Q(k,t) \equiv \sum_{i \in \ClI} q_{i}(k,t)$, the arrival flow of type $k$ at time $t$ summed over the origins, reformulates the TE problem as
\begin{align}
  \texttt{[TE-Sub]} \quad
  \min_{Q(k,t)}. \quad &
  \int_{t \in \ClT} \int_{k \in \ClK} c(k,t) Q(k,t) \mathrm{d} k \mathrm{d} t
  \\
  \mbox{s.t.} \quad
  &\int_{k \in \ClK} Q(k,t) \mathrm{d} k = m(t)
  &&\forall t \in \ClT,
  \\
  &\int_{t \in \ClT} Q(k,t) \mathrm{d} t = s(k)
  &&\forall k \in \ClK,
  \label{eq:TE-Sub_TypeConservation}
\end{align}
where $m(t)$ is the aggregate arrival rate defined above.
The total free-flow travel time in the objective function is a constant and does not affect the optimal solution, so the term is omitted here.
\par
The spatial sorting determines the arrival profile $m(t)$.
Every origin $j \geq \ell(t)$ passes the frontier bottleneck, so these origins together arrive at its capacity $\mu_{\ell(t)}$.
The origins downstream of the frontier bottleneck pass only slack bottlenecks and arrive without paying a toll.
Hence, with $\mu_{I+1} \equiv 0$,
\begin{align}
  m(t) = \mu_{\ell(t)} + \sum_{j; j < \ell(t)} \int_{k \in \ClK} \TE{q}_{j}(k,t) \mathrm{d} k,
  \label{eq:mprofile}
\end{align}
the capacity of the frontier bottleneck plus the toll-free arrivals.
Under \cref{asm:caps,asm:nofalse,asm:notollfree}, the toll-free arrivals vanish, and \cref{eq:mprofile} reduces to the staircase $m(t) = \mu_{\ell(t)}$, which takes the value $\mu_{i}$ on $\TE{\ClT}_{i} \setminus \TE{\ClT}_{i-1}$.\footnote{Arrivals at times at which no bottleneck is active are toll free; at such times, $m(t)$ follows the demand by \cref{eq:mprofile}. A bottleneck whose capacity exceeds the peak arrival rate $\max_{t} m(t)$ is never active, that is, it is a false bottleneck; it keeps its origin, population, and rent and only carries no toll.}
\par
\begin{figure}[tbp]
  \centering
  \begin{tikzpicture}[font=\small, scale=0.98]
    % ---- left panel: demand distribution s(k) over preferred time ----
    \draw[->] (0.3,-0.1) -- (0.3,2.95);
    \draw[->] (0.1,0) -- (4.3,0) node[below] {$k$};
    \shade[left color=orange!12, right color=orange!70]
      plot[smooth,tension=0.5] coordinates {(1.1,0)(1.3,0.18)(1.5,0.69)(1.7,1.38)(1.9,2.06)(2.1,2.57)(2.3,2.75)(2.5,2.57)(2.7,2.06)(2.9,1.38)(3.1,0.69)(3.3,0.18)(3.5,0)}
      -- cycle;
    \draw[thick] plot[smooth,tension=0.5] coordinates {(1.1,0)(1.3,0.18)(1.5,0.69)(1.7,1.38)(1.9,2.06)(2.1,2.57)(2.3,2.75)(2.5,2.57)(2.7,2.06)(2.9,1.38)(3.1,0.69)(3.3,0.18)(3.5,0)};
    \node at (2.3,0.7) {$s(k)$};
    \node[align=center] at (2.15,-0.6) {distribution of preferred arrival time};
    % ---- right panel: arrival rate m(t) over actual time ----
    \draw[->] (6.8,-0.1) -- (6.8,3.05);
    \draw[->] (6.6,0) -- (11.0,0) node[below] {$t$};
    % demand carried to the actual-time axis (sharper, compact support inside supp m; equal mass)
    \draw[dashed,gray] plot[smooth,tension=0.5] coordinates {(7.8,0)(8.0,0.18)(8.2,0.69)(8.4,1.38)(8.6,2.06)(8.8,2.57)(9.0,2.75)(9.2,2.57)(9.4,2.06)(9.6,1.38)(9.8,0.69)(10.0,0.18)(10.2,0)};
    \node[gray] at (9.55,2.2) {$s$};
    % arrival rate m(t): staircase of frontier capacities; supp s lies within supp m (BN i+1 also capacity limited)
    \shade[left color=orange!12, right color=orange!70]
      (7.59,0) -- (7.59,0.65) -- (8.25,0.65) -- (8.25,1.35) -- (8.65,1.35) -- (8.65,1.95) -- (9.35,1.95) -- (9.35,1.35) -- (9.75,1.35) -- (9.75,0.65) -- (10.41,0.65) -- (10.41,0) -- cycle;
    \draw[thick]
      (7.59,0) -- (7.59,0.65) -- (8.25,0.65) -- (8.25,1.35) -- (8.65,1.35) -- (8.65,1.95) -- (9.35,1.95) -- (9.35,1.35) -- (9.75,1.35) -- (9.75,0.65) -- (10.41,0.65) -- (10.41,0);
    \draw[dashed] (6.8,1.95) -- (9.35,1.95) node[left,pos=0] {$\mu_{1}$};
    \draw[dashed] (6.8,1.35) -- (9.75,1.35) node[left,pos=0] {$\mu_{i}$};
    \draw[dashed] (6.8,0.65) -- (10.41,0.65) node[left,pos=0] {$\mu_{i+1}$};
    \node at (6.62,1.66) {$\vdots$};
    \node at (8.95,0.82) {$m(t)$};
    \node[align=center] at (9.0,-0.6) {distribution of feasible arrival time};
    % ---- transport labels and maps ----
    \node at (5.4,3.6) {transport cost $\;c(k,t)$};
    \draw[->,line width=1.1pt] (5.4,3.38) -- (5.4,3.08);
    \node at (5.4,2.88) {optimal transport $\;Q(k,t)$};
    \draw[->,line width=0.8pt] (2.9,2.35) .. controls (4.8,2.7) and (6.3,2.6) .. (7.6,1.85);
  \end{tikzpicture}
  \caption{The TE assignment \texttt{[TE-Sub]} as an optimal transport problem.}
  \label{fig:optimal_transport}
\end{figure}
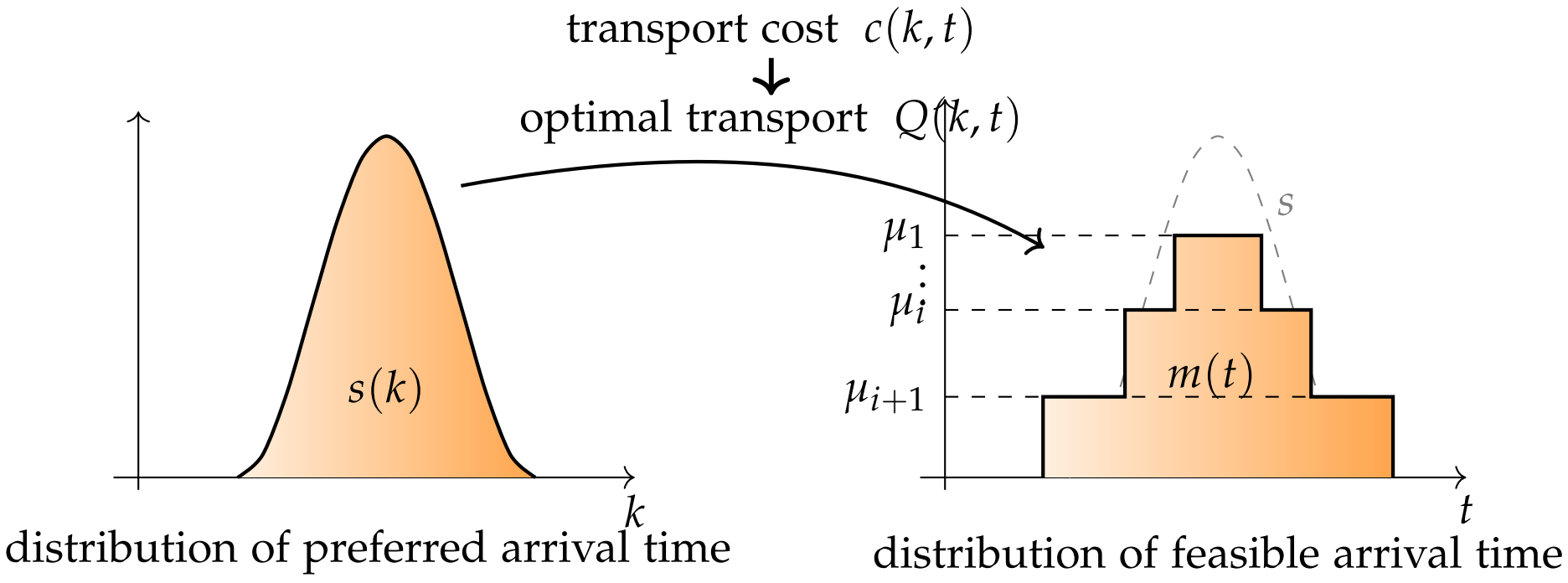

The problem \texttt{[TE-Sub]} has the same mathematical structure as the optimal transport problem in operations research and transportation science.
This problem is commonly referred to as the Monge--Kantorovich problem~\citep{Rachev1998-bb,Villani2008-qr}.
\Cref{fig:optimal_transport} depicts this structure: the preferred arrival time distribution is transported to the feasible arrival time distribution at the schedule delay cost $c(k,t)$.
In the figure, the demand distribution $s(k)$ on the left is transported to the arrival rate $m(t)$ on the right, and the two carry the same mass.
The arrival rate $m(t)$ is the staircase of frontier capacities, which is lower and wider than the demand distribution $s(k)$.
The optimal plan $Q(k,t)$ minimizes the total transport cost.
When the schedule delay cost function $c(k,t)$ is submodular, an analytical solution follows from optimal transport theory.
Finding the analytical solution of the subproblem then reduces to verifying submodularity.
  \begin{dfn}
    \label{dfn:SubModular}
    A cost function $c:\mathbb{R}^{2} \to \mathbb{R}$ is submodular if $c(x, y) + c(x', y') \leq c(x, y') + c(x', y)$ for all $x \leq x'$, $y \leq y'$; strictly submodular if the inequality is strict whenever $x < x'$ and $y < y'$; and supermodular if the inequality is reversed.
  \end{dfn}
  \begin{lem}
    \label{lem:5_Submodular}
    Under condition (C4), the schedule delay cost function $c(k,t)$ is submodular:
    \begin{align}
      &c(k,t) + c(k', t') \leq c(k', t) + c(k, t')
      &&\forall t \leq t', \quad k\leq k'
      \label{eq:Submodular}
    \end{align}
  \end{lem}
  \begin{prf}
    See Appendix~\ref{subsec:prf_lem_5_Submodular}.
  \end{prf}
  In words, matching earlier-preferring types to earlier arrival times weakly lowers the total cost; optimal transport theory turns this exchange property into a global sorting of types over arrival times.
  Define the map $T(k)$ as the destination arrival time of type-$k$ commuters in the TE state.
  Combining \cref{lem:5_Submodular} with standard optimal transport theory (\cref{thm:5_Frechet} in \cref{sec:OptimalTransport}) yields the optimal transport map of the TE state:

 \begin{lem}
  \label{cor:OptimalTransportMap_TE}
  For any arrival profile $m(t)$, under the submodularity of $c$ (\cref{lem:5_Submodular}), the optimal transport map $T(k)$ in the TE state is given by
  \begin{align}
    T(k) &= M^{-1}(S(k))
    &&\forall k \in \ClK,
    \\
    &S(k) = \int^{k}_{k^{-}} s(\xi) \mathrm{d}\xi,
    \\
    &M(t) = \int^{t}_{t^{-}} m(\tau) \mathrm{d}\tau,
  \end{align}
  where $M^{-1}(u) \DEF \inf\{ t \in \ClT : M(t) \geq u \}$ is the generalized inverse of the cumulative arrival flow $M(t)$, which need not be strictly increasing where $m(t) = 0$.
  At $u = 0$, we set $M^{-1}(0) \DEF \inf\{ t \in \ClT : M(t) > 0 \}$, the first arrival time.
 \end{lem}
 The functions $M(t)$ and $S(k)$ are the cumulative distributions of the aggregate arrival capacity and the demand distribution, respectively.
 The optimal transport map $T(k)$ maps the preferred arrival time $k$ to the actual destination arrival time $t$ in the TE state, preserving the rank order of the cumulative distributions.
 \par
 The solution to the problem \texttt{[TE-Sub]} has the following property, which is known as the temporal sorting property in optimal transport theory:
  \begin{lem}
    \label{lem:TemporalSorting_TE}
    Under the submodularity of $c$ (\cref{lem:5_Submodular}), the monotone plan induced by the map $T$ is an optimal solution of \texttt{[TE-Sub]}, and on its support
    \begin{align}
      &k < k' \Longrightarrow t \leq t'
      \label{eq:TemporalSorting_TE}
    \end{align}
    for any $(k,t)$ and $(k',t')$ with $\TE{Q}(k,t) > 0$ and $\TE{Q}(k',t') > 0$.
    When the submodularity is strict, every optimal solution has this monotone support.
  \end{lem}
  \Cref{lem:TemporalSorting_TE} follows from \cref{lem:5_Submodular} and \cref{thm:5_Frechet}.
  Strict submodularity rules out non-monotone optimal plans.
  When the optimal plan is not unique, we select the monotone plan induced by $T$ throughout.
  \par
  Let us define $\ClK_{i}$ as the set of preferred arrival times of commuters residing at location $i$ in the TE state, i.e., the support of $\TE{Q}_{i}(k) \equiv \int_{t \in \ClT} \TE{q}_{i}(k,t) \mathrm{d}t$, and write $k^{-}_{i} \DEF \inf \ClK_{i}$ and $k^{+}_{i} \DEF \sup \ClK_{i}$ for its extremes.
  Analogously, let $\TE{\ClT}_{i,k} \subseteq \TE{\ClT}_{i}$ denote the set of arrival times of type-$k$ commuters from origin $i$ in the TE state, i.e., the support of $\TE{q}_{i}(k,\cdot)$.
  When the type density $s(k)$ is atomless, \cref{eq:TemporalSorting_TE} concentrates $\TE{\ClT}_{i,k}$ on the single arrival time $T(k)$.
\par
Combining the spatial and temporal sorting properties gives the TE flow pattern.
\begin{thm}
  \label{thm:TE_FlowPattern}
  Suppose that \cref{asm:caps,asm:nofalse,asm:notollfree} hold and that $c$ is submodular (\cref{lem:5_Submodular}).
  Then the TE flow pattern has the following properties.
  \par
  (1) The arrival time windows are nested, $\TE{\ClT}_{1} \subseteq \TE{\ClT}_{2} \subseteq \cdots \subseteq \TE{\ClT}_{I}$, and each origin arrives at its differential capacity throughout its time window:
  \begin{align}
    &\int_{k \in \ClK} \TE{q}_{i}(k,t) \mathrm{d} k = \overline{\mu}_{i}
    &&\forall i \in \ClI, \quad \forall t \in \TE{\ClT}_{i}.
  \end{align}
  \par
  (2) The aggregate arrival rate is the capacity of the frontier bottleneck, $m(t) = \mu_{\ell(t)}$, which equals $\mu_{i}$ on $\TE{\ClT}_{i} \setminus \TE{\ClT}_{i-1}$.
  \par
  (3) The monotone plan induced by the map $T(k) = M^{-1}(S(k))$ of \cref{cor:OptimalTransportMap_TE} is an optimal aggregate arrival plan $\TE{Q}(k,t)$, and the only one when the submodularity is strict; in this plan, commuters with earlier preferred arrival times arrive earlier.
\end{thm}
\begin{prf}
  By \cref{lem:block} and \cref{asm:notollfree}, bottlenecks $i$ and $i+1$ are active whenever origin $i$ arrives, so property (1) follows from \cref{eq:qi=mu_i} and \cref{lem:WindowNesting_TE}.
  Property (2) is \cref{eq:mprofile} without toll-free arrivals.
  Property (3) is \cref{lem:TemporalSorting_TE}.
\end{prf}
\par
\begin{figure}[tbp]
  \centering
  % common frame of the location--type panels (6 locations, 20 type cells)
  \newcommand{\LocTypeFrame}[2]{%
    \foreach \y in {1,...,6}
      \draw (0.5,\y) -- (0.9,\y) node[left, black, font=\scriptsize] {\the\numexpr7-\y\relax};
    \draw[black] (0.5,0.5) rectangle (20.5,6.5);
    \node at (10.5, 9.3)[black, font=\scriptsize] {#1};
    \draw[-stealth, thick, black] (2.0, 7.8) -- (19.0, 7.8);
    \node at (1.6, 7.8)[left, black, font=\scriptsize] {#2};
    \node at (-2.2, 3.5) [rotate=90, black, font=\scriptsize] {Location $i$};
  }
  \newcommand{\SketchFrame}[1]{%
    \draw[black] (0.5,-6.5) -- (20.5,-6.5);
    \draw[black] (0.5,-6.5) -- (0.5,-2.0);
    \node at (0.5,-1.9)[above, black, font=\scriptsize] {#1};
  }
  \begin{minipage}[t]{0.32\columnwidth}
    \centering
    \begin{tikzpicture}[scale=0.19]
      % pyramid: the central types live everywhere, the outer types upstream
      \foreach \y in {1,...,6} {
        \pgfmathsetmacro{\xmin}{0.5 + 1.7*(\y-1)}
        \pgfmathsetmacro{\xmax}{20.5 - 1.7*(\y-1)}
        \draw[fill=ured!60, draw=ured!60] (\xmin,\y+0.5) rectangle (\xmax,\y-0.5);
      }
      \LocTypeFrame{Preferred arrival time $k$}{Early}
      \node at (19.4, 7.8)[right, black, font=\scriptsize] {Late};
      \SketchFrame{$s(k)$}
      \draw[ured, thick, domain=1:20, samples=60, smooth] plot (\x, {-6.5 + 4.0*exp(-((\x-10.5)/3.2)^2)});
    \end{tikzpicture}\\[2pt]
    {\footnotesize (a) Unimodal preferred arrival times}
  \end{minipage}%
  \hspace{0.04\columnwidth}%
  \begin{minipage}[t]{0.32\columnwidth}
    \centering
    \begin{tikzpicture}[scale=0.19]
      % two towers that widen upstream and merge: the window of the nearest origin has two intervals
      \foreach \y in {1,...,6} {
        \pgfmathsetmacro{\w}{1 + (6-\y)}
        \pgfmathsetmacro{\la}{max(0.5, 6.5-\w)}
        \pgfmathsetmacro{\ra}{6.5+\w}
        \pgfmathsetmacro{\lb}{14.5-\w}
        \pgfmathsetmacro{\rb}{min(20.5, 14.5+\w)}
        \draw[fill=ured!60, draw=ured!60] (\la,\y+0.5) rectangle (\ra,\y-0.5);
        \draw[fill=ured!60, draw=ured!60] (\lb,\y+0.5) rectangle (\rb,\y-0.5);
      }
      \LocTypeFrame{Preferred arrival time $k$}{Early}
      \node at (19.4, 7.8)[right, black, font=\scriptsize] {Late};
      \SketchFrame{$s(k)$}
      \draw[ured, thick, domain=1:20, samples=80, smooth] plot (\x, {-6.5 + 3.6*(exp(-((\x-6.5)/1.9)^2) + exp(-((\x-14.5)/1.9)^2))});
    \end{tikzpicture}\\[2pt]
    {\footnotesize (b) Bimodal preferred arrival times}
  \end{minipage}%
  \caption{Location--type distribution in the TE state under (a) unimodal and (b) bimodal preferred arrival times.}
  \label{fig:TE_LocTypeChoice_both}
\end{figure}
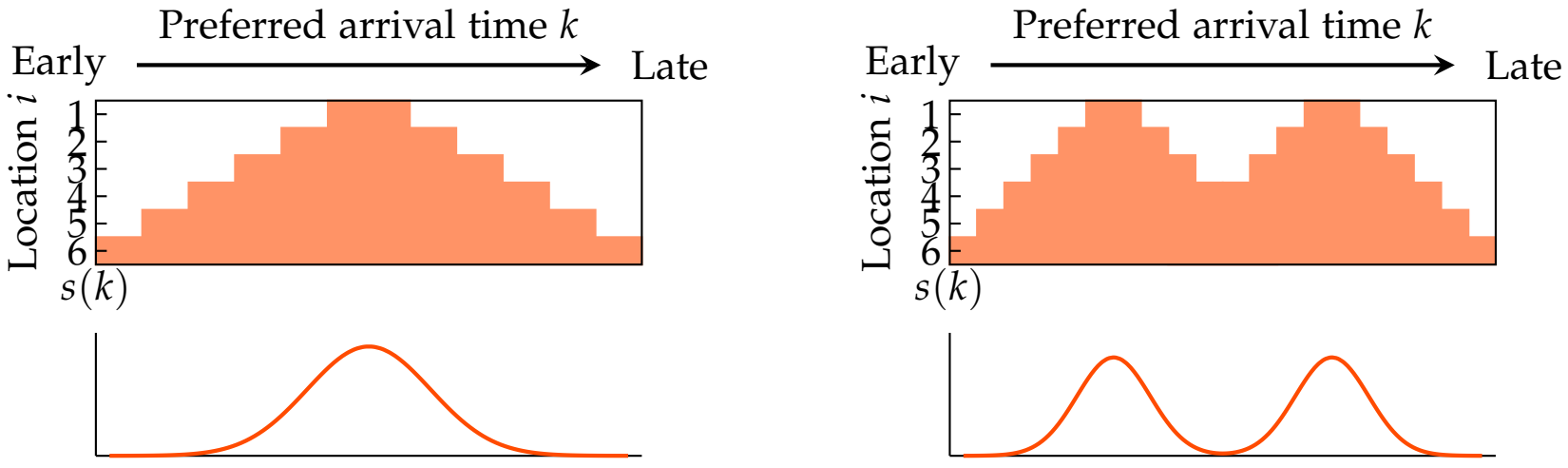

The two sorting properties together determine where each type of commuter lives in the TE state.
\Cref{fig:TE_LocTypeChoice_both}(a) sketches the location--type distribution that \cref{thm:TE_FlowPattern} implies under a unimodal distribution of preferred arrival times, whose density is drawn below the panel.
The horizontal axis represents the preferred arrival time $k$, while the vertical axis represents the residential location index.
The shaded area indicates the presence of commuters of the corresponding type residing at the corresponding location.
The figure shows three properties.
First, commuters whose preferred arrival times lie near the center of $\ClK$ are distributed across all residential locations.
Second, commuters whose preferred arrival times are early or late reside only in locations far from the CBD.
Third, the variety of commuter types is larger in residential areas farther from the CBD.
The reason is that central types arrive when every time window is open, whereas early and late types arrive only on the outer time windows, which belong to the upstream origins.
Panel (a) assumes \cref{asm:caps,asm:nofalse,asm:notollfree} and a demand under which every time window is a single interval.
Under the bimodal demand of \cref{fig:TE_LocTypeChoice_both}(b), the time window of the nearest origin consists of two intervals, and the three properties hold on each interval separately rather than for the center of $\ClK$ as a whole.
\par

\subsection{TE cost pattern}
\label{subsec:TE_cost_pattern}
Given the TE flow pattern of \cref{thm:TE_FlowPattern}, the cost pattern in the TE state (equilibrium costs, tolls, and land rents) follows constructively; the full derivation is in \cref{appendix:derivation_TE_cost}.
We state the derivation under \cref{asm:caps,asm:nofalse,asm:notollfree}.
  The derivative of the equilibrium cost $\TE{\pi}(k)$ with respect to the type $k$ is determined by the optimal transport map $T(k)$ alone and does not depend on these assumptions.
The equilibrium cost pattern $\TE{\pi}(k)$ is obtained from the Lagrange multiplier of the demand conservation constraint~\cref{eq:TE-Sub_TypeConservation} in the problem \texttt{[TE-Sub]}, which optimal transport theory and the map $T(k)$ of \cref{cor:OptimalTransportMap_TE} evaluate as
\begin{align}
  &\TE{\pi}(k) = c(k^{-}, T(k^{-})) + \sum_{j \in \ClI} f_{j} + \int^{k}_{k^{-}} \left. \diffp{c(k,t)}{k} \right|_{(k, t) = (\xi, T(\xi))} \mathrm{d} \xi
  &&\forall k \in \ClK,
  \label{eq:TE_pi}
\end{align}
where the constant $c(k^{-}, T(k^{-})) + \sum_{j \in \ClI} f_{j}$ enforces the boundary condition that the total toll of origin $i$, $\sum_{j;j\leq i} \TE{p}_{j}(t)$, vanishes at the endpoints of $\TE{\ClT}_{i}$.
The constant follows from the spatial sorting of the TE solution.
By \cref{lem:WindowNesting_TE}, the time window $\TE{\ClT}_{I}$ of the most upstream origin $I$ contains every other time window, so the earliest type $k^{-}$ resides at origin $I$ and arrives at the first endpoint $T(k^{-})$ of $\TE{\ClT}_{I}$.
The total toll of origin $I$ is zero at this endpoint, and the rent of origin $I$ is normalized to $\TE{r}_{I} = 0$ below, so the equilibrium cost of type $k^{-}$ is the sum of its schedule delay cost and the free-flow travel time.
When $s(k)$ vanishes near the lower end of $\ClK$, $k^{-}$ in \cref{eq:TE_pi} is taken as the lower end of the support of $s$, so that $T(k^{-})$ is the first arrival time.
The boundary condition follows from the choice condition rather than from complementarity alone.
The function $U(t) \DEF \max_{k \in \ClK}\{\TE{\pi}(k) - c(k,t)\}$ is continuous in $t$, equals $\TE{r}_{i} + \sum_{j;j\leq i}(\TE{p}_{j}(t) + f_{j})$ on $\TE{\ClT}_{i}$ by \cref{eq:TE-KKT_CommuterChoiceCondition}, and is at most $\TE{r}_{i} + \sum_{j;j\leq i} f_{j}$ just outside $\TE{\ClT}_{i}$, where origin $i$ does not arrive and the bottlenecks $1, \dots, i$ are slack by the upstream toll property (\cref{lem:block}).
Hence the total toll of origin $i$ tends to zero at both ends of every interval of $\TE{\ClT}_{i}$.
The room at the ends of $\ClT$ assumed in \cref{subsec:Network} is what makes an outside exist for the outermost time window; if a time window filled the whole period, a constant could be added to its toll without violating any condition.
The free-flow term $\sum_{j \in \ClI} f_{j}$ appears because $\TE{\pi}(k)$ is the multiplier of the full equilibrium problem, whereas \texttt{[TE-Sub]} omits the free-flow travel time from its objective.\footnote{This constant shifts $\TE{\pi}(k)$ uniformly across $k$ and leaves the flow and toll patterns unchanged.}
The tolls and the land rents are determined jointly by the commuter choice condition~\cref{eq:TE-KKT_CommuterChoiceCondition}.
The system nevertheless has a chain form that starts at the most upstream origin $I$, whose rent is normalized to $\TE{r}_{I} = 0$.
Given the rent $\TE{r}_{i}$, the choice condition at origin $i$ gives the total toll that its commuters pay,
\begin{align}
  &\sum_{j;j\leq i} \TE{p}_{j}(t) =
  \max_{k \in \ClK_{i}} \left\{
    \TE{\pi}(k) - c(k,t)
  \right\} - \TE{r}_{i} - \sum_{j;j\leq i} f_{j}
  &&\forall i \in \ClI, \quad \forall t \in \TE{\ClT}_{i}.
  \label{eq:TE_total_toll}
\end{align}
The boundary type $k^{+}_{i}$, the latest type at origin $i$, arrives at the end of $\TE{\ClT}_{i}$, where the tolls of bottlenecks $1, \dots, i$ vanish.
Its indifference between origins $i$ and $i+1$ then gives the next rent downstream,
\begin{align}
  &\TE{r}_{i} = \TE{r}_{i+1} + \sum_{j;j\leq i+1} \TE{p}_{j}(T(k^{+}_{i})) + f_{i+1}
  &&\forall i \in \ClI \setminus \{I\}.
  \label{eq:TE_rent}
\end{align}
Taking the maximum in \cref{eq:TE_total_toll} over $\ClK$ instead of $\ClK_{i}$ gives the same value, because the type arriving at $t$, $T^{-1}(t)$, belongs to $\ClK_{i}$.
Alternating \cref{eq:TE_total_toll} and \cref{eq:TE_rent} from $i = I$ down to $i = 1$ yields every rent and every total toll.
On $\TE{\ClT}_{i}$, the toll of bottleneck $i$ is the total toll of origin $i$ less that of origin $i-1$, which vanishes outside $\TE{\ClT}_{i-1}$ (the last step uses the nesting \cref{eq:Ti_Ti-1}).
Outside $\TE{\ClT}_{i}$, the toll of bottleneck $i$ is zero.
The equilibrium cost pattern $\TE{\pi}(k)$, the toll pattern $\TE{p}_{i}(t)$, and the land rent pattern $\TE{r}_{i}$ together constitute the cost pattern of the TE state.
\par
Given the optimal transport map $T(k)$, the equilibrium cost $\TE{\pi}(k)$, the toll patterns $\TE{p}_{i}(t)$, and the land rents $\TE{r}_{i}$ are all closed-form integrals or pointwise evaluations of $c(k,t)$.
The map $T(k)$ itself depends on the arrival time windows $\TE{\ClT}_{i}$ through the arrival profile $m(t)$ of \cref{eq:mprofile}.
Under \cref{asm:caps,asm:nofalse,asm:notollfree}, the time windows are determined sequentially from the most upstream bottleneck $I$ to bottleneck $1$ by a low-dimensional nonlinear system.
Its unknowns are the endpoints of the time windows.
Its equations are of two kinds.
The conditions on the widths of the time windows, $|\TE{\ClT}_{i}| = a_{i}/\overline{\mu}_{i}$, exhaust the population of origin $i$ at its differential capacity.
The conditions $\int_{\TE{\ClT}_{i}} \partial c(\kappa(\tau),\tau)/\partial t\,\mathrm{d}\tau = 0$ with $\kappa(t) \DEF T^{-1}(t)$ state that the total toll of origin $i$, whose slope along the map is $-\partial c/\partial t$ by \cref{eq:toll_slope}, returns to zero at the end of the time window.
The type $\kappa(t)$ depends on the time windows through $M(t)$, which is what makes the system nonlinear.
When a time window consists of several intervals, the condition on the width of the time window applies to their total length and the zero-integral condition to each interval.
Once the time windows are fixed, the arrival profile is the staircase $m(t) = \mu_{\ell(t)}$, the transport map is $T(k) = M^{-1}(S(k))$ by \cref{cor:OptimalTransportMap_TE}, and the cost pattern follows from \cref{eq:TE_pi,eq:TE_total_toll,eq:TE_rent}.
Without \cref{asm:notollfree}, the toll-free arrivals of the origins downstream of the frontier bottleneck enter $m(t)$ and are determined jointly with the time windows.

\section{No-toll Equilibrium}
\label{sec:NoTollEquilibrium}
This section derives the no-toll equilibrium (NE) from the TE state through the queue replacement principle (QRP).
\Cref{subsec:Definition_No-toll_Equilibrium} defines the NE state.
\Cref{subsec:QRP} states the QRP.
\Cref{subsec:Proof_QRP} gives the condition under which the QRP holds, uses it to derive the NE state from the TE solution, and delimits the capacity patterns where it applies.

\subsection{Definition}
\label{subsec:Definition_No-toll_Equilibrium}
When no congestion tolls are imposed, each commuter's generalized cost reduces to the land rent, travel time, and schedule delay components.
The generalized cost of a type-$k$ commuter residing at location $i$ and arriving at the destination at time $t$ is
\begin{align}
C_{i}(k, t)
&= r_{i} + \sum_{j; j \leq i} \left( w_{j}(t) + f_{j} \right) + c(k,t),
&&\forall i \in \ClI, \quad \forall k \in \ClK, \quad \forall t \in \ClT.
\end{align}
Each commuter chooses a residential location and a departure time so as to minimize this cost.
\begin{dfn}[No-toll Equilibrium State]
\label{def:No-tollEquilibrium}
The No-toll Equilibrium (NE) is defined as a state in which no commuter can reduce their generalized cost by unilaterally changing their residential location or departure time, given that no congestion tolls are imposed at any bottlenecks.
\end{dfn}
The cost minimization of each commuter reduces to the following choice condition:
\begin{align}
&\begin{dcases}
r_{i} + \sum_{j; j \leq i} \left( w_{j}(t) + f_{j} \right) + c(k,t) = \pi(k),
&\mathrm{if}\ q_{i}(k,t) > 0, \\
r_{i} + \sum_{j; j \leq i} \left( w_{j}(t) + f_{j} \right) + c(k,t) \geq \pi(k),
&\mathrm{if}\ q_{i}(k,t) = 0,
\end{dcases}
&&\forall i \in \ClI, \quad \forall k \in \ClK, \quad \forall t \in \ClT,
\label{eq:NE_CommuterChoiceCondition}
\end{align}
where $\pi(k)$ denotes the equilibrium cost for type-$k$ commuters.
Using this condition, together with the network flow dynamics and market-clearing conditions, we formulate the no-toll equilibrium problem as a linear complementarity problem (LCP), referred to as \texttt{[NE-LCP]}:
\begin{align}
\textnormal{\texttt{[NE-LCP]}} \quad
\textnormal{Find } \quad &
\left[
\Vtr, \Vtpi, \Vtq, \Vtw
\right] \\
\textnormal{s.t.} \quad
&\begin{dcases}
\textnormal{Consistency condition of arrival time~\eqref{Eq:TauConsistency},}
\\
\textnormal{Flow conservation conditions~\eqref{Eq:OutflowRelation},}
\\
\textnormal{Bottleneck queuing condition~\eqref{Eq:QueueCondRevised},}
\\
\textnormal{Land market-clearing condition~\eqref{eq:LandMarketClearingCondition},}
\\
\textnormal{Demand conservation condition~\eqref{eq:TypeConservationCondition},}
\\
\textnormal{Commuters' choice condition~\eqref{eq:NE_CommuterChoiceCondition}.}
\end{dcases}
\end{align}
The formulation of the no-toll equilibrium in this corridor network follows previous studies that refer to this state as a dynamic user equilibrium \citep{Akamatsu2015-ip, Fu2022-st, Sakai2024-dt, Sakai2024-wy}; we retain the ``no-toll equilibrium (NE)'' label throughout.

\subsection{Queue replacement principle}
\label{subsec:QRP}
The queue replacement principle (QRP) constructs the no-toll equilibrium state from the toll equilibrium state.
In the classical single-bottleneck departure time choice problem with homogeneous commuters, a time-varying toll that mimics the no-toll queuing delay pattern eliminates congestion without changing any commuter's arrival time, driving the system to the system optimal (SO) state~\citep{Vickrey1969-ic, Arnott1990-bottleneck, Hendrickson1981-cu, Laih1994-hi, Akamatsu2021-di}.
With the value of time normalized to one, the optimal toll thus equals the no-toll queuing delay, $\TE{p}(t) = \NE{w}(t)$, and conversely the no-toll queuing delay, and hence the NE flow pattern, is recovered from the SO toll pattern~\citep{Iryo2007-ne, Akamatsu2021-di}.
\Cref{fig:SingleQRP} illustrates this correspondence.
In the TE state, the optimal toll (b) spreads arrivals so that the bottleneck never queues, and the cumulative arrival and departure curves (a) coincide.
In the NE state, with no toll, arrivals exceed the capacity-limited departures, so the curves (c) separate and a queue forms with delay $\NE{w}(t)$ (d).
The toll (b) and the delay (d) have the same profile, $\TE{p}(t) = \NE{w}(t)$, so the toll replaces the queue.
\par

The QRP was extended to the corridor network with homogeneous preferred arrival times by \citet{Sakai2024-wy}.
Our contribution in this section is to show that the QRP continues to hold in the corridor network when commuters have heterogeneous preferred arrival times and residential locations are endogenous.
The QRP expresses the constructive correspondence between the toll pattern in the TE state and the queuing delay pattern in the NE state, and we formalize it for the multiple-bottleneck setting as follows:
\begin{dfn}[Queue Replacement Principle]
If there exists a no-toll equilibrium state such that the queuing delay pattern coincides with the optimal toll pattern in the toll equilibrium state, i.e.,
\begin{align}
&\NE{w}_{i}(t) = \TE{p}_{i}(t),
&&\forall i \in \ClI, \quad \forall t \in \ClT,
\end{align}
then the queue replacement principle (QRP) is said to hold.
\end{dfn}
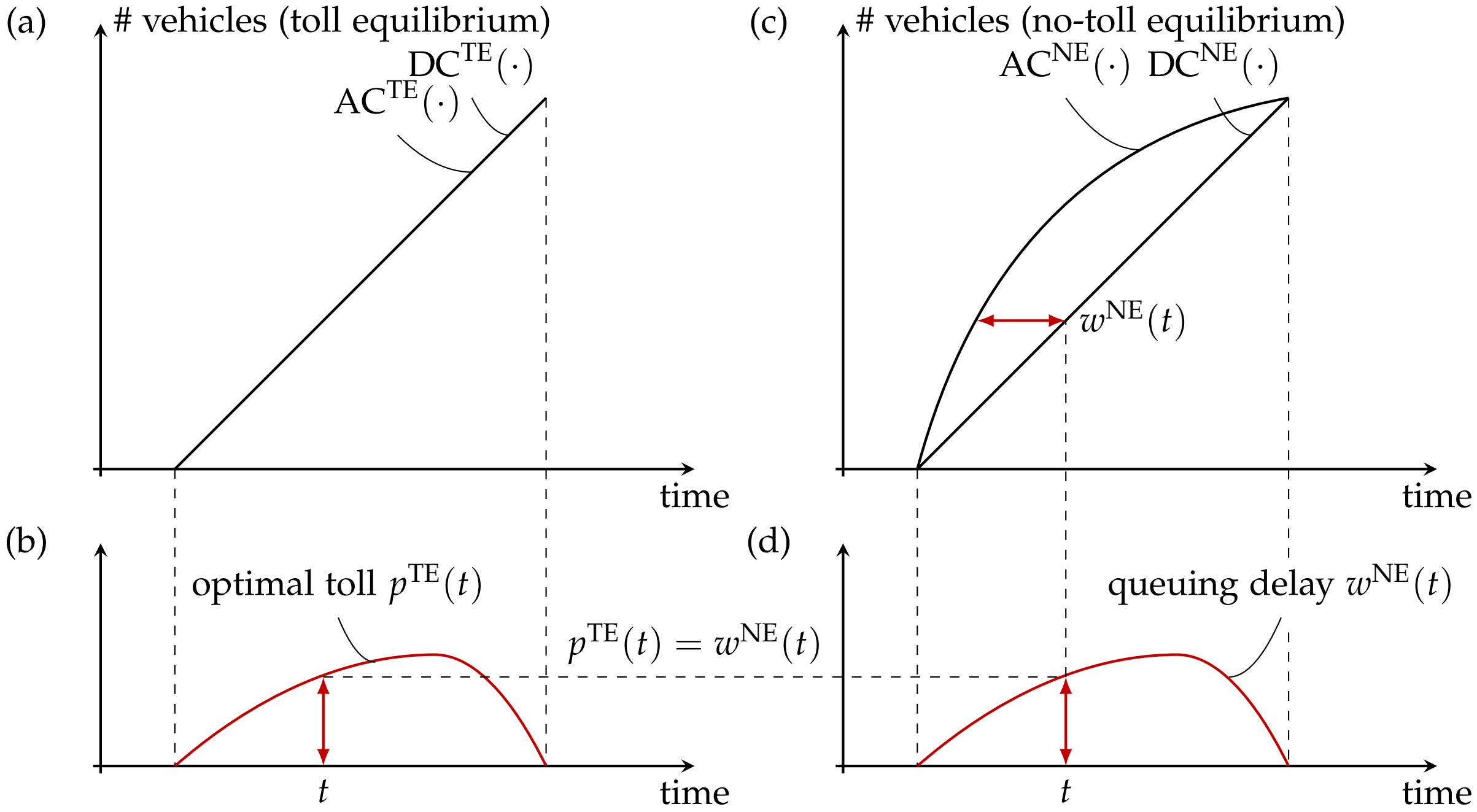
\begin{figure}[tbp]
	\centering
	\begin{tikzpicture}[scale=0.8]
		%x axis
		\draw[-stealth, thick] (-0.1, 4.0)--(8.0, 4.0) node[below] {time};
		\draw[-stealth, thick] (-0.1, 0.0)--(8.0, 0.0) node[below] {time};
		\draw[-stealth, thick] (9.9, 4.0)--(18.0, 4.0) node[below] {time};
		\draw[-stealth, thick] (9.9, 0.0)--(18.0, 0)   node[below] {time};
		%y axis
		\draw[-stealth, thick] (0.0, -0.1)--(0.0, 3.0) node[above] {};
		\draw[-stealth, thick] (0.0,  3.9)--(0.0, 10.0) node[right] { \# vehicles (toll equilibrium)} ;
		\draw[-stealth, thick] (10.0, -0.1)--(10.0, 3.0) node[above] {};
		\draw[-stealth, thick] (10.0,  3.9)--(10.0, 10.0) node[right] { \# vehicles (no-toll equilibrium)} ;
		%panel labels
		\draw node [align=left] at (-1.0,  10.0){(a)};
		\draw node [align=left] at (-1.0,  3.0){(b)};
		\draw node [align=left] at ( 9.0, 10.0){(c)};
		\draw node [align=left] at ( 9.0, 3.0){(d)};
		%TE cumulative curves
		\draw[-, thick] (1.0, 4.0) to (6.0, 9.0);
		\draw[thin](5.0, 8.0) parabola (4.0, 8.5) node [anchor=south]{$\TE{\mathrm{AC}}(\cdot)$};
		\draw[thin](5.5, 8.5) parabola (5.0, 9.0) node [anchor=south]{$\TE{\mathrm{DC}}(\cdot)$};
		\draw[-, dashed] (1.0, 4.0) to (1.0, 0.0);
		\draw[-, dashed] (6.0, 9.0) to (6.0, 0.0);
		%NE cumulative curves
		\draw[-, thick] (11.0, 4.0) to (16.0, 9.0);
		\draw[-, thick] (11.0, 4.0) to [out = 75, in = 190] (16.0, 9.0);
		\draw[thin](14.0, 8.3) parabola (13.0, 9.0) node [anchor=south]{$\NE{\mathrm{AC}}(\cdot)$};
		\draw[thin](15.5, 8.5) parabola (15.0, 9.0) node [anchor=south]{$\NE{\mathrm{DC}}(\cdot)$};
		\draw[-, dashed] (11.0, 4.0) to (11.0, 0.0);
		\draw[-, dashed] (16.0, 9.0) to (16.0, 2.8);
		\draw[-, dashed] (16.0, 1.8) to (16.0, 0.0);
		%optimal toll
		\draw[textred, -, thick] (1.0, 0.0) parabola bend (4.5, 1.5)(6.0, 0.0);
		\draw[thin](3.7, 1.4) parabola (3.2, 2.0) node [anchor=south, align=left]{optimal toll $\TE{p}(t)$};
		%queuing delay
		\draw[textred, -, thick] (11.0, 0.0) parabola bend (14.5, 1.5)(16.0, 0.0);
		\draw[thin](15.2, 1.2) parabola (15.9, 2.0) node [anchor=south]{queuing delay $\NE{w}(t)$};
		%correspondence annotation
		\draw[textred, latex-latex, thick] (3.0, 0.0) node[black, below]{$t$} to (3.0, 1.2);
		\draw[-, dashed] (3.0, 1.2) to node[above]{$\TE{p}(t)= \NE{w}(t)$} (13.0, 1.2);
		\draw[textred, latex-latex, thick] (13.0, 0.0) node[black, below]{$t$} to (13.0, 1.2);
		\draw[-, dashed] (13.0, 1.2)--(13.0, 6.0);
		\draw[textred, latex-latex, thick] (11.8, 6.0) to (13.0, 6.0) node[black, right]{$\NE{w}(t)$};
	\end{tikzpicture}
	\caption{Queue replacement principle at a single bottleneck (adapted from \citet{Sakai2024-wy}).}
	\label{fig:SingleQRP}
\end{figure}

\subsection{Solution to the no-toll equilibrium}
\label{subsec:Proof_QRP}
We construct a candidate NE solution that places the arrival flow of each type on the same arrival times as in the TE state, $\NE{\ClT}_{i,k} = \TE{\ClT}_{i,k}$, and substitutes $\TE{p}_{i}(t)$ for $\NE{w}_{i}(t)$ in \texttt{[NE-LCP]}.
We verify the candidate solution in two steps.
The first step compares the commuter choice conditions in the TE state~\eqref{eq:TE-KKT_CommuterChoiceCondition} and the no-toll equilibrium state~\eqref{eq:NE_CommuterChoiceCondition}.
The commuting cost patterns in both states are identical when $\NE{w}_{i}(t) = \TE{p}_{i}(t)$ for all $i \in \ClI$ and $t \in \ClT$.
If, in addition, the candidate flow is feasible, which the second step checks, the equilibrium costs and rents coincide: $\NE{\pi}(k) = \TE{\pi}(k)$ for all $k \in \ClK$ and $\NE{r}_{i} = \TE{r}_{i}$ for all $i \in \ClI$.
\par
The second step reads the NE flow of each origin off the queuing conditions of two adjacent bottlenecks, and it needs the active bottlenecks to be ordered along the corridor.
Under \cref{asm:caps,asm:nofalse}, the upstream toll property \cref{eq:block} of \cref{lem:block} provides this order.
The construction does not use \cref{asm:notollfree}, so it covers toll-free arrivals as well.
The property enters the analysis in two places.
Below, it lets the queuing conditions of bottlenecks $i$ and $i+1$ be subtracted to give the NE arrival flow of origin $i$.
In \cref{sec:StructuralResults}, it nests the supports of the tolls, $\mathrm{supp}(\TE{p}_{1}) \subseteq \cdots \subseteq \mathrm{supp}(\TE{p}_{I})$, which the equality between the NE queuing cost and the TE toll revenue uses.
\par
The upstream toll property also determines the shape of the TE tolls without \cref{asm:notollfree}.
Let $\ClT^{\mathrm{Active}}_{i} \DEF \{ t \in \ClT : \TE{p}_{i}(t) > 0 \}$ denote the set of times at which bottleneck $i$ is active, and write $L_{i} \DEF \TE{r}_{i} + \sum_{j;j\leq i} f_{j}$ for the cost of living at origin $i$ net of the tolls and the schedule delay cost.
\begin{lem}
  \label{lem:toll_profile}
  Suppose that \cref{asm:caps,asm:nofalse} hold, and let $U(t) \DEF \sup_{k \in \ClK} \{ \TE{\pi}(k) - c(k,t) \}$.
  Then the TE tolls can be taken to satisfy
  \begin{align}
    &\sum_{j;j\leq i} \TE{p}_{j}(t) = \max \{ U(t) - L_{i},\, 0 \}
    &&\forall i \in \ClI, \quad \forall t \in \ClT.
    \label{eq:toll_profile}
  \end{align}
  Each toll $\TE{p}_{i}(t)$ is then Lipschitz continuous in $t$, the set $\ClT^{\mathrm{Active}}_{i} = \{ t \in \ClT : U(t) > L_{i} \}$ is open, and the tolls of bottlenecks $1, \dots, i$ vanish at both endpoints of every interval of $\ClT^{\mathrm{Active}}_{i}$.
\end{lem}
\begin{prf}
  See Appendix~\ref{subsec:prf_toll_profile}.
\end{prf}
The total toll of origin $i$ is the part of $U(t)$ above the level $L_{i}$.
Hence the active times of every bottleneck are upper level sets of the single function $U(t)$, at levels that fall toward the upstream end.
Inside $\ClT^{\mathrm{Active}}_{i-1}$, both $\sum_{j;j\leq i} \TE{p}_{j}$ and $\sum_{j;j\leq i-1} \TE{p}_{j}$ follow $U(t)$, so the toll of bottleneck $i$ equals the constant $L_{i-1} - L_{i}$ there.
The toll of bottleneck $i$ thus rises from zero with $U(t)$ and stays flat while bottleneck $i-1$ is active.\footnote{The vanishing of the tolls at the endpoints is the boundary condition that \cref{subsec:TE_cost_pattern} derived under \cref{asm:caps,asm:nofalse,asm:notollfree}. \Cref{lem:toll_profile} obtains it without \cref{asm:notollfree}, and the proofs of \cref{thm:QRP} and of the results in \cref{sec:StructuralResults} use it in this form.}
\par
With \cref{eq:block} in place, we substitute $\NE{w}_{i}(t) = \TE{p}_{i}(t)$ into the bottleneck queuing condition~\eqref{Eq:QueueCondRevised}.
Recall that $\ClT^{\mathrm{Active}}_{i}$ is the set of times at which bottleneck $i$ is active; $\ClT^{\mathrm{Active}}_{i} \subseteq \TE{\ClT}_{i}$, and the two sets coincide under \cref{asm:notollfree}.
At the active bottlenecks, where $\NE{w}_{i}(t) > 0$, the condition holds with equality and gives the following equation for the flow pattern:
\begin{align}
&\sum_{j;j \geq i} \int_{k \in \ClK} \NE{q}_{j}(k, t) \mathrm{d}k = \mu_{i} \NE{\dot{\sigma}}_{i}(t)
&&\forall i \in \ClI, \quad \forall t \in \ClT^{\mathrm{Active}}_{i},
\\
&\text{where} \quad
\NE{\dot{\sigma}}_{i}(t) = 1 - \sum_{j;j < i} \TE{\dot{p}}_{j}(t)
&&\forall i \in \ClI, \quad \forall t \in \ClT.
\end{align}
The factor $\NE{\dot{\sigma}}_{i}(t)$, the congestion factor of bottleneck $i$, rescales the outflow rate in the destination arrival time coordinate.
It lies below one while the queues downstream of $i$ grow and above one while they shrink.
Recursion from bottleneck $I$ to bottleneck $1$ gives the aggregate arrival flow from each origin:
\begin{align}
&\int_{k \in \ClK} \NE{q}_{i}(k,t) \mathrm{d}k
= \mu_{i} \NE{\dot{\sigma}}_{i}(t) - \mu_{i+1} \NE{\dot{\sigma}}_{i+1}(t)
&&\forall i \in \ClI, \quad \forall t \in \ClT^{\mathrm{Active}}_{i}.
\label{eq:NE_candidate_flow}
\end{align}
The candidate flow of \cref{eq:NE_candidate_flow} is placed on the TE arrival times, so the temporal sorting property (\cref{lem:TemporalSorting_TE}) applies to it.
The types arriving at time $t$ are concentrated at the single point $k = T^{-1}(t)$, and the aggregate rate of \cref{eq:NE_candidate_flow} determines the per-type flow $\NE{q}_{i}(k,t)$ through this correspondence.
Where bottleneck $i$ is slack, $\NE{w}_{i}(t) = 0$, the queuing inequality is satisfied and the origin's NE flow equals its TE flow.
\par
The candidate solution is an equilibrium when the flows of \cref{eq:NE_candidate_flow} are nonnegative, and the congestion factors show when they are.
Along the transport map, the TE choice condition gives $\sum_{j;j\leq i} \TE{\dot{p}}_{j}(t) = -\partial c(k,t)/\partial t$ wherever origin $i$ serves the type arriving at $t$ (\cref{subsec:prf_qrp}).
Inside the time window of origin $i-1$, both congestion factors then equal $1 + \partial c(k,t)/\partial t$, and the arrival rate of origin $i$ is $\overline{\mu}_{i}(1 + \partial c(k,t)/\partial t)$, which (C5) keeps nonnegative.
Outside that time window, only the factor of bottleneck $i+1$ departs from one, and the rate is $\overline{\mu}_{i} - \mu_{i+1}\, \partial c(k,t)/\partial t$.
Origin $i$ is then the most downstream arriving origin, and it loses the arrivals that the shrinking downstream queues pass on.
Its rate stays nonnegative exactly under the slope condition of the following theorem.
\begin{thm}
  \label{thm:QRP}
  Suppose that \cref{asm:caps,asm:nofalse} hold, and let $\TE{q}_{i}(k,t)$, $\TE{p}_{i}(t)$, $\TE{r}_{i}$, and $\TE{\pi}(k)$ be a TE solution.
  Suppose also that the schedule delay cost function satisfies the following condition on the part of the support of this solution that origin $i-1$ does not use:
  \begin{align}
    & \diffp{c(k,t)}{t} \leq \dfrac{\mu_{i} - \mu_{i+1}}{\mu_{i+1} }
    &&\forall i \in \ClI, \quad \forall k \in \ClK, \quad \forall t \in \TE{\ClT}_{i,k} \setminus \TE{\ClT}_{i-1,k},
    \label{eq:QRP_Condition}
   \end{align}
  where $\mu_{I+1} \equiv 0$ and $\TE{\ClT}_{0,k} \equiv \emptyset$ by convention, so that the bound is $+\infty$ at the most upstream bottleneck $i = I$ and (C5) alone restricts the slope there.
  Then, the QRP holds, and the following variables constitute a solution to the problem \texttt{[NE-LCP]}:
    \begin{align}
      &\NE{w}_{i}(t) = \TE{p}_{i}(t)
      &&\forall i \in \ClI, \quad \forall t \in \ClT,
      \\
      &\NE{r}_{i} = \TE{r}_{i}
      &&\forall i \in \ClI,
      \\
      &\NE{\pi}(k) = \TE{\pi}(k)
      &&\forall k \in \ClK,
      \\
      &\int_{k \in \ClK} \NE{q}_{i}(k,t) \mathrm{d}k =
      \begin{dcases}
        \mu_{i} \NE{\dot{\sigma}}_{i}(t) - \mu_{i+1} \NE{\dot{\sigma}}_{i+1}(t)
        & \mathrm{if}\ t \in \ClT^{\mathrm{Active}}_{i},
        \\
        \int_{k \in \ClK} \TE{q}_{i}(k,t) \mathrm{d}k
        & \mathrm{if}\ t \in \TE{\ClT}_{i} \setminus \ClT^{\mathrm{Active}}_{i},
      \end{dcases}
      &&\forall i \in \ClI, \quad \forall t \in \TE{\ClT}_{i},
    \end{align}
    where $\TE{q}_{i}(k,t)$ in the second case is the flow of the TE solution taken above, with the per-type flow $\NE{q}_{i}(k,t)$ determined from the aggregate rate by the temporal sorting correspondence $k = T^{-1}(t)$ (\cref{lem:TemporalSorting_TE}).
  \end{thm}
\begin{prf}
  See Appendix~\ref{subsec:prf_qrp}.
\end{prf}
The definition of the QRP requires only the equality between the queuing delays and the tolls.
In the NE constructed in \cref{thm:QRP}, the land rents, the equilibrium costs, and the aggregate arrival pattern also take the same values as in the TE.
\Cref{eq:QRP_Condition} constrains the schedule delay cost slope only where the TE flow of origin $i$ arrives without that of origin $i-1$, since the proof evaluates the slope there alone.
The condition is also necessary on $\ClT^{\mathrm{Active}}_{i}$: if the QRP holds, the queuing equalities at the active bottlenecks $i$ and $i+1$ set the NE arrival rate of origin $i$ to $\overline{\mu}_{i} - \mu_{i+1}\, \partial c(k,t)/\partial t$ on $\ClT^{\mathrm{Active}}_{i} \setminus \TE{\ClT}_{i-1}$, and this rate is negative wherever \cref{eq:QRP_Condition} fails (Step~4 of Appendix~\ref{subsec:prf_qrp}).
The support depends on the capacity pattern through the map $T$, so the condition is checked on the TE solution.
A condition on the schedule delay cost and the capacities alone also suffices: if $\diffp{c(k,t)}{t} \leq \min_{i} (\mu_{i} - \mu_{i+1}) / \mu_{i+1}$ on the whole of $\ClK \times \ClT$, then \cref{eq:QRP_Condition} holds on any support.
\par
The TE flow in the second case of the NE flow is determined without \cref{asm:notollfree}.
Under \cref{asm:caps,asm:nofalse}, the levels $L_{i}$ strictly decrease toward the upstream end, $L_{1} > L_{2} > \cdots > L_{I}$ (Appendix~\ref{subsec:prf_block}).
Origin $j$ arrives toll free at $t$ only if $U(t) = L_{j}$, and the choice condition \cref{eq:TE-KKT_CommuterChoiceCondition} requires $U(t) \leq L_{j'}$ at every origin $j' < \ell(t)$.
Both hold only for $j = \ell(t) - 1$, so the toll-free arrivals at $t$ come from the origin directly downstream of the frontier bottleneck alone, at the rate $m(t) - \mu_{\ell(t)}$ by \cref{eq:mprofile}.
Under \cref{asm:notollfree}, $\ClT^{\mathrm{Active}}_{i} = \TE{\ClT}_{i}$ and the second case is empty.
\par
For the piecewise linear schedule delay cost function of \citet{Vickrey1969-ic}, the condition takes a simple form.
Let the late arrival penalty be $\gamma$ per unit time, in units of the value of time.
Early arrivals have a negative slope and satisfy \cref{eq:QRP_Condition} automatically.
The condition therefore reduces to $\gamma \leq (\mu_{i} - \mu_{i+1}) / \mu_{i+1}$ at every bottleneck $i < I$ for which origin $i$ carries, outside the time window of origin $i-1$, a commuter who arrives at or after the preferred time.
The relative capacity drop at such a bottleneck must exceed the late arrival penalty.
\par
We collect the capacity patterns for which the QRP applies into a single set used throughout the paper.
\begin{dfn}[QRP feasibility domain]
  \label{dfn:Omega_QRP}
  For given land areas, demand $s$, and schedule delay cost $c$, the \emph{QRP feasibility domain} $\Omega_{\mathrm{QRP}}$ is the set of capacity patterns at which \cref{eq:QRP_Condition} holds on the TE equilibrium support that the pattern induces,
  \begin{align}
    \Omega_{\mathrm{QRP}}
    \DEF
    \bigl\{
      \Vtmu \in \mathbb{R}^{I}_{>0}
      \,\big|\,
      \text{\cref{asm:caps,asm:nofalse} and \cref{eq:QRP_Condition} hold at $\Vtmu$}
    \bigr\}.
    \label{eq:Omega_QRP_def}
  \end{align}
\end{dfn}
This domain contains corridors whose adjacent relative capacity drops exceed the schedule delay cost slope over the equilibrium support.
The conditions of \cref{thm:QRP} are sufficient, so $\Omega_{\mathrm{QRP}}$ is the set on which the theorem guarantees the QRP, and the QRP may also hold outside it.
On $\Omega_{\mathrm{QRP}}$, every quantity of the NE that \cref{thm:QRP} constructs is expressed through TE quantities.
From here on, the NE refers to this equilibrium.
\par

\section{Comparison and characterization of the TE and NE states}
\label{sec:StructuralResults}
We now compare the TE and NE states and show that the NE total cost equals the TE total cost plus the TE toll revenue (\cref{thm:tc_identity}).
Throughout this section, the capacity pattern lies in $\Omega_{\mathrm{QRP}}$, so the QRP holds.
The NE that this section and \cref{sec:application} compare with the TE is the equilibrium constructed in \cref{thm:QRP}, which satisfies the QRP.
The quantities compared below are well defined: the optimal value of \texttt{[TE-LP]} is unique, the aggregate arrival plan is unique given the time windows when the submodularity of $c$ is strict, and otherwise we use the monotone plan of \cref{subsec:TE_flow_pattern}.
The costs compared below are computed from the aggregate arrival plan $\TE{Q}(k,t)$ and the tolls $\TE{p}_{i}(t)$.
\par

\subsection{Flow and cost patterns under TE and NE}
\label{subsec:flow_comparison}
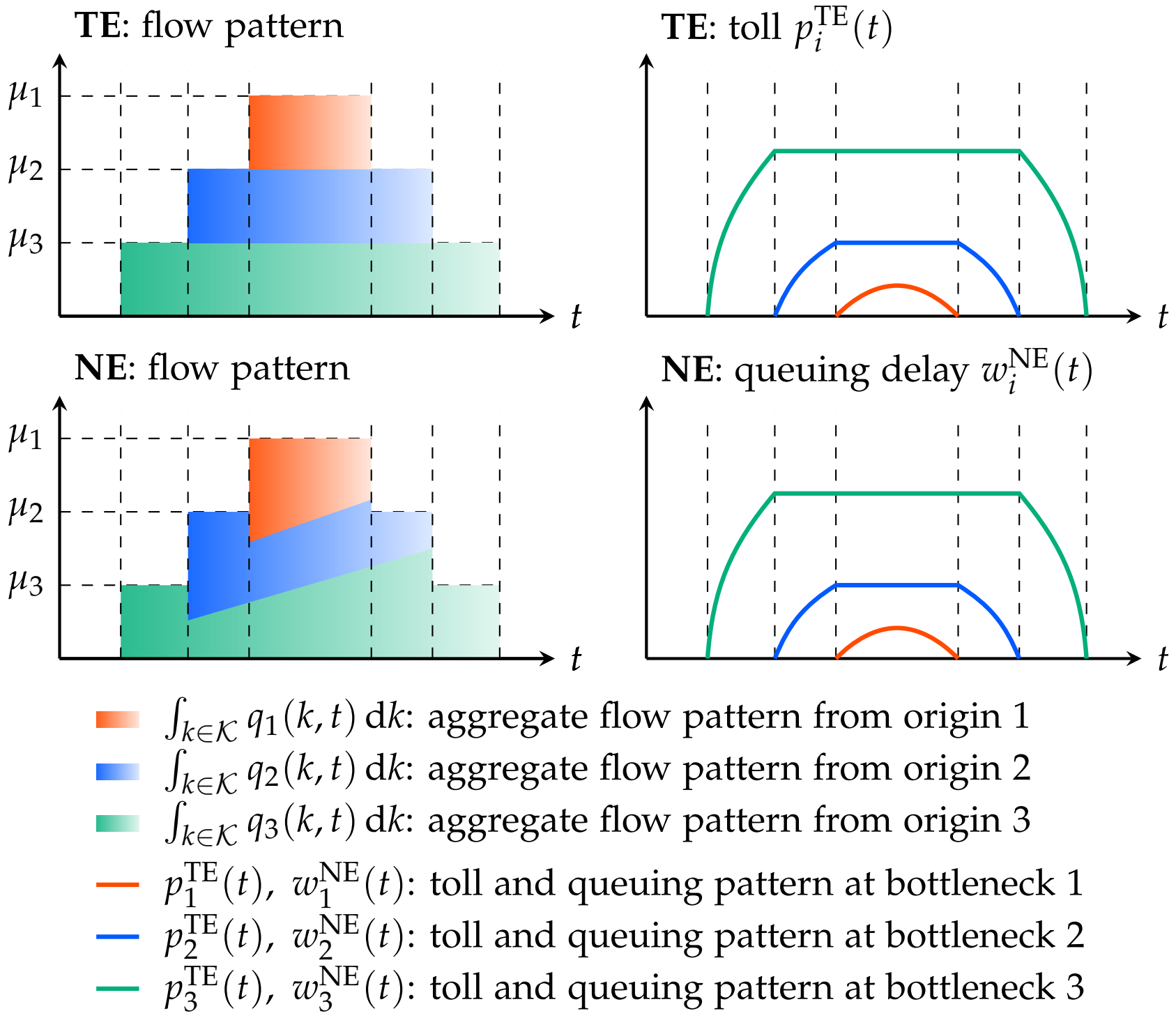
\begin{figure}[tbp]
\centering
\begin{tikzpicture}[scale=0.58,>=stealth, font=\small]
  % windows w0..w5 = 1.0,2.1,3.1,5.1,6.1,7.2 ; mu3=1.2 mu2=2.4 mu1=3.6
  % ===== (top-left) TE flow =====
  \begin{scope}[shift={(0,5.6)}]
    \node[anchor=west] at (0,4.7){\textbf{TE}: flow pattern};
    \draw[->,thick] (0,0)--(8.1,0) node[right]{$t$};
    \draw[->,thick] (0,0)--(0,4.3);
    \node[left] at (0,1.2){$\mu_{3}$}; \node[left] at (0,2.4){$\mu_{2}$}; \node[left] at (0,3.6){$\mu_{1}$};
    \draw[dashed] (0,1.2)--(7.2,1.2); \draw[dashed] (0,2.4)--(6.1,2.4); \draw[dashed] (0,3.6)--(5.1,3.6);
    \shade[left color=ugreen!85,right color=ugreen!12] (1.0,0) rectangle (7.2,1.2);
    \shade[left color=ublue!90,right color=ublue!14]  (2.1,1.2) rectangle (6.1,2.4);
    \shade[left color=ured!90,right color=ured!14]    (3.1,2.4) rectangle (5.1,3.6);
    \foreach \x in {1.0,2.1,3.1,5.1,6.1,7.2} \draw[dashed] (\x,0)--(\x,4.0);
    \draw[->,thick] (0,0)--(8.1,0) node[right]{$t$};
  \end{scope}
  % ===== (top-right) TE toll =====
  \begin{scope}[shift={(9.6,5.6)}]
    \node[anchor=west] at (0,4.7){\textbf{TE}: toll $\TE{p}_{i}(t)$};
    \draw[->,thick] (0,0)--(8.1,0) node[right]{$t$};
    \draw[->,thick] (0,0)--(0,4.3);
    \foreach \x in {1.0,2.1,3.1,5.1,6.1,7.2} \draw[dashed] (\x,0)--(\x,4.0);
    \draw[ugreen,very thick] (1.0,0) to[bend left=18] (2.1,2.7) -- (6.1,2.7) to[bend left=18] (7.2,0);
    \draw[ublue,very thick]  (2.1,0) to[bend left=18] (3.1,1.2) -- (5.1,1.2) to[bend left=18] (6.1,0);
    \draw[ured,very thick]   (3.1,0) parabola bend (4.1,0.5) (5.1,0);
  \end{scope}
  % ===== (bottom-left) NE flow (continuous: smooth rise, not jagged) =====
  \begin{scope}[shift={(0,0)}]
    \node[anchor=west] at (0,4.7){\textbf{NE}: flow pattern};
    \draw[->,thick] (0,0)--(8.1,0) node[right]{$t$};
    \draw[->,thick] (0,0)--(0,4.3);
    \node[left] at (0,1.2){$\mu_{3}$}; \node[left] at (0,2.4){$\mu_{2}$}; \node[left] at (0,3.6){$\mu_{1}$};
    \draw[dashed] (0,1.2)--(7.2,1.2); \draw[dashed] (0,2.4)--(6.1,2.4); \draw[dashed] (0,3.6)--(5.1,3.6);
    \shade[left color=ugreen!85,right color=ugreen!12] (1.0,0)--(7.2,0)--(7.2,1.2)--(6.1,1.2)--(6.1,1.8)--(2.1,1.2)--(1.0,1.2)--cycle;
    \shade[left color=ublue!90,right color=ublue!14]  (2.1,0.624)--(6.1,1.8)--(6.1,2.4)--(5.1,2.4)--(5.1,2.6)--(3.1,2.4)--(2.1,2.4)--cycle;
    \shade[left color=ured!90,right color=ured!14]    (3.1,1.9)--(5.1,2.6)--(5.1,3.6)--(3.1,3.6)--cycle;
    \foreach \x in {1.0,2.1,3.1,5.1,6.1,7.2} \draw[dashed] (\x,0)--(\x,4.0);
    \draw[->,thick] (0,0)--(8.1,0) node[right]{$t$};
  \end{scope}
  % ===== (bottom-right) NE delay =====
  \begin{scope}[shift={(9.6,0)}]
    \node[anchor=west] at (0,4.7){\textbf{NE}: queuing delay $\NE{w}_{i}(t)$};
    \draw[->,thick] (0,0)--(8.1,0) node[right]{$t$};
    \draw[->,thick] (0,0)--(0,4.3);
    \foreach \x in {1.0,2.1,3.1,5.1,6.1,7.2} \draw[dashed] (\x,0)--(\x,4.0);
    \draw[ugreen,very thick] (1.0,0) to[bend left=18] (2.1,2.7) -- (6.1,2.7) to[bend left=18] (7.2,0);
    \draw[ublue,very thick]  (2.1,0) to[bend left=18] (3.1,1.2) -- (5.1,1.2) to[bend left=18] (6.1,0);
    \draw[ured,very thick]   (3.1,0) parabola bend (4.1,0.5) (5.1,0);
  \end{scope}
  % ===== legend (below the panels): mark, symbol: meaning (per color) =====
  % flow legend: aggregate origin flow
  \begin{scope}[shift={(0.6,-1.0)}]
    \shade[left color=ured!90,right color=ured!14]     (0,-0.13) rectangle (0.7,0.13);   \node[anchor=west] at (0.85,0)     {$\int_{k \in \ClK} q_{1}(k,t)\,\mathrm{d}k$: aggregate flow pattern from origin 1};
    \shade[left color=ublue!90,right color=ublue!14]   (0,-0.98) rectangle (0.7,-0.72);  \node[anchor=west] at (0.85,-0.85) {$\int_{k \in \ClK} q_{2}(k,t)\,\mathrm{d}k$: aggregate flow pattern from origin 2};
    \shade[left color=ugreen!85,right color=ugreen!12] (0,-1.83) rectangle (0.7,-1.57);  \node[anchor=west] at (0.85,-1.70) {$\int_{k \in \ClK} q_{3}(k,t)\,\mathrm{d}k$: aggregate flow pattern from origin 3};
  \end{scope}
  % cost legend: toll / queuing delay
  \begin{scope}[shift={(0.6,-3.7)}]
    \draw[ured,very thick]   (0,0)--(0.7,0);         \node[anchor=west] at (0.85,0)     {$\TE{p}_{1}(t),\ \NE{w}_{1}(t)$: toll and queuing pattern at bottleneck 1};
    \draw[ublue,very thick]  (0,-0.85)--(0.7,-0.85); \node[anchor=west] at (0.85,-0.85) {$\TE{p}_{2}(t),\ \NE{w}_{2}(t)$: toll and queuing pattern at bottleneck 2};
    \draw[ugreen,very thick] (0,-1.70)--(0.7,-1.70); \node[anchor=west] at (0.85,-1.70) {$\TE{p}_{3}(t),\ \NE{w}_{3}(t)$: toll and queuing pattern at bottleneck 3};
  \end{scope}
\end{tikzpicture}
\caption{Flow (left) and cost (right) patterns in a corridor network with three bottlenecks and no toll-free arrivals under the TE (top) and NE (bottom).}
\label{fig:te_flow}
\end{figure}

Before deriving the cost relations, we compare the flow and cost patterns in the TE and NE states (\cref{fig:te_flow}).

In the example of \cref{fig:te_flow}, the serial bottlenecks are active over nested time windows, the smallest-capacity bottleneck spanning the widest time window and each higher-capacity bottleneck a time window nested within it.
Within these time windows, the arrival flow (left panels) is sorted in two ways: spatially by origin bottleneck (color) and temporally by preferred arrival time group (shade from light to dark).
Commuters who prefer to arrive earlier are served earlier.
In the TE state (top left), every bottleneck is held exactly at capacity on its active time window.
The outflow rate through bottleneck $i$ equals $\mu_{i}$, and the aggregate arrival flow has flat tops at the successive levels $\mu_{1} > \mu_{2} > \mu_{3}$.
In the NE state (bottom left), a queue forms at each bottleneck, and the outflow rate at the bottleneck stays at the capacity.
In the destination arrival time coordinate of the figure, this outflow reads $\mu_{i} \NE{\dot{\sigma}}_{i}(t)$, so the boundaries between the origin layers are sloped rather than flat.
The stacked total is the same staircase as in the TE state, and the nested time windows and the order in which origins and types are served are also the same.
Only the split of each arrival time among the origins differs, as computed before \cref{thm:QRP}.
\par
The toll pattern of the TE and the queuing delay pattern of the NE, by contrast, coincide.
The optimal toll $\TE{p}_{i}(t)$ (top right) and the queuing delay $\NE{w}_{i}(t)$ (bottom right) trace the identical profile on every time window, with $\NE{w}_{i}(t) = \TE{p}_{i}(t)$.
This coincidence is the queue replacement principle: replacing each bottleneck's queue by the toll that reproduces the same time-varying commuting cost leaves the aggregate destination arrival pattern, and hence the schedule delay cost, unchanged.
The relations derived below turn this pointwise correspondence into a relation between the total costs of the TE and NE states.

\subsection{Total queuing and schedule delay costs}
\label{subsec:TC_decomp}
We define the total cost under each state, excluding the free-flow travel time, which is constant because land market clearing sets the population of each origin at $a_{i}$.
\begin{align}
  \TE{TC} &\DEF \sum_{i \in \ClI} \int_{t \in \ClT} \int_{k \in \ClK} c(k,t)\, \TE{q}_{i}(k,t)\, \mathrm{d}k\, \mathrm{d}t,
  \label{eq:TC_TE}
  \\
  \NE{TC} &\DEF \underbrace{\sum_{i \in \ClI} \int_{t \in \ClT} \int_{k \in \ClK} c(k,t)\, \NE{q}_{i}(k,t)\, \mathrm{d}k\, \mathrm{d}t}_{\NE{SC}}
  + \underbrace{\sum_{i \in \ClI} \int_{t \in \ClT} \TE{p}_{i}(t)\, \mu_{i}\, \NE{\dot{\sigma}}_{i}(t)\, \mathrm{d}t}_{\NE{QC}}.
  \label{eq:TC_NE}
\end{align}
Here $\TE{TC}$ equals the optimal value of \texttt{[TE-LP]} up to an additive free-flow travel time constant.
The NE total cost $\NE{TC}$ decomposes into the NE schedule delay cost $\NE{SC}$ and the total queuing cost $\NE{QC}$, with the queuing cost expressed through the TE toll $\TE{p}_{i}$ by the QRP relation $\NE{w}_{i}(t) = \TE{p}_{i}(t)$.
\par
We relate the total queuing cost in the NE state to the toll revenue in the TE state at each bottleneck.
Define
\begin{align}
  \NE{QC}_{i} &\DEF \mu_{i} \int_{t \in \ClT} \TE{p}_{i}(t)\, \NE{\dot{\sigma}}_{i}(t)\, \mathrm{d}t,
  &
  \TE{TR}_{i} &\DEF \mu_{i} \int_{t \in \ClT} \TE{p}_{i}(t)\, \mathrm{d}t,
  \label{eq:QC_TR_def}
\end{align}
so that $\NE{QC} = \sum_{i \in \ClI} \NE{QC}_{i}$ is the total queuing cost appearing in \cref{eq:TC_NE}.
The capacity $\mu_{i}$, rather than the differential capacity $\overline{\mu}_{i}$, appears in \cref{eq:QC_TR_def} because bottleneck $i$ passes the flow $\mu_{i}$ of the origins $j \geq i$ whenever its toll is positive.
The schedule delay cost and the queuing cost sum to the total cost, $TC = SC + QC$, while the toll revenue $\TE{TR}$ is a transfer and is not part of $TC$.
\Cref{tab:cost_structure} collects these cost components and the symbols used throughout the paper.

\begin{table}[tbp]
\centering
\caption{Cost components under the TE and NE states.}
\label{tab:cost_structure}
\small
\begin{tabular}{lll}
\toprule
 & TE state & NE state \\
\midrule
Schedule delay cost $SC$
  & $\displaystyle \TE{SC} = \sum_{i} \int_{\ClT}\!\int_{\ClK} c(k,t)\, \TE{q}_{i}(k,t)\, \mathrm{d}k\, \mathrm{d}t$
  & $\displaystyle \NE{SC} = \sum_{i} \int_{\ClT}\!\int_{\ClK} c(k,t)\, \NE{q}_{i}(k,t)\, \mathrm{d}k\, \mathrm{d}t$ \\[10pt]
Queuing cost $QC$
  & $0$
  & $\displaystyle \NE{QC} = \sum_{i} \mu_{i} \int_{\ClT} \TE{p}_{i}(t)\, \NE{\dot{\sigma}}_{i}(t)\, \mathrm{d}t$ \\[10pt]
Toll revenue $TR$
  & $\displaystyle \TE{TR} = \sum_{i} \mu_{i} \int_{\ClT} \TE{p}_{i}(t)\, \mathrm{d}t$
  & $0$ \\[10pt]
Total cost $TC$
  & $\TE{TC} = \TE{SC}$
  & $\NE{TC} = \NE{SC} + \NE{QC}$ \\
\bottomrule
\end{tabular}
\end{table}

\begin{lem}
  \label{lem:qc_tr}
  For every $\Vtmu \in \Omega_{\mathrm{QRP}}$ and every bottleneck,
  \begin{align}
    \NE{QC}_{i} = \TE{TR}_{i}
    \qquad \forall i \in \ClI.
    \label{eq:qc_tr}
  \end{align}
\end{lem}
\begin{prf}
  See Appendix~\ref{subsec:prf_qc_tr}.
\end{prf}
The queuing cost at bottleneck $i$ in the NE state equals the toll revenue that would be collected at the same bottleneck in the TE state.
The equality follows from the structure of the TE tolls: their supports are nested along the corridor, and each toll is flat on the supports of the tolls downstream.
The cross terms between the toll level and the downstream queue growth therefore integrate to zero (\cref{subsec:prf_qc_tr}).
\par
The schedule delay cost in the NE state matches the schedule delay cost in the TE state.
\begin{lem}
  \label{lem:sdc_invariance}
  For every $\Vtmu \in \Omega_{\mathrm{QRP}}$,
  \begin{align}
    \NE{SC} = \TE{SC} = \TE{TC}.
    \label{eq:sdc_invariance}
  \end{align}
\end{lem}
\begin{prf}
  See Appendix~\ref{subsec:prf_sdc_invariance}.
\end{prf}
The QRP leaves the aggregate destination arrival pattern unchanged, so every commuter type arrives at the same times in the two states and the schedule delay cost coincides.
It further equals the entire TE total cost because the TE state carries no queues.
\par

\subsection{Total cost of the TE and NE states}
\label{subsec:TC_identity}
Combining \cref{lem:qc_tr,lem:sdc_invariance} yields the main result of this section.
\begin{thm}
  \label{thm:tc_identity}
  For every $\Vtmu \in \Omega_{\mathrm{QRP}}$,
  \begin{align}
    \NE{TC}
    = \TE{TC} + \sum_{i \in \ClI} \TE{TR}_{i}
    = \TE{TC} + \sum_{i \in \ClI} \mu_{i} \int_{t \in \ClT} \TE{p}_{i}(t)\, \mathrm{d}t.
    \label{eq:tc_identity}
  \end{align}
\end{thm}
\begin{prf}
  See Appendix~\ref{subsec:prf_tc_identity}.
\end{prf}
\par
\Cref{thm:tc_identity} states that the NE state pays the TE total cost plus the entire TE toll bill, converted into queuing delay.
Both components are defined from the TE solution alone.
Beyond membership in $\Omega_{\mathrm{QRP}}$, \cref{thm:tc_identity} places no restriction on the functional form of $c(k,t)$, on the demand distribution $s(k)$, or on any symmetry of the arrival pattern.
When all commuters share one preferred arrival time, the construction reduces to the corridor QRP of \citet{Sakai2024-wy}.
In \citet{Sakai2024-dt}, identical commuters choose among finitely many preferred arrival times, so the effective schedule delay cost is the lower envelope of the cost functions of these times, and the problem reduces to the same case.
\par
The land rents are the same in the two states.
The QRP leaves the equilibrium cost $\TE{\pi}(k)$ of every commuter type unchanged (\cref{thm:QRP}), so the commuting cost that the land market capitalizes is the same in the two states and the rents that clear it coincide.
The TE and the NE therefore support the same rents, which is the corridor counterpart of \citet{Arnott1998-of}, who finds at a single bottleneck that optimal tolling without toll revenue redistribution leaves the urban spatial structure unchanged.
\par
The type composition of each origin, by contrast, generally differs between the two states.
Each origin keeps its total, since every origin is full in both states, but the NE reweights the types within it.
As computed before \cref{thm:QRP}, the NE arrival rate of origin $i$ is $\overline{\mu}_{i}(1 + \partial c(k,t)/\partial t)$ inside the time window of origin $i-1$ and $\overline{\mu}_{i} - \mu_{i+1}\, \partial c(k,t)/\partial t$ outside it, whereas the TE rate is $\overline{\mu}_{i}$ throughout.
The rent invariance depends on the fixed lot size of the present model.
Where the residential lot size responds to the rent, as in \citet{Fosgerau2018-alonso} and \citet{Takayama2017-residential}, tolling changes the land consumed at each location and the invariance need not survive.
\par

\subsection{Queuing cost and the matching of types to arrival times}
\label{subsec:qc_matching}
\Cref{thm:tc_identity} prices the queues of the NE at the TE toll revenue.
The TE solution also shows how that revenue depends on the demand.
Under \cref{eq:block} and \cref{asm:notollfree}, origin $i$ arrives at the rate $\overline{\mu}_{i}$ over its time window (\cref{eq:qi=mu_i}), so land market clearing gives the time window the width $a_{i}/\overline{\mu}_{i}$.
The land areas and the capacities thus determine how many arrival slots of each rate the corridor offers.
The demand decides where the time windows sit and, through the transport map $T(k)$, which type takes which slot.
The queuing cost depends on the demand through this matching.
\begin{pro}
  \label{pro:qc_map}
  Suppose that $\Vtmu \in \Omega_{\mathrm{QRP}}$ and that \cref{asm:notollfree} holds.
  Then
  \begin{align}
    \NE{QC} = \TE{TR} = \int_{k \in \ClK} s(k)\, T(k)\, \left. \diffp{c(k,t)}{t} \right|_{t = T(k)} \mathrm{d}k.
    \label{eq:tr_map}
  \end{align}
\end{pro}
\begin{prf}
  See Appendix~\ref{subsec:prf_qc_map}.
\end{prf}
The queues are long when the capacities push early types far ahead of their preferred times and late types far behind them.
The integral in \cref{eq:tr_map} depends on the shape of the distribution of preferred arrival times through the map $T(k)$, so the shape of the distribution is a lever on the queuing cost.
\par

\section{Application: optimal staggering of preferred arrival times}
\label{sec:application}
Staggered work hours reshape the distribution of preferred arrival times and with it the matching of types to arrival times on which the queuing cost depends (\cref{subsec:qc_matching}).
The design of this distribution has a literature of its own \citep{Henderson1981-swh,Mun2006-flextime,Takayama2015-xx,Zhu2018-starttimes,Yildirimoglu2021-staggered,Sakai2024-dt}.
A planner who disperses the peak trades the rescheduling cost borne by commuters and firms against the congestion it removes.
We ask whether the optimal degree of staggering depends on whether the corridor is tolled.
The framework answers this question with TE quantities alone, whether or not the corridor is tolled.
\par

\subsection{Formulation and basic results}
\label{subsec:app_formulation}
Let the preferred arrival time density belong to a family $s(k;\theta)$ indexed by a vector of shape parameters $\theta \in \Theta \subseteq \mathbb{R}^{d}$, with the total population $\int_{\ClK} s(k;\theta)\,\mathrm{d}k = Q$ fixed, and let $\theta^{0}$ denote the baseline that prevails without intervention.
Reshaping the demand from $\theta^{0}$ to $\theta$ costs $\Psi(\theta) \geq 0$ with $\Psi(\theta^{0}) = 0$, the loss that commuters and firms incur when work hours are moved away from their preferred schedule.
Write $V(\theta) \DEF \TE{TC}(\theta)$ for the TE total cost at the density $s(\cdot\,;\theta)$, the optimal value of \texttt{[TE-LP]} without the free-flow constant.
The planner in scenario $X \in \{\mathrm{TE}, \mathrm{NE}\}$ solves
\begin{align}
  \min_{\theta \in \Theta} \; F^{X}(\theta) \DEF TC^{X}(\theta) + \Psi(\theta),
  \label{eq:stagger_problem}
\end{align}
where $\NE{TC}(\theta)$ is the total cost of the NE at the density $s(\cdot\,;\theta)$, the equilibrium constructed in \cref{thm:QRP}.
The comparison is a long-run one: at each $\theta$, the residential locations and the land rents adjust to the density $s(\cdot\,;\theta)$, and $TC^{X}(\theta)$ is the total cost of the resulting equilibrium.
The total cost consists of the schedule delay cost and the queuing cost.
It excludes the land rents, which are transfers to the absentee landowners, and the toll revenue, which is a transfer to the road operator.
At the parameters at which the QRP holds, \cref{thm:tc_identity} gives $\NE{TC}(\theta) = V(\theta) + \TE{TR}(\theta)$ with $\TE{TR}(\theta) \DEF \sum_{i \in \ClI} \mu_{i} \int_{\ClT} \TE{p}_{i}(t)\,\mathrm{d}t$, so both objectives are functions of the TE solution.
\par
This reduction is what makes the problem tractable.
Without the correspondence of \cref{thm:QRP}, $\NE{TC}(\theta)$ is defined only through the no-toll equilibrium itself, and \cref{eq:stagger_problem} is a mathematical program with equilibrium constraints.
Its upper level chooses $\theta$, and its lower level is the no-toll equilibrium, a continuum of complementarity conditions in the flows, the queuing delays, and the land rents, indexed by arrival time and commuter type.
Such a program is nonconvex, its feasible set is given implicitly, and its lower level is the problem that \cref{sec:NoTollEquilibrium} solved only through the QRP.
Under the QRP, \cref{eq:stagger_problem} becomes a two-stage problem whose lower stage is \texttt{[TE-LP]}, and the no-toll equilibrium is never solved.
\par
The first-order conditions of \cref{eq:stagger_problem} require the gradient of $TC^{X}(\theta)$ in $\theta$.
For the TE, it is the envelope of the linear program in the demand conservation constraint, whose right-hand side is $s(k;\theta)$ and whose multiplier is the equilibrium cost $\TE{\pi}(k)$.
\begin{pro}
  \label{pro:envelope}
  Let $s(k;\theta)$ be continuously differentiable in $\theta$.
  At every $\theta$ at which $V(\theta)$ is differentiable,
  \begin{align}
    \diffp{V(\theta)}{\theta}
    = \int_{k \in \ClK} \TE{\pi}(k)\, \diffp{s(k;\theta)}{\theta}\, \mathrm{d}k.
    \label{eq:envelope_theta}
  \end{align}
\end{pro}
\begin{prf}
  See Appendix~\ref{subsec:prf_envelope}.
\end{prf}
Since $\int_{\ClK} \partial_{\theta} s(k;\theta)\,\mathrm{d}k = 0$ when the total population is fixed, the additive constant in $\TE{\pi}(k)$ drops out: reshaping the demand costs the planner the equilibrium cost of the types it adds minus that of the types it removes.
Adding the toll revenue gives the gradient of the NE objective.
\begin{lem}
  \label{cor:ne_gradient}
  Suppose that the capacity pattern lies in $\Omega_{\mathrm{QRP}}$ for every $\theta$ in a neighborhood of a point at which $V(\theta)$ and $\TE{TR}(\theta)$ are differentiable. Then, at that point,
  \begin{align}
    \diffp{\NE{TC}(\theta)}{\theta}
    = \int_{k \in \ClK} \TE{\pi}(k)\, \diffp{s(k;\theta)}{\theta}\, \mathrm{d}k
    + \diffp{\TE{TR}(\theta)}{\theta}.
    \label{eq:ne_gradient_theta}
  \end{align}
\end{lem}
\begin{prf}
  See Appendix~\ref{subsec:prf_ne_gradient}.
\end{prf}
The NE marginal cost of reshaping the demand is the TE marginal cost plus the change in the TE toll revenue $\TE{TR}(\theta)$, which by \cref{lem:qc_tr} is the change in the NE queuing cost $\NE{QC}(\theta)$.
The toll revenue is read from the dual solution of \texttt{[TE-LP]}, so the first-order condition of the planner in the NE scenario at an interior optimum where the derivatives exist,
\begin{align}
  \int_{k \in \ClK} \TE{\pi}(k)\, \diffp{s(k;\theta)}{\theta}\, \mathrm{d}k
  + \diffp{\TE{TR}(\theta)}{\theta}
  + \diffp{\Psi(\theta)}{\theta} = 0,
  \label{eq:ne_foc}
\end{align}
is evaluated from TE solutions alone, and the condition of the planner in the TE scenario is the same without the middle term.
\par
The TE program also gives the end point of staggering.
\begin{pro}
  \label{pro:staircase}
  Let $m^{\dagger}(t)$ be a capacity staircase: $m^{\dagger}(t) = \mu_{i}$ on $\ClT_{i} \setminus \ClT_{i-1}$ for nested time windows $\ClT_{1} \subseteq \cdots \subseteq \ClT_{I}$ of widths $a_{i}/\overline{\mu}_{i}$, with $\ClT_{0} \DEF \emptyset$.
  If the family contains a density equal to it, $s(\cdot\,;\theta^{\dagger}) = m^{\dagger}$, then $V(\theta^{\dagger}) = 0$, the TE is supported by zero tolls, and the queue-free TE state solves \texttt{[NE-LCP]}.
\end{pro}
\begin{prf}
  See Appendix~\ref{subsec:prf_staircase}.
\end{prf}
The staircase $m^{\dagger}(t)$ is the arrival rate at the destination that the TE produces when every bottleneck is active (\cref{eq:mprofile}), that is, the rate at which the corridor serves the commuters once the tolls have removed every queue.
When the density of preferred arrival times $s(k;\theta^{\dagger})$ itself equals this rate, at every time exactly as many commuters want to arrive as the bottlenecks let through, so every commuter arrives at the preferred time, no toll is needed and no queue forms.
Staggering that disperses the demand to this extent makes tolling unnecessary.
\par
The two first-order conditions differ by the toll revenue term, and the sign of the change in the toll revenue settles the direction of the difference between the two optimal policies when the policy is one-dimensional.
The following result imposes no condition on how the shape of the demand distribution $s(k;\theta)$ varies with $\theta$, other than the decrease of the toll revenue.
\begin{pro}
  \label{pro:more_staggering}
  Let $\theta \in [\theta^{0}, \overline{\theta}] \subset \mathbb{R}$ index the degree of dispersion of the demand, suppose that the capacity pattern lies in $\Omega_{\mathrm{QRP}}$ at every $\theta$ in this interval, and suppose that $\TE{TR}(\theta)$ is strictly decreasing in $\theta$ there.
  Then every minimizer $\theta^{\star}_{\mathrm{NE}}$ of $F^{\mathrm{NE}}(\theta)$ satisfies $\theta^{\star}_{\mathrm{NE}} \geq \theta^{\star}_{\mathrm{TE}}$ for every minimizer $\theta^{\star}_{\mathrm{TE}}$ of $F^{\mathrm{TE}}(\theta)$.
\end{pro}
\begin{prf}
  See Appendix~\ref{subsec:prf_more_staggering}.
\end{prf}
The toll revenue $\TE{TR}(\theta)$ coincides with the queuing cost borne in the NE (\cref{lem:qc_tr}).
When dispersing the demand reduces the total toll revenue, staggering reduces the queuing cost in the NE scenario, a saving that has no counterpart in the TE scenario.
The planner in the NE scenario therefore staggers at least as much.\footnote{The comparison depends only on the difference between the two objectives, so any force that enters both alike leaves it intact. In the staggered work hours literature that follows \citet{Henderson1981-swh}, and in its bottleneck version in \citet{Takayama2015-xx}, synchronized start times carry an agglomeration benefit that an individual choosing a start time does not internalize. That benefit is a property of the distribution and enters $F^{\mathrm{TE}}$ and $F^{\mathrm{NE}}$ alike, so it leaves the ordering of \cref{pro:more_staggering} unchanged.}
The decrease of the toll revenue in $\theta$ is a property of the TE solution and can be checked on it; no further assumption on the demand is needed.
\Cref{subsec:app_numerical} checks it on the TE solutions of the numerical example.
At a single bottleneck this comparison can be made without the framework, because the no-toll equilibrium there is known in closed form for the piecewise linear schedule delay cost function \citep{Vickrey1969-ic,Hendrickson1981-cu}.
On the corridor, it cannot: the queuing cost is the sum $\sum_{i \in \ClI} \TE{TR}_{i}(\theta)$ over bottlenecks whose active time windows are nested, and the equilibrium that carries it is the one \cref{thm:QRP} constructs.
\par

\subsection{Numerical example}
\label{subsec:app_numerical}
The corridor has three bottlenecks with capacities $\Vtmu = (3,2,1)$, land areas $a = (1,2,4)$, zero free-flow travel times, and the quadratic schedule delay cost $c(k,t) = \beta (t-k)^{2}/2$ with $\beta = 0.15$.
Time is measured in hours from 8:00, so the preferred arrival times $\ClK = [-2.5, 2.5]$ range from 5:30 to 10:30, and the commuting period is $\ClT = [-3.9, 3.9]$.
The total population is $Q = 7$, and the population and the capacities are in arbitrary units.
The quadratic schedule delay cost function has a slope that varies smoothly with the displacement $t - k$, so the slope condition \cref{eq:QRP_Condition} can be read off the solution at every arrival time.
(C5) holds on $\ClK \times \ClT$ exactly when $\beta < 1 / (k^{+} - t^{-}) = 1/6.4$, which $\beta = 0.15$ meets, and the upper bounds of \cref{eq:QRP_Condition} are $1/2$ at bottleneck 1 and $1$ at bottleneck 2.
\par
For simplicity, the policy is a family with a single parameter: a uniform scaling of the baseline density about its mean, $s(k;\theta) = s_{0}(k/\theta)/\theta$ with $\theta \geq 1$, so staggering means raising $\theta$.
Three baselines are compared.
Each is built from the symmetric beta density on a bounded interval, $b_{a}(k;h) \propto (1 - (k/h)^{2})^{a-1}$ for $|k| \leq h$ and zero elsewhere, whose standard deviation is $h/\sqrt{2a+1}$.
The unimodal baseline is $b_{3}(k;h)$ with $h = 0.2\sqrt{7} \approx 0.53$, so its standard deviation is $0.2$ hours.
The bimodal baseline is an equal mixture of two components $b_{3}$ with standard deviation $0.12$ hours ($h \approx 0.32$), centered at 7:36 and 8:24 ($k = \mp 0.4$).
The uniform baseline is $b_{1}(k;h)$ with $h = 0.35$, uniform from 7:39 to 8:21.
Each baseline is scaled to the total population $Q$.
The unimodal and the uniform baselines spread the preferred arrival times almost equally widely around 8:00, $M_{2} = 0.28$ and $0.29$ with $M_{2} = \int_{\ClK} k^{2} s_{0}(k)\,\mathrm{d}k$, while the bimodal baseline spreads them about four times as widely, $M_{2} = 1.22$.
\par
The scaled densities lie inside $\ClK$ for every $\theta$ considered below, so the map $k \mapsto \theta k$ moves the baseline to $s(\cdot\,;\theta)$, and the squared $2$-Wasserstein distance between the two is $(\theta-1)^{2} M_{2}$.
The rescheduling cost is $\Psi(\theta) = \rho\,(\theta-1)^{2} M_{2}$, the cost of moving every commuter from the preferred arrival time $k$ to $\theta k$ when a displacement of $x$ hours costs $\rho x^{2}$ per commuter.
The second moment $M_{2}$ includes the total population $Q$, and $\rho$ is measured in units of cost per commuter per squared hour.
\par
For each baseline and each $\theta$ on the grid $\theta = 1, 1.125, \dots, 3.375$, we solve \texttt{[TE-LP]}, read $\TE{TR}(\theta)$ from the dual solution, and minimize $F^{X}(\theta)$ on a spline interpolation.\footnote{The scale $\theta$ takes $20$ equally spaced values in $[1, 3.375]$, and the arrival time and the preferred arrival time are discretized into $320$ and $200$ intervals. $F^{X}(\theta)$ is minimized on a cubic spline interpolation of $V(\theta)$ and $\TE{TR}(\theta)$ over the $20$ values.}
A bottleneck is counted active at a time $t$ if its toll at $t$ exceeds $10^{-6}$, and its time window is the set of such times.
No bottleneck is false at any $\theta$ on the grid, so \cref{asm:nofalse} holds.
On the active time window of each bottleneck, we observe that the largest slope stays at least $0.45$ below that bottleneck's upper bound in \cref{eq:QRP_Condition}.
The capacity pattern therefore lies in $\Omega_{\mathrm{QRP}}$ at every $\theta$ on the grid.
We also verified the envelope formula of \cref{pro:envelope} for the unimodal baseline: the gradient $\int_{\ClK} \TE{\pi}(k)\, \partial_{\theta} s(k;\theta)\, \mathrm{d}k$ agrees with the central difference of $V(\theta)$ to within $1\%$ at every $\theta$ tested.
\par
\begin{figure}[tbp]
  \centering
  \includegraphics[width=0.8\textwidth]{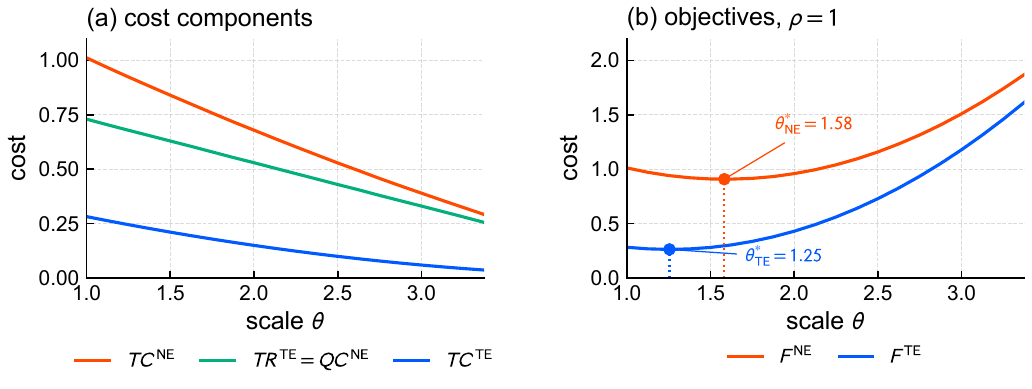}
  \caption{(a) TE total cost, TE toll revenue, and NE total cost against the scale $\theta$ for the unimodal baseline. (b) The two objectives at $\rho = 1$, with their minimizers marked.}
  \label{fig:stagger_curves}
\end{figure}

\Cref{fig:stagger_curves} shows the cost components and the two objectives for the unimodal baseline.
We observe that the toll revenue is $2.6$ times the TE total cost at the baseline and that the ratio grows as the demand spreads.
Queuing is therefore the larger part of the NE total cost in this example.
We also observe that the toll revenue decreases in $\theta$ over the whole grid for all three baselines, as \cref{pro:more_staggering} requires.
Every optimum reported below lies in the interior of the grid.
In the figure, the two objectives reach their minima at different points, and the gap between them is the toll revenue term of \cref{eq:ne_foc}.
At $\rho = 1$, the three marginal quantities of the unimodal baseline are
\begin{align}
  \left(
    -\diffp{V(\theta)}{\theta},\;
    -\diffp{\TE{TR}(\theta)}{\theta},\;
    \diffp{\Psi(\theta)}{\theta}
  \right)
  =
  \begin{dcases}
    (0.14,\; 0.20,\; 0.14) & \text{at } \theta = \theta^{\star}_{\mathrm{TE}} = 1.25,
    \\
    (0.13,\; 0.20,\; 0.33) & \text{at } \theta = \theta^{\star}_{\mathrm{NE}} = 1.58.
  \end{dcases}
  \label{eq:stagger_foc_numbers}
\end{align}
The planner in the TE scenario stops where the schedule delay saving meets the marginal rescheduling cost.
At that point, the planner in the NE scenario still gains the reduction in queuing cost, whose marginal value is larger than the schedule delay saving it accompanies.
It therefore keeps dispersing until the two savings together meet a marginal rescheduling cost more than twice as large.
\par
\begin{figure}[tbp]
  \centering
  \includegraphics[width=0.95\textwidth]{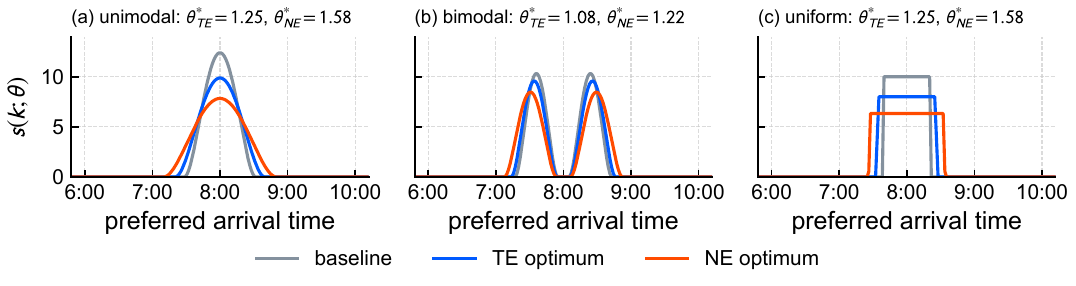}
  \caption{Preferred arrival time densities $s(k;\theta)$ at the baseline and at the two optima, for three baseline shapes, with $\rho = 1$.}
  \label{fig:stagger_shapes3}
\end{figure}

\Cref{fig:stagger_shapes3} shows the density at the baseline and at the two optima for each baseline shape, and \cref{tab:stagger} reports the optimal scales.
\begin{table}[tbp]
  \centering
  \caption{Optimal scale of the baseline density in the TE and NE scenarios. Ratios are computed from unrounded optima.}
  \label{tab:stagger}
  \begin{tabular}{llccc}
    \toprule
    Baseline & $\rho$ & $\theta^{\star}_{\mathrm{TE}}$ & $\theta^{\star}_{\mathrm{NE}}$ & $\theta^{\star}_{\mathrm{NE}} / \theta^{\star}_{\mathrm{TE}}$ \\
    \midrule
    unimodal & 0.3 & 1.73 & 2.72 & 1.57 \\
             & 1   & 1.25 & 1.58 & 1.26 \\
             & 3   & 1.09 & 1.21 & 1.11 \\
    \midrule
    bimodal  & 0.3 & 1.23 & 1.56 & 1.27 \\
             & 1   & 1.08 & 1.22 & 1.13 \\
             & 3   & 1.03 & 1.08 & 1.05 \\
    \midrule
    uniform  & 0.3 & 1.71 & 2.62 & 1.53 \\
             & 1   & 1.25 & 1.58 & 1.26 \\
             & 3   & 1.09 & 1.20 & 1.11 \\
    \bottomrule
  \end{tabular}
\end{table}
We observe that the planner in the NE scenario staggers strictly more under all three baselines and at every rescheduling cost tested, consistent with \cref{pro:more_staggering}.
As the rescheduling cost $\rho$ increases, both optimal scales approach the baseline value $\theta^{0} = 1$, and their ratio approaches one.
The baseline governs how much is at stake, not the direction.
The bimodal baseline is already dispersed, so it has the least to gain, and its wider spread makes each unit of $\theta$ about four times as costly to reach.
Its optimal scales are therefore the closest to one.
Under the scaling family, its two peaks move apart: at $\rho = 1$ each peak moves outward by about 2 minutes under the TE and by about 5 minutes under the NE.
The unimodal and the uniform baselines, which spread the preferred arrival times almost equally widely, give almost the same optima.
\par

The optimal distribution of preferred arrival times therefore depends on whether the corridor is tolled.
A planner who sets staggered work hours has to know whether the corridor is tolled.
In our examples at $\rho = 1$, the same demand and the same rescheduling cost call for preferred arrival times spread over a time span $1.1$ to $1.3$ times as long when it is not.
\Cref{pro:more_staggering} determines the direction of the gap, and in the examples the rescheduling cost and the baseline demand determine its size.

\par

\section{Conclusion}
\label{sec:Conclusion}

We developed a framework that derives and compares the toll equilibrium (TE) state and the no-toll equilibrium (NE) state of a corridor network with multiple bottlenecks, on which commuters have heterogeneous preferred arrival times and choose both their residential location and their departure time.
We characterized the TE state by formulating the TE problem as a linear program that nests a one-dimensional optimal transport problem.
We then constructed the NE state from the TE state through the queue replacement principle (QRP).
We proved the QRP when the capacities decrease toward the upstream end sufficiently fast relative to the slope of the schedule delay cost.
Under this condition, the queuing delays, the arrival flows, the equilibrium costs, and the land rents of the NE state are recovered from the solution of the TE problem.
As an application, we compared the optimal staggering of preferred arrival times between the TE and NE scenarios through the linear program of the TE problem.
The optimal distribution of preferred arrival times differed between the two scenarios, because the presence of queues changes the effect of dispersing the demand on the total cost.
\par
The framework relies on the conditions for the QRP, a fixed lot size, and inelastic demand.
Three extensions follow: the NE state outside the domain in which the QRP holds, second-best pricing with tolls at a subset of the bottlenecks, and general networks \citep{Sakai2026-rdtc}.

\section*{CRediT authorship contribution statement}
\textbf{Takara Sakai}: Writing -- original draft, Software, Project administration, Methodology, Funding acquisition, Formal analysis, Conceptualization.
\textbf{Takashi Akamatsu}: Writing -- review \& editing, Supervision, Methodology, Funding acquisition, Conceptualization.
\textbf{Koki Satsukawa}: Writing -- review \& editing, Methodology, Funding acquisition, Formal analysis.

\section*{Declaration of competing interest}
The authors declare that they have no known competing financial interests or personal relationships that could have appeared to influence the work reported in this paper.

\section*{Data availability}
No empirical data were used for the research described in the article.
The code that produces the numerical examples is available from the corresponding author upon request.

\section*{\raggedright Declaration of generative AI and AI-assisted technologies in the manuscript preparation process}
During the preparation of this work, the authors used the Claude and GPT model families for coding and writing assistance.
After using these tools, the authors reviewed and edited the content as needed and take full responsibility for the content of the published article.

\section*{Acknowledgements}
This work was supported by Japan Society for the Promotion of Science (JSPS) KAKENHI Grant Numbers JP26K17486, JP24K00999, and JP26K01060, and the Support Program for Urban Studies of the Obayashi Foundation.

\appendix
\numberwithin{equation}{section}
\numberwithin{figure}{section}
\numberwithin{table}{section}
\section{Optimal transport and submodular functions}
\label{sec:OptimalTransport}
This section briefly summarizes the framework of optimal transport theory \citep{Rachev1998-bb,Villani2008-qr,Galichon2016-dh}, which will be used to analyze the TE problem, \texttt{[TE-Sub]}.
Specifically, we restate several properties of the doubly constrained optimal transport problem (the Monge--Kantorovich problem) that are utilized in this study, by citing relevant results from the existing literature.
The notation in this section differs from that in the main text.

\par
The Monge--Kantorovich problem seeks an optimal transport plan that minimizes the total transportation cost between supply and demand distributions, defined over their respective spaces, while satisfying both supply and demand constraints.
Formally, we define one-dimensional continuous spaces of supply and demand as $X \subseteq \mathbb{R}$ and $Y \subseteq \mathbb{R}$, respectively.
A point in each space is denoted by $x \in X$ and $y \in Y$.
Let $F_1(x)$ and $F_2(y)$ denote the cumulative distribution functions (CDFs) of the supply and demand, respectively.\footnote{
If the supply or demand locations are defined discretely, stepwise cumulative distribution functions can be used instead.}
These CDFs satisfy
$F_1(-\infty)=F_2(-\infty)=0$ and $F_1(+\infty)=F_2(+\infty)$,
meaning that the total supply equals the total demand.

\par
Let $c(x,y): \mathbb{R}^2 \to \mathbb{R}$ denote the unit transportation cost from $x$ to $y$.
Then, the Monge--Kantorovich problem can be formulated as follows, where the goal is to determine the joint cumulative distribution function $F(x,y)$:\footnote{
See \citet{Rachev1998-bb} for a detailed formulation.}
\begin{align}
 \texttt{[OTP]} \quad
\min_{F \in \mathcal{F}(F_1, F_2)} \quad
& Z^{\mathrm{P}}(F) \equiv \int_{X \times Y} c(x,y) \, \mathrm{d}F(x,y) \\
\mathrm{where} \quad
& \mathcal{F}(F_1, F_2)
\equiv
\left\{ F(x,\infty)=F_1(x),\;
F(\infty,y)=F_2(y),\;
\forall (x,y) \in \mathbb{R}^2 \right\}.
\notag
\end{align}

The feasible region $F \in \mathcal{F}(F_1,F_2)$ represents the double (supply-demand) constraints of the problem.
Let $\lambda_1(x)$ and $\lambda_2(y)$ denote the corresponding Lagrange multipliers associated with the supply and demand constraints, respectively.

\par
In optimal transport theory, it is known that when the transportation cost function of problem \texttt{[OTP]} satisfies submodularity, a closed-form analytical solution can be obtained
\citep{Hoffman1963-xh, Cambanis1976-sn, Dubuc1999-eo, Burkard2007-cq}.
This result is summarized below.

\begin{thm}[\citet{Cambanis1976-sn, Dubuc1999-eo}]
\label{thm:5_Frechet}
Let $c: \mathbb{R}^2 \to \mathbb{R}$ be a submodular function, and assume that
$\sup_{F \in \mathcal{F}(F_1, F_2)} Z^{\mathrm{P}}(F) < \infty$.
Then, the Fréchet-Hoeffding distribution
\begin{align}
F^{\ast}(x,y) = \min \left\{ F_1(x), F_2(y) \right\},
\qquad \forall (x,y) \in \mathbb{R}^2,
\label{Eq:5_Frechet}
\end{align}
is a solution to problem \texttt{[OTP]} \citep{Cambanis1976-sn}; when $c$ is strictly submodular, it is the unique solution \citep{Dubuc1999-eo}.
\end{thm}

\par
The optimal Lagrange multipliers can also be derived as follows:
\begin{align}
\lambda^{\ast}_{2}(y) &= C + \int_{y_{0}}^{y}
\left.
\frac{\partial c(x,y)}{\partial y}
\right|_{(x, y) = (T(y'), y')}
\mathrm{d}y',
&& \forall y \in \mathbb{R},
\\
\lambda^{\ast}_{1}(x) &= \max_{y} \left\{ \lambda^{\ast}_{2}(y) - c(x,y) \right\}, && \forall x \in \mathbb{R}, 
\end{align} 
where $C$ is an integration constant, $y_{0}$ is a reference point in the support of $F_{2}$, and $T(y)$ denotes the \textit{optimal transport mapping}, defined as
\begin{align} 
T(y) = F_{1}^{-1}\big(F_{2}(y)\big). 
\end{align}

\section{Proofs of theorems and lemmas}
\subsection{Proof of \cref{lem:SpatialSorting_TE}}
\label{appendix:Proof_of_Lemma_SpatialSorting_TE}
When $b^{-}_{i}(t) \geq 1$ the parent is active, so the complementarity condition~\eqref{eq:TE-KKT_BottleneckCapacityCondition} gives
\begin{align}
  \sum_{j; j \geq b^{-}_{i}(t)} \int_{k \in \ClK} \TE{q}_{j}(k,t) \mathrm{d} k = \mu_{b^{-}_{i}(t)};
\end{align}
when $b^{-}_{i}(t) = 0$ no bottleneck at or downstream of $i$ is active, so the flow toward the CBD is the total $m(t)$.
The upstream boundary $b^{+}_{i}(t)$ is active or the outer boundary with $\mu_{I+1} = 0$, so
\begin{align}
  \sum_{j; j \geq b^{+}_{i}(t)} \int_{k \in \ClK} \TE{q}_{j}(k,t) \mathrm{d} k = \mu_{b^{+}_{i}(t)}.
\end{align}
Subtracting the two cumulatives yields \cref{eq:runsum}.
The bottlenecks $j$ with $b^{-}_{i}(t) < j < b^{+}_{i}(t)$ are slack, so a reallocation of flow among the origins $j \in [b^{-}_{i}(t), b^{+}_{i}(t))$ that keeps the capacity inequalities of these slack bottlenecks satisfied leaves every constraint and the objective unchanged, and only their sum is pinned.
The reallocation is also required to respect the land market clearing condition, which sets each origin's total at $\int_{t \in \ClT} \int_{k \in \ClK} q_{i}(k,t) \mathrm{d} k \mathrm{d} t = a_{i}$, with equality at every origin since $Q = \sum_{i \in \ClI} a_{i}$.
The free-flow part of the objective, $\sum_{i \in \ClI} \bigl( \sum_{j; j \leq i} f_{j} \bigr) a_{i}$, is then a constant.
The schedule delay part depends on the flow only through the aggregate plan, so the objective is indeed unchanged.
\qed

\subsection{Proof of \cref{lem:block}}
\label{subsec:prf_block}
Write $L_{i} \DEF \TE{r}_{i} + \sum_{j;j\leq i} f_{j}$, $P_{i}(t) \DEF \sum_{j;j\leq i} \TE{p}_{j}(t)$ with $P_{0} \equiv 0$, and $U(t) \DEF \sup_{k \in \ClK} \{ \TE{\pi}(k) - c(k,t) \}$.
The choice condition \cref{eq:TE-KKT_CommuterChoiceCondition} gives $P_{i}(t) \geq U(t) - L_{i}$ for every $i$ and $t$, with equality when origin $i$ arrives at $t$.
The proof proceeds in three steps.
\par
First, suppose that bottleneck $i$ is active at $t$.
Its capacity constraint binds, so the origins $j \geq i$ arrive at the total rate $\mu_{i}$, while the origins $j \geq i+1$ arrive at a total rate of at most $\mu_{i+1}$, with $\mu_{I+1} = 0$.
Origin $i$ therefore arrives at $t$ at a rate of at least $\overline{\mu}_{i} > 0$ by \cref{asm:caps}, and $P_{i}(t) = U(t) - L_{i}$.
For $i \geq 2$, this gives $0 < \TE{p}_{i}(t) = P_{i}(t) - P_{i-1}(t) \leq L_{i-1} - L_{i}$.
Hence $L_{i-1} > L_{i}$ for every bottleneck $i \geq 2$ that is not false.
\par
Second, let bottleneck $i \geq 2$ be false, so that $P_{i}(t) = P_{i-1}(t)$ for all $t$.
Every origin is full, so origins $i-1$ and $i$ each arrive at some time.
At a time at which origin $i$ arrives, $U(t) - L_{i} = P_{i}(t) = P_{i-1}(t) \geq U(t) - L_{i-1}$, so $L_{i} \leq L_{i-1}$.
At a time at which origin $i-1$ arrives, $U(t) - L_{i-1} = P_{i-1}(t) = P_{i}(t) \geq U(t) - L_{i}$, so $L_{i-1} \leq L_{i}$.
Hence $L_{i-1} = L_{i}$ for every false bottleneck $i \geq 2$.
\par
Third, let bottleneck $i$ be active at $t$, and let $j$ be the first bottleneck upstream of $i$ that is not false.
The bottlenecks $i+1, \dots, j-1$ are false, so $L_{j-1} = L_{i}$ and $P_{j-1}(t) = P_{i}(t) = U(t) - L_{i}$ by the first two steps.
Since bottleneck $j$ is not false, $L_{j-1} > L_{j}$, and
\begin{align}
  P_{j}(t) \geq U(t) - L_{j} > U(t) - L_{j-1} = P_{j-1}(t),
\end{align}
so $\TE{p}_{j}(t) > 0$.
Repeating the argument from bottleneck $j$ shows that every bottleneck upstream of $i$ that is not false is active at $t$.
Under \cref{asm:nofalse}, these are all the bottlenecks upstream of $i$, which gives \cref{eq:block}.
\qed

\subsection{Proof of \cref{lem:WindowNesting_TE}}
\label{subsec:prf_WindowNesting}
  Suppose that \cref{asm:caps,asm:nofalse,asm:notollfree} hold and origin $i$ arrives at $t$.
  Then $i \geq \ell(t)$ by \cref{asm:notollfree}, so bottlenecks $i+1$ and $i+2$ are active by \cref{lem:block}, with the virtual bottleneck $I+1$ always active.
  By \cref{eq:qi=mu_i}, origin $i+1$ arrives at $t$ at the rate $\overline{\mu}_{i+1} > 0$, which gives $\TE{\ClT}_{i} \subseteq \TE{\ClT}_{i+1}$.
  \qed

\subsection{Proof of \cref{lem:5_Submodular}}
\label{subsec:prf_lem_5_Submodular}
Fix $k \leq k'$ and $t \leq t'$.
By (C3) the map $c(k, \cdot)$ is convex, hence absolutely continuous, so $c(k,t') - c(k,t) = \int_{t}^{t'} \diffp{c(k,u)}{u} \mathrm{d} u$, and the same holds for $k'$.
By (C4), the integrand at $k'$ is no larger than the integrand at $k$ at every $u$, so $c(k',t') - c(k',t) \leq c(k,t') - c(k,t)$, which is the submodularity condition (\cref{dfn:SubModular}).
When the monotonicity in (C4) is strict, the inequality is strict for $k < k'$ and $t < t'$, so the submodularity is strict.
\qed

\subsection{Derivation of the TE cost pattern}
\label{appendix:derivation_TE_cost}
We derive the equilibrium cost $\TE{\pi}(k)$, the toll pattern $\TE{p}_{i}(t)$, and the land rent $\TE{r}_{i}$ under \cref{asm:caps,asm:nofalse,asm:notollfree}.
The derivation proceeds constructively from the optimal transport map $T(k) = M^{-1}(S(k))$ established in \cref{cor:OptimalTransportMap_TE}.
It consists of three steps: the equilibrium cost (Step~1), the land rents and the total tolls (Step~2), and the toll pattern (Step~3).
\par
\textit{Step 1 (Equilibrium cost).}
The subproblem \texttt{[TE-Sub]} has the structure of a Monge--Kantorovich problem (\cref{sec:OptimalTransport}).
By identifying $m(t)$ with the supply distribution and $s(k)$ with the demand distribution, the Lagrange multiplier associated with the demand conservation constraint \cref{eq:TE-Sub_TypeConservation} gives the equilibrium cost.
The multiplier of \texttt{[TE-Sub]} is determined up to an additive constant; since \texttt{[TE-Sub]} omits the free-flow travel time $\sum_{j \in \ClI} f_{j}$ (constant under the land market clearing condition), the multiplier of the full problem exceeds that of \texttt{[TE-Sub]} by exactly this term.
Applying the formula for optimal Lagrange multipliers in \cref{sec:OptimalTransport} with the boundary condition $\TE{p}_{i}(t) = 0$ at the endpoints of $\TE{\ClT}_{i}$ (which implies $\TE{\pi}(k^{-}) = c(k^{-}, T(k^{-})) + \sum_{j \in \ClI} f_{j}$), we obtain:
\begin{align}
  \TE{\pi}(k) = c(k^{-}, T(k^{-})) + \sum_{j \in \ClI} f_{j} + \int^{k}_{k^{-}} \left. \diffp{c(k, t)}{k} \right|_{(k, t) = (\xi, T(\xi))} \mathrm{d}\xi
  &&\forall k \in \ClK.
\end{align}
This holds for any density $s(k)$ of \cref{subsec:Network}, with $k^{-}$ taken as the lower end of the support of $s$ when the density vanishes near the lower end of $\ClK$.
The optimal transport map $T(k)$ encodes the dependence on $s(k)$ through the cumulative distributions $S(k)$ and $M(t)$.
\par
\textit{Step 2 (Land rents and total tolls).}
For $t \in \TE{\ClT}_{i}$, origin $i$ serves the type arriving at $t$, and the commuter choice condition \cref{eq:TE-KKT_CommuterChoiceCondition} gives the total toll that its commuters pay:
\begin{align}
  \sum_{j;j\leq i} \TE{p}_{j}(t) = \max_{k \in \ClK_{i}} \left\{ \TE{\pi}(k) - c(k,t) \right\} - \TE{r}_{i} - \sum_{j;j\leq i} f_{j}.
\end{align}
This expression needs the rent $\TE{r}_{i}$, and the rent is determined by a toll, so the tolls and the rents are determined jointly.
The system is nevertheless a chain that starts at the most upstream origin.
The boundary type $k^{+}_{i}$ (the latest type at origin $i$) arrives at the end of $\TE{\ClT}_{i}$, where $\TE{p}_{j}(T(k^{+}_{i})) = 0$ for $j \leq i$ by complementarity.
This type is indifferent between origins $i$ and $i+1$:
\begin{align}
  &\TE{r}_{i} + \sum_{j;j\leq i} f_{j} + \sum_{j;j\leq i} \TE{p}_{j}(T(k^{+}_{i})) + c(k^{+}_{i}, T(k^{+}_{i}))
  \notag
  \\
  &\qquad = \TE{r}_{i+1} + \sum_{j;j\leq i+1} f_{j} + \sum_{j;j\leq i+1} \TE{p}_{j}(T(k^{+}_{i})) + c(k^{+}_{i}, T(k^{+}_{i})).
\end{align}
The vanishing tolls reduce it to
\begin{align}
  \TE{r}_{i} = \TE{r}_{i+1} + \sum_{j;j\leq i+1} \TE{p}_{j}(T(k^{+}_{i})) + f_{i+1},
  \qquad \TE{r}_{I} = 0,
\end{align}
whose right-hand side involves origin $i+1$ only.
Starting from $\TE{r}_{I} = 0$, the total toll of origin $I$ follows, the recursion gives $\TE{r}_{I-1}$, and alternating the two steps down to $i = 1$ yields every rent and every total toll.
\par
\textit{Step 3 (Toll pattern).}
The time windows are nested (\cref{eq:Ti_Ti-1}) and each toll vanishes outside its time window, so the toll of bottleneck $i$ is
\begin{align}
  \TE{p}_{i}(t) =
  \begin{dcases}
    \sum_{j;j\leq i} \TE{p}_{j}(t) - \sum_{j;j\leq i-1} \TE{p}_{j}(t)
    &\mathrm{if}\ t \in \TE{\ClT}_{i},
    \\
    0
    &\text{otherwise},
  \end{dcases}
\end{align}
where the second total is zero outside $\TE{\ClT}_{i-1}$.
Dual feasibility of \texttt{[TE-LP]} guarantees that $\TE{p}_{i}(t) \geq 0$.
All expressions above depend on $s(k)$ only through the optimal transport map $T(k) = M^{-1}(S(k))$.
\qed

\subsection{Proof of \cref{lem:toll_profile}}
\label{subsec:prf_toll_profile}
Write $P_{i}(t) \DEF \sum_{j;j\leq i} \TE{p}_{j}(t)$ for the total toll of origin $i$, with $P_{0} \equiv 0$.
The proof consists of three steps: Step~1 shows that $U(t)$ is Lipschitz continuous, Step~2 derives \cref{eq:toll_profile}, and Step~3 characterizes the active sets and the tolls at their endpoints.
\par
\textit{Step 1 (Continuity of $U$).}
By (C3), $\partial c(k,t)/\partial t$ is nondecreasing in $t$, and by (C4) it is nonincreasing in $k$.
On $\ClK \times \ClT$ it therefore lies between $\partial c(k^{+},t^{-})/\partial t$ and $\partial c(k^{-},t^{+})/\partial t$, which are finite, and we let $G$ be the larger of their absolute values.
Each function $t \mapsto \TE{\pi}(k) - c(k,t)$ is then Lipschitz continuous with constant $G$.
The choice condition \cref{eq:TE-KKT_CommuterChoiceCondition} at any fixed origin and time bounds $\TE{\pi}(k) - c(k,t)$ from above uniformly in $k$, so $U(t)$ is finite and Lipschitz continuous with constant $G$.
\par
\textit{Step 2 (Total tolls).}
The choice condition gives $L_{i} + P_{i}(t) \geq \TE{\pi}(k) - c(k,t)$ for every $k$, so $P_{i}(t) \geq U(t) - L_{i}$, and $P_{i}(t) \geq 0$ since the tolls are nonnegative.
If origin $i$ arrives at $t$, the choice condition holds with equality for the arriving type, so $P_{i}(t) = U(t) - L_{i}$.
If origin $i$ does not arrive at $t$, bottleneck $i$ is slack: were it active, bottleneck $i+1$ would be active by \cref{eq:block} (the virtual bottleneck when $i = I$), and \cref{eq:qi=mu_i} would make origin $i$ arrive at the rate $\overline{\mu}_{i} > 0$ given by \cref{asm:caps}.
By \cref{eq:block}, every bottleneck $j < i$ is then slack too, so $P_{i}(t) = 0$.
In both cases $P_{i}(t) = \max\{U(t) - L_{i}, 0\}$.
These statements hold at almost every $t$, since the flows are densities in $t$; taking the tolls equal to \cref{eq:toll_profile} at every $t$ changes them only on a set of times of measure zero and leaves every condition of \texttt{[TE-LCP]} intact.
\par
\textit{Step 3 (Active sets and endpoints).}
By Steps 1 and 2, each $P_{i}$ is Lipschitz continuous, and so is $\TE{p}_{i} = P_{i} - P_{i-1}$.
By \cref{eq:block}, bottleneck $i$ is active at $t$ exactly when some bottleneck $j \leq i$ is, that is, when $P_{i}(t) > 0$, so $\ClT^{\mathrm{Active}}_{i} = \{ t : U(t) > L_{i} \}$, which is open since $U$ is continuous.
No commuter arrives near either end of $\ClT$, so $P_{I}$ vanishes there by Step 2, and every interval of $\ClT^{\mathrm{Active}}_{i} \subseteq \ClT^{\mathrm{Active}}_{I}$ has its endpoints in the interior of $\ClT$.
Such an endpoint $t'$ does not belong to $\ClT^{\mathrm{Active}}_{i}$ but is a limit of points of it, so $U(t') = L_{i}$ by continuity and $P_{i}(t') = 0$.
Since the tolls are nonnegative, $\TE{p}_{j}(t') \leq P_{i}(t') = 0$ for every $j \leq i$.
\qed

\subsection{Proof of \cref{thm:QRP}}
\label{subsec:prf_qrp}

We verify that a candidate NE solution constructed via the QRP satisfies all equilibrium conditions.
Set $\NE{w}_{i}(t) = \TE{p}_{i}(t)$, $\NE{r}_{i} = \TE{r}_{i}$, $\NE{\pi}(k) = \TE{\pi}(k)$, and place the candidate flow on the TE support, $\NE{\ClT}_{i,k} = \TE{\ClT}_{i,k}$.
The NE choice condition \cref{eq:NE_CommuterChoiceCondition} then coincides with the TE choice condition \cref{eq:TE-KKT_CommuterChoiceCondition}, so it holds with equality on the support and with $\geq$ elsewhere.
Write $g^{X}_{i}(t) \DEF \int_{k \in \ClK} q^{X}_{i}(k,t)\,\mathrm{d}k$ for the aggregate arrival rate of origin $i$ in state $X \in \{\mathrm{TE}, \mathrm{NE}\}$, and $\kappa(t) \DEF T^{-1}(t)$ for the type arriving at $t$, which is unique on the TE support by \cref{lem:TemporalSorting_TE}.
The candidate places the arrivals of origin $i$ at $t$ on the type $\kappa(t)$, so its flow is the measure $g^{\mathrm{NE}}_{i}(t)\,\mathrm{d}t\,\delta_{\kappa(t)}(\mathrm{d}k)$ and is determined by the rates $g^{\mathrm{NE}}_{i}(t)$ alone.
Recall that $\ClT^{\mathrm{Active}}_{i}$ is the set of times at which bottleneck $i$ is active.
By \cref{eq:block}, $\ClT^{\mathrm{Active}}_{1} \subseteq \ClT^{\mathrm{Active}}_{2} \subseteq \cdots \subseteq \ClT^{\mathrm{Active}}_{I}$, the frontier bottleneck $\ell(t)$ is the smallest $i$ with $t \in \ClT^{\mathrm{Active}}_{i}$, and $\ClT^{\mathrm{Active}}_{i} \subseteq \TE{\ClT}_{i}$ by \cref{eq:qi=mu_i}, whereas $\TE{\ClT}_{i} \setminus \ClT^{\mathrm{Active}}_{i}$ carries the toll-free arrivals of origin $i$.
The candidate sets $g^{\mathrm{NE}}_{i}(t) = g^{\mathrm{TE}}_{i}(t)$ for $t \notin \ClT^{\mathrm{Active}}_{i}$, which keeps the toll-free arrivals of the origins below the frontier at their TE values, and the rates on $\ClT^{\mathrm{Active}}_{i}$ are computed in Step~1.
It remains to verify that the resulting flow pattern satisfies (i) non-negativity, (ii) the consistency condition \cref{Eq:TauConsistency}, and (iii) the land market clearing and demand conservation conditions.
For $t \notin \ClT^{\mathrm{Active}}_{i}$ the candidate rate is nonnegative, and the queuing inequality of \cref{Eq:QueueCondRevised} holds because the flow through bottleneck $i$ is its TE flow.
Every bottleneck $j \leq i$ is slack at $t$ by \cref{eq:block}, so $\NE{\dot{\sigma}}_{i}(t) = 1$.
The origins $j \geq \ell(t)$ together arrive at $\mu_{\ell(t)}$ in both states (Step~1) and the origins $i \leq j < \ell(t)$ keep their TE rates, so $\sum_{j;j \geq i} g^{\mathrm{NE}}_{j}(t) = \sum_{j;j \geq i} g^{\mathrm{TE}}_{j}(t)$, which is at most $\mu_{i}$ by the capacity constraint \cref{eq:TE-LP-Bottleneck}.
The computation below verifies the active bottlenecks.
The verification consists of five steps: Step~0 derives the slopes of the tolls on the TE support, Steps~1 to 3 verify non-negativity, land market clearing, and demand conservation, and Step~4 shows that \cref{eq:QRP_Condition} is necessary on $\ClT^{\mathrm{Active}}_{i}$.
\par
\textit{Step 0 (Toll slopes on the support).}
Let origin $i$ serve type $k$ at $t = T(k)$.
The TE choice condition holds with equality there, $\TE{r}_{i} + \sum_{j;j\leq i} f_{j} + \sum_{j;j\leq i} \TE{p}_{j}(T(k)) + c(k,T(k)) = \TE{\pi}(k)$.
Differentiating in $k$ wherever $T$ is differentiable, and using $\mathrm{d}\TE{\pi}(k)/\mathrm{d}k = \partial c / \partial k\,(k, T(k))$ from \cref{subsec:TE_cost_pattern}, gives
\begin{align}
  \sum_{j;j\leq i} \TE{\dot{p}}_{j}(t) = - \diffp{c(k,t)}{t}, \qquad t = T(k) \in \TE{\ClT}_{i,k}.
  \label{eq:toll_slope}
\end{align}
Let bottleneck $i$ be active at $t$, the case that the computation below needs.
By \cref{eq:block}, bottleneck $i+1$ is active as well, so origin $i$ arrives at $t$ by \cref{eq:qi=mu_i}.
If origin $i-1$ also arrives at $t$, the $c(k,t)$ terms cancel between the two choice conditions as in \cref{subsec:TE_flow_pattern}, so $\TE{p}_{i}$ is flat near $t$ and $\TE{\dot{p}}_{i}(t) = 0$.
If origin $i-1$ does not arrive at $t$, bottleneck $i-1$ is slack, since otherwise \cref{eq:block} and \cref{eq:qi=mu_i} would make origin $i-1$ arrive at the rate $\overline{\mu}_{i-1} > 0$.
By \cref{eq:block}, every bottleneck $j < i$ is then slack and $\TE{p}_{j}$ vanishes near $t$.
If origin $i-1$ arrives at $t$ through slack bottlenecks only, then $\sum_{j;j<i} \TE{p}_{j}$ vanishes near $t$ and \cref{eq:toll_slope} for origin $i-1$ gives $\partial c(k,t)/\partial t = 0$, so the two cases of Step~1 coincide at such $t$.
\par
\textit{Step 1 (Non-negativity).}
Let $t \in \ClT^{\mathrm{Active}}_{i}$, so that bottleneck $i+1$ is active as well.
From the queuing equalities at bottlenecks $i$ and $i+1$, the aggregate arrival flow from origin $i$ in the NE state is:
\begin{align}
  \int_{k \in \ClK} \NE{q}_{i}(k,t) \mathrm{d} k
  &= \mu_{i} \NE{\dot{\sigma}}_{i}(t) - \mu_{i+1} \NE{\dot{\sigma}}_{i+1}(t)
  \notag \\
  &= \mu_{i} - \mu_{i+1}
  + \left( - \mu_{i}  \sum_{j;j < i} \TE{\dot{p}}_{j}(t) + \mu_{i+1} \sum_{j;j\leq i} \TE{\dot{p}}_{j}(t) \right).
\end{align}
On $\TE{\ClT}_{i-1,k}$, Step 0 gives $\sum_{j;j<i} \TE{\dot{p}}_{j} = \sum_{j;j\leq i} \TE{\dot{p}}_{j} = -\partial c/\partial t$; on $\TE{\ClT}_{i,k} \setminus \TE{\ClT}_{i-1,k}$, it gives $\sum_{j;j<i} \TE{\dot{p}}_{j} = 0$ and $\sum_{j;j\leq i} \TE{\dot{p}}_{j} = -\partial c/\partial t$.
Substituting yields:
\begin{align}
  \int_{k \in \ClK} \NE{q}_{i}(k,t) \mathrm{d} k
  = \begin{dcases}
          \mu_{i} - \mu_{i+1} + \left( \mu_{i} - \mu_{i+1} \right) \diffp{c(k,t)}{t}
          \quad &\mathrm{if}\quad t \in \TE{\ClT}_{i-1,k}
          \\
           \mu_{i} - \mu_{i+1}  - \mu_{i+1} \diffp{c(k,t)}{t}
           \quad &\mathrm{if}\quad t \in \TE{\ClT}_{i,k} \setminus \TE{\ClT}_{i-1,k}
        \end{dcases}
      \end{align}
      The slope $\diffp{c(k,t)}{t}$ is evaluated only at pairs $(k,t)$ with $t \in \TE{\ClT}_{i,k}$, that is, on the TE equilibrium support.
      The first case is nonnegative by (C5), and the second by \cref{eq:QRP_Condition}.
      The same computation gives $\NE{\dot{\sigma}}_{i}(t) \in \{1,\, 1 + \partial c/\partial t\}$, which is positive by (C5); since $\dot{\tau}_{i} = \NE{\dot{\sigma}}_{i+1}$, the consistency condition \cref{Eq:TauConsistency} holds.
      Summing \cref{eq:NE_candidate_flow} over the active bottlenecks $j \geq \ell(t)$ telescopes to $\sum_{j;j \geq \ell(t)} g^{\mathrm{NE}}_{j}(t) = \mu_{\ell(t)} \NE{\dot{\sigma}}_{\ell(t)}(t) = \mu_{\ell(t)}$, because $\mu_{I+1} = 0$ and the tolls of the bottlenecks below the frontier vanish near $t$.
      The same origins arrive at $\mu_{\ell(t)}$ in the TE state by \cref{eq:TE-KKT_BottleneckCapacityCondition}.
      \par
\textit{Step 2 (Land market clearing).}
Outside $\ClT^{\mathrm{Active}}_{i}$ the candidate keeps the TE rate of origin $i$, and on $\ClT^{\mathrm{Active}}_{i}$ the TE rate is $\overline{\mu}_{i}$ by \cref{eq:qi=mu_i}, so the two totals differ only by the correction term of Step~1 integrated over $\ClT^{\mathrm{Active}}_{i}$:
\begin{align}
  \int_{t \in \ClT} g^{\mathrm{NE}}_{i}(t)\,\mathrm{d}t - \int_{t \in \ClT} g^{\mathrm{TE}}_{i}(t)\,\mathrm{d}t
  =
  \int_{t \in \ClT^{\mathrm{Active}}_{i}} \left( - \mu_{i}  \sum_{j;j < i} \TE{\dot{p}}_{j}(t) + \mu_{i+1} \sum_{j;j\leq i} \TE{\dot{p}}_{j}(t) \right) \mathrm{d}t
  = 0.
\end{align}
The integral vanishes on each interval of the open set $\ClT^{\mathrm{Active}}_{i}$: the integrand is the derivative of $-\mu_{i} \sum_{j;j<i} \TE{p}_{j} + \mu_{i+1} \sum_{j;j\leq i} \TE{p}_{j}$, which is Lipschitz continuous and vanishes at both endpoints of the interval by \cref{lem:toll_profile}.
Hence the population of origin $i$ in the NE state equals its TE population, $\int_{t \in \ClT} g^{\mathrm{NE}}_{i}(t)\,\mathrm{d}t = a_{i}$.
\par
\textit{Step 3 (Demand conservation).}
At every $t$ the origins at or above the frontier arrive at the total rate $\mu_{\ell(t)}$ in both states (Step~1), and the origins below the frontier arrive at their TE rates, so the aggregate arrival rates coincide, $\sum_{i \in \ClI} g^{\mathrm{NE}}_{i}(t) = \sum_{i \in \ClI} g^{\mathrm{TE}}_{i}(t) = m(t)$.
Both states place the arrivals at $t$ on the type $\kappa(t)$, so the aggregate plans coincide as measures, $\sum_{i \in \ClI} \NE{q}_{i}(k,t) = \sum_{i \in \ClI} \TE{q}_{i}(k,t)$, and demand conservation follows from its TE counterpart:
\begin{align}
  \sum_{i \in \ClI}
  \int_{t \in \ClT} \NE{q}_{i}(k,t) \mathrm{d}t
  = \sum_{i \in \ClI} \int_{t \in \ClT} \TE{q}_{i}(k,t) \mathrm{d}t
  = s(k)
  &&\forall k \in \ClK.
\end{align}
Since all equilibrium conditions are satisfied under \cref{eq:QRP_Condition}, the QRP holds.
\par
\textit{Step 4 (Necessity on $\ClT^{\mathrm{Active}}_{i}$).}
We show the claim after \cref{thm:QRP} that \cref{eq:QRP_Condition} is also necessary on $\ClT^{\mathrm{Active}}_{i}$.
Suppose that \cref{asm:caps,asm:nofalse} hold and that some NE has the queuing delays $\NE{w}_{j}(t) = \TE{p}_{j}(t)$ for all $j \in \ClI$ and $t \in \ClT$.
Let $t \in \ClT^{\mathrm{Active}}_{i}$ be a time at which origin $i-1$ does not arrive in the TE state, and let $k = \kappa(t)$.
Bottlenecks $i$ and $i+1$ are active at $t$, so both have positive queues in this NE, and the queuing equalities at the two bottlenecks give the arrival rate of origin $i$ by the first line of the display in Step~1.
That expression depends on the queuing delays alone, so Step~0 evaluates it as in the TE state: origin $i$ arrives at $t$ by \cref{eq:qi=mu_i}, which gives $\sum_{j;j\leq i} \TE{\dot{p}}_{j}(t) = -\partial c(k,t)/\partial t$, and the bottlenecks $j < i$ are slack near $t$, which gives $\sum_{j;j<i} \TE{\dot{p}}_{j}(t) = 0$.
The NE arrival rate of origin $i$ at $t$ is therefore $\overline{\mu}_{i} - \mu_{i+1}\, \partial c(k,t)/\partial t$, which is nonnegative only if \cref{eq:QRP_Condition} holds at $(k,t)$.
Hence \cref{eq:QRP_Condition} holds at almost every such $t$.
\qed

\subsection{Proof of \cref{lem:qc_tr}}
\label{subsec:prf_qc_tr}
The proof consists of three steps.
Step~1 shows that the toll of a bottleneck is constant at the times at which the origins on both sides of it arrive, Step~2 shows that the supports of the tolls are nested, and Step~3 evaluates $\NE{QC}_{i} - \TE{TR}_{i}$.
\par
\textit{Step 1 (KKT flat-top property).}
Suppose that commuters from adjacent origins $j$ and $j+1$ are both present at time $t$, both serving the unique arriving type $k = T^{-1}(t)$, so that $\TE{q}_{j}(k,t) > 0$ and $\TE{q}_{j+1}(k,t) > 0$.
In the KKT conditions of \texttt{[TE-LP]}, the schedule delay cost $c(k,t)$ then cancels between the two choice conditions, yielding:
\begin{align}
  \TE{p}_{j+1}(t) = (\TE{r}_{j} - \TE{r}_{j+1}) - f_{j+1} = \mathrm{const}.
  \label{eq:flat_top}
\end{align}
This is independent of $c(k,t)$.
\par
\textit{Step 2 (Nested support structure).}
By definition, $\mathrm{supp}(\TE{p}_{i})$ is the closure of the set of times at which bottleneck $i$ is active.
By \cref{eq:block}, that set is contained in the corresponding set of every bottleneck upstream of $i$, so the toll supports are nested:
$\mathrm{supp}(\TE{p}_{1}) \subseteq \mathrm{supp}(\TE{p}_{2}) \subseteq \cdots \subseteq \mathrm{supp}(\TE{p}_{I})$.
Applying \cref{eq:flat_top} inductively, for $i > j$: $\TE{p}_{i}(t) = \mathrm{const}$ on $\mathrm{supp}(\TE{p}_{j})$,
and hence $\TE{\dot{p}}_{i}(t) = 0$ on $\mathrm{supp}(\TE{p}_{j})$.
\par
\textit{Step 3 ($\NE{QC}_{i} = \TE{TR}_{i}$).}
From the QRP, $\NE{\dot{\sigma}}_{i}(t) = 1 - \sum_{j < i} \TE{\dot{p}}_{j}(t)$, so that:
\begin{align}
  \NE{QC}_{i} - \TE{TR}_{i}
  = -\mu_{i} \sum_{j < i} \int_{t \in \ClT} \TE{p}_{i}(t) \TE{\dot{p}}_{j}(t) \mathrm{d}t.
\end{align}
By Step~2, $\TE{p}_{i}(t)$ equals the constant $c_{ij} = \TE{r}_{i-1} - \TE{r}_{i} - f_{i}$ on $\ClT^{\mathrm{Active}}_{j}$.
This set is open and is a union of disjoint intervals, several when the demand is multimodal, and the constant is the same on all of them because it is given by the rents.
On each interval, the integral evaluates to $c_{ij}$ times the change of $\TE{p}_{j}$ between the endpoints, which is zero because $\TE{p}_{j}$ is Lipschitz continuous and vanishes at both endpoints (\cref{lem:toll_profile}).
Outside $\ClT^{\mathrm{Active}}_{j}$, $\TE{p}_{j} = 0$, so $\TE{\dot{p}}_{j} = 0$ at almost every such time and the integrand vanishes.
\qed

\subsection{Proof of \cref{lem:sdc_invariance}}
\label{subsec:prf_sdc_invariance}
The QRP construction (\cref{thm:QRP}) preserves the aggregate destination outflow: the aggregated arrival flow of type-$k$ commuters at the destination at time $t$ is identical in the TE and NE states, i.e., $\sum_{i \in \ClI} \NE{q}_{i}(k,t) = \sum_{i \in \ClI} \TE{q}_{i}(k,t)$ for every $(k,t)$ (Step~3 of \cref{subsec:prf_qrp}).
The schedule delay cost depends on the flow pattern only through this aggregate:
\begin{align}
  \NE{SC}
  = \int_{t \in \ClT} \int_{k \in \ClK} c(k,t) \bigl[\textstyle\sum_{i} \NE{q}_{i}(k,t)\bigr] \mathrm{d}k\, \mathrm{d}t
  = \int_{t \in \ClT} \int_{k \in \ClK} c(k,t) \bigl[\textstyle\sum_{i} \TE{q}_{i}(k,t)\bigr] \mathrm{d}k\, \mathrm{d}t
  = \TE{TC}.
\end{align}
Here the per-origin NE flow $\NE{q}_{i}(k,t)$ (given by \cref{thm:QRP}) differs from $\TE{q}_{i}(k,t)$ pointwise, but the aggregate over $i$ coincides.
The middle expression is $\TE{SC}$ by definition, and it equals $\TE{TC}$ because queuing is eliminated in the TE state, which gives the full chain of \cref{eq:sdc_invariance}.
\qed

\subsection{Proof of \cref{thm:tc_identity}}
\label{subsec:prf_tc_identity}
  By \cref{lem:sdc_invariance} and the decomposition \cref{eq:TC_NE},
  \begin{align}
    \NE{TC} - \TE{TC} = \NE{QC} = \sum_{i \in \ClI} \NE{QC}_{i},
  \end{align}
  and by \cref{lem:qc_tr} each term equals $\TE{TR}_{i} = \mu_{i} \int_{\ClT} \TE{p}_{i}(t)\, \mathrm{d}t$.
  \qed

\subsection{Proof of \cref{pro:qc_map}}
\label{subsec:prf_qc_map}
The first equality is \cref{lem:qc_tr}.
Let $\kappa(t) = T^{-1}(t)$ be the type arriving at $t$, and let $U(t) = \TE{\pi}(\kappa(t)) - c(\kappa(t), t)$.
By \cref{eq:block} and \cref{asm:notollfree}, bottlenecks $i$ and $i+1$ are active whenever origin $i$ arrives, and so are bottlenecks $i+1$ and $i+2$.
Hence origin $i$ arrives on $\TE{\ClT}_{i}$ at the rate $\overline{\mu}_{i}$ (\cref{eq:qi=mu_i}), the time windows are nested, $\TE{\ClT}_{i} \subseteq \TE{\ClT}_{i+1}$, and by \cref{eq:TE_total_toll} its commuters pay the total toll $U(t) - L_{i}$ there, with $L_{i} = \TE{r}_{i} + \sum_{j;j\leq i} f_{j}$.
Since $\sum_{j;j\geq i} \overline{\mu}_{j} = \mu_{i}$ and $\TE{p}_{i}$ vanishes outside $\TE{\ClT}_{i} \subseteq \TE{\ClT}_{j}$ for $j \geq i$, the toll revenue is the sum of these payments,
\begin{align*}
  \TE{TR} = \sum_{i \in \ClI} \overline{\mu}_{i} \int_{\TE{\ClT}_{i}} \left( U(t) - L_{i} \right) \mathrm{d}t.
\end{align*}
By \cref{eq:TE_pi}, $\mathrm{d}\TE{\pi}(k)/\mathrm{d}k = \partial c(k,T(k))/\partial k$, so $\mathrm{d}U(t)/\mathrm{d}t = -\partial c(\kappa(t),t)/\partial t$.
At each endpoint of an interval $[t', t'']$ of $\TE{\ClT}_{i}$, the tolls of bottlenecks $1, \dots, i$ vanish, so $U(t') = U(t'') = L_{i}$ and $\int_{t'}^{t''} \partial c(\kappa(\tau),\tau)/\partial t \, \mathrm{d}\tau = 0$.
Hence
\begin{align*}
  \int_{t'}^{t''} \left( U(t) - L_{i} \right) \mathrm{d}t
  = - \int_{t'}^{t''} (t'' - \tau)\, \diffp{c(\kappa(\tau),\tau)}{t}\, \mathrm{d}\tau
  = \int_{t'}^{t''} \tau\, \diffp{c(\kappa(\tau),\tau)}{t}\, \mathrm{d}\tau.
\end{align*}
Summing over the intervals and the origins, the rates $\overline{\mu}_{i}$ of the time windows that contain $t$ add up to $m(t)$, and the change of variables $\tau = T(k)$, under which $m(\tau)\,\mathrm{d}\tau = s(k)\,\mathrm{d}k$, gives \cref{eq:tr_map}.
\qed

\subsection{Proof of \cref{pro:envelope}}
\label{subsec:prf_envelope}
  The density $s(k;\theta)$ enters \texttt{[TE-LP]} only as the right-hand side of the demand conservation constraint \cref{eq:TE-LP-Type}.
  Since the total population is fixed, only mass-preserving perturbations, $\int_{\ClK} \partial_{\theta} s(k;\theta)\,\mathrm{d}k = 0$, are admissible, and along them the additive constant in the dual variables drops out.
  By LP duality, $V(\theta)$ is the maximum over dual-feasible multipliers of a function that is linear in $s(\cdot\,;\theta)$, so its one-sided directional derivatives are the maximum and the minimum of $\int_{\ClK} \pi(k)\, \partial_{\theta} s(k;\theta)\,\mathrm{d}k$ over the optimal dual set.
  Where $V(\theta)$ is differentiable the two coincide, so any optimal multiplier, in particular $\TE{\pi}(k)$ of \cref{subsec:TE_cost_pattern}, gives the derivative.
  At a point where $V(\theta)$ is not differentiable, the right and left derivatives are the maximum and the minimum of the same integral over the optimal dual set, and the envelope formula holds only in this one-sided form.
  The chain rule in $\theta$ gives \cref{eq:envelope_theta}.
  \qed

\subsection{Proof of \cref{cor:ne_gradient}}
\label{subsec:prf_ne_gradient}
  By \cref{thm:tc_identity}, $\NE{TC}(\theta) = V(\theta) + \TE{TR}(\theta)$.
  Differentiating in $\theta$ and applying \cref{eq:envelope_theta} to the first term gives \cref{eq:ne_gradient_theta}.
  \qed

\subsection{Proof of \cref{pro:staircase}}
\label{subsec:prf_staircase}
  At $\theta^{\dagger}$, let every commuter arrive at the preferred time, $T(k) = k$, and let origin $i$ arrive at the rate $\overline{\mu}_{i}$ on $\ClT_{i}$.
  The flow through bottleneck $i$ at $t \in \ClT_{l} \setminus \ClT_{l-1}$ is $\sum_{j \geq \max\{i,l\}} \overline{\mu}_{j} = \mu_{\max\{i,l\}} \leq \mu_{i}$, the total arrival rate is $m^{\dagger}(t) = s(t;\theta^{\dagger})$, and origin $i$ receives $\overline{\mu}_{i}\, |\ClT_{i}| = a_{i}$ commuters.
  This assignment is therefore feasible for \texttt{[TE-LP]}, and by (C1) it attains the objective value zero, which is the lower bound under (C2).
  Zero tolls, $\TE{\pi}(k) = \sum_{j \in \ClI} f_{j}$ and $\TE{r}_{i} = \sum_{j > i} f_{j}$ satisfy the KKT conditions of \cref{subsec:Formulation_Toll_Equilibrium} by (C1) and (C2), so the TE is supported by zero tolls.
  With every toll zero, the TE state with zero queuing delay satisfies \texttt{[NE-LCP]} directly: the two choice conditions coincide, and the capacity constraints of \texttt{[TE-LP]} give the queuing condition \cref{Eq:QueueCondRevised} with $\NE{\dot{\sigma}}_{i} = 1$.
  \qed

\subsection{Proof of \cref{pro:more_staggering}}
\label{subsec:prf_more_staggering}
  Optimality of $\theta^{\star}_{\mathrm{NE}}$ for $F^{\mathrm{NE}}(\theta) = F^{\mathrm{TE}}(\theta) + \TE{TR}(\theta)$ and of $\theta^{\star}_{\mathrm{TE}}$ for $F^{\mathrm{TE}}(\theta)$ give
  \begin{align*}
    F^{\mathrm{TE}}(\theta^{\star}_{\mathrm{NE}}) + \TE{TR}(\theta^{\star}_{\mathrm{NE}}) &\leq F^{\mathrm{TE}}(\theta^{\star}_{\mathrm{TE}}) + \TE{TR}(\theta^{\star}_{\mathrm{TE}}),
    \\
    F^{\mathrm{TE}}(\theta^{\star}_{\mathrm{TE}}) &\leq F^{\mathrm{TE}}(\theta^{\star}_{\mathrm{NE}}).
  \end{align*}
  Adding them yields $\TE{TR}(\theta^{\star}_{\mathrm{NE}}) \leq \TE{TR}(\theta^{\star}_{\mathrm{TE}})$, and strict monotonicity gives $\theta^{\star}_{\mathrm{NE}} \geq \theta^{\star}_{\mathrm{TE}}$.
  \qed

\bibliographystyle{abbrvnat}

\bibliography{refs}



\end{document}